\documentclass[12pt,reqno]{amsart}%
\usepackage{amsfonts}
\usepackage{amsmath}
\usepackage{amssymb}
\usepackage{graphicx}%
\providecommand{\U}[1]{\protect\rule{.1in}{.1in}}
\newtheorem{theorem}{Theorem}
\theoremstyle{plain}

\newtheorem{corollary}{Corollary}

\newtheorem{definition}{Definition}

\newtheorem{lemma}{Lemma}

\newtheorem{proposition}{Proposition}
\newtheorem{remark}{Remark}

\numberwithin{equation}{section}
\numberwithin{equation}{section}
\numberwithin{theorem}{section}
\numberwithin{lemma}{section}
\numberwithin{remark}{section}
\numberwithin{example}{section}
\numberwithin{proposition}{section}
\numberwithin{definition}{section}
\numberwithin{corollary}{section}
\begin{document}
\title[Matrix positive map extension]{Positive matrix map extension, the weak quantum order and its operator representation}
\author{Anar Dosi}
\address{College of Mathematical Sciences, Harbin Engineering University, Nangang
District, Harbin, 150001, China}
\email{dosiev@yahoo.com dosiev@hrbeu.edu.cn}
\author{Yushu Jia}
\email{1410035@mail.nankai.edu.cn}
\date{September 16, 2026}
\subjclass[2000]{ Primary 46L52, 47A60; Secondary 81S10, 47A13}
\keywords{Matrix positive extension theorem, unital bipolar theorem, quantum systems,
operator systems, the max quantizations, quantum spaces}

\begin{abstract}
In the paper we propose a positive map extension theorem for the matrix valued
linear maps within the category of the function (or operator) systems and
prove that the weak order of a dual $\ast$-pair admits only one quantization
as a quantum system. We restore E. St\o rmer's extension theorem by indicating
to the max quantization of the function systems and provide the key examples
of its potential applications. Finally, we propose an order version of
noncommutative Mackey theorem.

\end{abstract}
\maketitle

\section{Introduction\label{secInt}}

The present work is devoted to a new version of E. St\o rmer's Extension
Theorem \cite{StorO} for the matrix valued, positive linear maps on the
function (or operator) systems, and quantizations of the weak local order of a
dual $\ast$-pair. In particular, we obtain an operator order version of
noncommutative Mackey theorem from \cite{DInt}.

A function system is defined as a commutative operator system, that is, we
come up with a unital normed $\ast$-space $\left(  X,e\right)  $ equipped with
a separated, closed, unital cone $X_{+}$, whose order norm is equivalent to
the original one. The abstract function systems were introduced in
\cite{DPos23}, \cite{DLob} as the main category of the unital, normed $\ast
$-spaces to be quantized within the operator systems. In particular, an
operator system is a function system once its quantum cone is neglected. An
ordered $\ast$-vector space with Archimedean order unit \cite{PT} equipped
with its order norm is a function system. A $\ast$-subspace $Z\subseteq X$ of
a function system $\left(  X,e\right)  $ containing the unit $e$ is in turn a
function system $\left(  Z,e\right)  $ called a function subsystem whose
unital cone is given by $Z_{+}=Z\cap X_{+}$.

A (unital) positive linear map $s:Z\rightarrow M_{n}$ into a complex matrix
algebra $M_{n}$ has a positive linear extension $t:X\rightarrow M_{n}$, that
is the statement of St\o rmer's Extension Theorem \cite[Theorem 5.2.3]%
{Stormer-POA}. It was an attempt to extend Arveson's Extension Theorem on the
completely positive maps \cite[Theorem 5.1.7]{ER}, which plays an important
role in operator algebras. But it turns out the statement in that general form
fails to be true. The following example of V. I. Paulsen from \cite[Example
2.2]{Pa} (noticed by D. Chruscinski) shows that the obstruction to
extendibility can be the norm of the original map $s$. Namely, let $X=C\left(
\mathbb{T}\right)  $ be the $C^{\ast}$-algebra of all complex continuous
functions on the unit circle $\mathbb{T}$, $z\in C\left(  \mathbb{T}\right)  $
the coordinate function, and let $Z=\operatorname{span}\{1,z,z^{\ast
}\}\subseteq C\left(  \mathbb{T}\right)  $ be the function subsystem of
$\left(  X,1\right)  $. Let us consider the following unital linear map
\[
s:Z\rightarrow M_{2},\quad s(a1+bz+cz^{\ast})=\left[
\begin{array}
[c]{cc}%
a & 2b\\
2c & a
\end{array}
\right]
\]
with $\Vert s\Vert\geq2$. One can easily verify that $Z_{+}=\left\{
a1+bz+b^{\ast}z^{\ast}\in Z_{h}:2|b|\leq a\right\}  $ and $s(a1+bz+b^{\ast
}z^{\ast})=\left[
\begin{array}
[c]{cc}%
a & 2b\\
2b^{\ast} & a
\end{array}
\right]  \geq0$, for $a>0$ and $a^{2}\geq4|b|^{2}$. Thus $s:Z\rightarrow
M_{2}$ is a unital, positive, linear map. A possible positive linear extension
$t:X\rightarrow M_{2}$ of $s$ turns out to be a unital positive linear map
from the commutative $C^{\ast}$-algebra $C(\mathbb{T})$ to $M_{2}$, which has
the norm of one. But $2\leq\left\Vert s\right\Vert =\left\Vert t|Z\right\Vert
\leq\left\Vert t\right\Vert =1$, a contradiction.

Having this example, a certain correction to the Extension Theorem was
proposed in \cite{Stor}. It is claimed that the assertion is true if we
restrict the operator system to consist only of self-adjoint elements. The
reason mainly is caused by the Krein-Rutman Extension Theorem (see below
Theorem \ref{thKR}), which is true for real spaces, while it was wrongly
applied to complex spaces. But, the following example from \cite[Theorem
3.2]{CounE} shows that the Extension Theorem fails in real case too. Namely,
put $X=M_{4}\left(  \mathbb{R}\right)  $, and consider its unital subsystem
\[
Z=\left\{  z\left(  a,C,b\right)  =\left[
\begin{array}
[c]{cc}%
aI_{2} & C\\
C^{\mathrm{t}} & bI_{2}%
\end{array}
\right]  :a,b\in\mathbb{R},C\in M_{2}(\mathbb{R})\right\}  \subseteq X,
\]
where $C^{\mathrm{t}}$ indicates to the transpose of the matrix $C$. Thus $Z$
is an operator system in $X$, which consists of self-adjoint elements with its
cone $Z_{+}=Z\cap X_{+}$ of the positive symmetric matrices. Notice that
$z\left(  a,C,b\right)  \in Z_{+}$ iff $a,b\geq0$ and $\sqrt{ab}\geq\Vert
C\Vert$ (see \cite[Lemma 3.1]{CounE}). In particular, we deduce that $z\left(
a,C,b\right)  \in Z_{+}$ iff $z\left(  a,C^{t},b\right)  \in Z_{+}$. Thus
\[
s:Z\rightarrow M_{4},\quad s\left(  z\left(  a,C,b\right)  \right)  =z\left(
a,C^{\mathrm{t}},b\right)
\]
is a unital, positive, linear map. But, every $z\in Z$ being a symmetric real
matrix (as well as $s\left(  z\right)  $) satisfies $\Vert z\Vert I_{4}\pm
z\geq0$, which in turn implies that $\Vert z\Vert I_{4}\pm s\left(  z\right)
\geq0$. Therefore $\left\Vert s\right\Vert =1$. In the case of a possible
positive extension $t:X\rightarrow M_{4}$ of $s$, we have
\[
0\leq t\left[
\begin{array}
[c]{cc}%
\epsilon_{ii} & 0\\
0 & 0
\end{array}
\right]  \leq t\left[
\begin{array}
[c]{cc}%
I_{2} & 0\\
0 & 0
\end{array}
\right]  =s\left(  z\left(  1,0,0\right)  \right)  =\left[
\begin{array}
[c]{cc}%
I_{2} & 0\\
0 & 0
\end{array}
\right]  ,
\]
where $\epsilon_{ij}\in M_{2}$ are the matrix units. Let us define $p_{i}\in
M_{2}$ with $\left[
\begin{array}
[c]{cc}%
p_{i} & 0\\
0 & 0
\end{array}
\right]  =t\left[
\begin{array}
[c]{cc}%
\epsilon_{ii} & 0\\
0 & 0
\end{array}
\right]  $. The above inequalities show that $0\leq p_{i}\leq I_{2}$ and
$p_{1}+p_{2}=I_{2}$. The matrix $x_{ij}=\left[
\begin{array}
[c]{cc}%
\epsilon_{ii} & \epsilon_{ij}\\
\epsilon_{ji} & I_{2}%
\end{array}
\right]  \in M_{4}(\mathbb{R})$ is positive, therefore $t(x_{ij})=\left[
\begin{array}
[c]{cc}%
p_{i} & \epsilon_{ji}\\
\epsilon_{ij} & I_{2}%
\end{array}
\right]  \geq0$. Using \cite[Lemma 3.1]{Pa}, we conclude that $p_{i}%
\geq\epsilon_{ji}\epsilon_{ij}=\epsilon_{jj}$, $i,j=1,2$. In particular, we
obtain that $I_{2}=p_{1}+p_{2}\geq2\epsilon_{jj}$, a contradiction.

Thus the Extension Theorem can not be expected in neither form stated above.
Our first central result asserts that the Extension Theorem is valid for a
function subsystem with a special constraint on the max-quantization of
$Z_{+}$. Namely, let $\left(  X,e\right)  $ be a function system, and let
$\left(  Z,e\right)  $ be its function subsystem such that
\[
\max Z_{+}=M\left(  Z\right)  \cap\max X_{+},
\]
where $M\left(  Z\right)  $ is the vector space of all finite size matrices
over $Z$, $\max X_{+}$ (resp., $\max Z_{+}$) denotes the max-quantization in
$M\left(  X\right)  $ (resp., in $M\left(  Z\right)  $) of the cone $X_{+}$
(resp., $Z_{+}$). Then every positive linear map $s:Z\rightarrow M_{n}$ admits
a positive linear extension $t:X\rightarrow M_{n}$. We use the original
technique of E. St\o rmer from \cite{StorO} by treating it from point of view
min and max quantizations developed in \cite{PaulTT} and \cite{DSbM}. There is
an important class of subsystems possessing that max-quantization condition,
that is so called \textit{hereditary subsystems}. If $x\leq z$ for some $x\in
X_{+}$ and $z\in Z_{+}$ implies that $x\in Z_{+}$, then we say that $\left(
Z,e\right)  $ is a hereditary subsystem of $\left(  X,e\right)  $. So are the
hereditary $C^{\ast}$-subalgebras of a unital $C^{\ast}$-algebra. Thus the
Extension Theorem is valid for every hereditary subsystem of a function
system. Another key example comes from the operator Hilbert systems
\cite{Dohs}, \cite{DohsA}. It turns out every closed subsystem of a Hilbert
function system (see Subsection \ref{subsecHFS}) possesses that condition on
the max-quantization meanwhile they are not hereditary mostly. Thus, the
max-quantization condition on a subsystem has a unique feature and explains
positive extension phenomenon for the matrix-valued maps. It is worth to
notify that the above demonstrated both counterexamples are non-hereditary
function systems. Moreover, the first example with $Z=\operatorname{span}%
\{1,z,z^{\ast}\}\subseteq C\left(  \mathbb{T}\right)  $ does not possess the
max-quantization condition (see below Subsection \ref{subsecMaxQ}), which
explains the lack of the extension property.

In the second part of our presentation we use the Extension Theorem in
quantizations of the weak local order of a dual $\ast$-pair $\left(
X,Y\right)  $. Recall that the operator polars $\left\{  y\right\}  ^{\odot}$
(see \cite{EW}, \cite{EWin}, \cite{Dfaa}) of singletons from $M\left(
Y\right)  $ define the weak quantum topology $\mathfrak{s}\left(  X,Y\right)
$ in $M\left(  X\right)  $ as a quantization of the weak topology
$\sigma\left(  X,Y\right)  $ \cite{DNew}. Actually $\min\sigma\left(
X,Y\right)  =\max\sigma\left(  X,Y\right)  =\mathfrak{s}\left(  X,Y\right)  $,
that is, $\sigma\left(  X,Y\right)  $ admits only one quantization
$\mathfrak{s}\left(  X,Y\right)  $ (see \cite{DInt}). The quantum duality
theory developed in \cite{DSbM} (see also \cite{DAJM}) guarantees that a
similar result should valid for the weak local order of the dual $\ast$-pair
$\left(  X,Y\right)  $. Our task is to prove that result by detecting the
unique quantum order $\mathfrak{os}\left(  X,Y\right)  $ of $\left(
X,Y\right)  $. Put $M\left(  Y\right)  _{he}=\left\{  y\in M\left(  Y\right)
_{h}:\left\langle \left\langle e,y\right\rangle \right\rangle =I\right\}  $ to
be a matrix convex set on $Y$. For every $y\in M(Y)_{he}$, we put
$\mathfrak{b}_{y}=X\cap\left\{  y\right\}  ^{\odot}$. Then $\mathcal{\sigma
}\left(  X,Y\right)  =\left\{  \mathfrak{b}_{y}:y\in M(Y)_{he}\right\}  $
holds as a neighborhood filter base of the origin. For every $\mathfrak{b}%
_{y}$ there corresponds a $\sigma\left(  X,Y\right)  $-closed, unital cone
$\mathfrak{c}_{y}$ with its state space $S\left(  \mathfrak{c}_{y}\right)
=\mathfrak{b}_{y}^{\circ}\cap Y_{he}$. Thus $o\sigma\left(  X,Y\right)
=\left\{  \mathfrak{c}_{y}:y\in M\left(  Y\right)  _{he}\right\}  $ is the
local order in $X$ corresponding to the weak topology $\sigma\left(
X,Y\right)  $. To quantize the local order $o\sigma\left(  X,Y\right)  $, we
introduce the following $\mathfrak{s}\left(  X,Y\right)  $-closed, unital,
quantum cone
\[
\mathfrak{C}_{y}=\left\{  x\in M\left(  X\right)  _{h}:\left\langle
\left\langle x,y\right\rangle \right\rangle \geq0\right\}
\]
for every $y\in M(Y)_{he}$. One can easily verify that $\mathfrak{C}_{y}$ is a
unital, quantum cone on $X$ with $\mathfrak{C}_{y}\cap\mathfrak{C}%
_{z}=\mathfrak{C}_{y\oplus z}$ whenever $y,z\in M\left(  Y\right)  _{he}$, and
$\cap_{y}\mathfrak{C}_{y}$ is a separated quantum cone. Thus
\[
\mathfrak{os}\left(  X,Y\right)  =\left\{  \mathfrak{C}_{y}:y\in
M(Y)_{he}\right\}
\]
is a filter base of the $\mathfrak{s}\left(  X,Y\right)  $-closed, unital,
quantum cones on $X$, that is, $\mathfrak{os}\left(  X,Y\right)  $ is a
quantum order on $\left(  X,e\right)  $ called the \textit{weak quantum order
of the dual }$\ast$\textit{-pair }$\left(  X,Y\right)  $. It is proved (see
Theorem \ref{thMM}) that
\[
\mathfrak{os}\left(  X,Y\right)  =\min o\sigma\left(  X,Y\right)  =\max
o\sigma\left(  X,Y\right)  ,
\]
which means that $o\sigma\left(  X,Y\right)  $ admits only one quantization
$\mathfrak{os}\left(  X,Y\right)  $. In this case, the quantum system $\left(
X,\mathfrak{os}\left(  X,Y\right)  \right)  $ is identified with an
$L^{\infty}$-system in a multinormed von Neumann algebra up to quantum order
and quantum space isomorphisms simultaneously. That is an operator realization
of the weak quantum order $\mathfrak{os}\left(  X,Y\right)  $, which is valid
for any quantum order (see \cite{DfaaR}, \cite{DCcones}). Moreover, the
following noncommutative order Mackey theorem holds. If $\mathfrak{A}\subseteq
M\left(  X\right)  _{h}$ is a hermitian quantum set on $X$, then
$\mathfrak{A}$ is $\mathfrak{os}\left(  X,Y\right)  $-bounded if and only if
$\mathfrak{A}$ is $\min\mathfrak{f}$-bounded for every local order
$\mathfrak{f}$ in $X$ compatible with the duality $\left(  X,Y\right)  $. That
is an order version of noncommutative Mackey theorem from \cite{DInt}. Notice
that $\mathfrak{A}$ is $\mathfrak{F}$-bounded (or just order bounded) in a
quantum system $\left(  X,\mathfrak{F}\right)  $ if for every unital quantum
cone $\mathfrak{C\in F}$ there corresponds a real $r_{\mathfrak{C}}\geq0$ such
that $r_{\mathfrak{C}}\mathfrak{e}\pm\mathfrak{A}\subseteq\mathfrak{C}$ or
$-r_{\mathfrak{C}}\mathfrak{e}\leq\mathfrak{A}\leq r_{\mathfrak{C}%
}\mathfrak{e}$ holds with respect to the local order in $M\left(  X\right)
_{h}$ given by $\mathfrak{C}$, where $\mathfrak{e}=\left(  \left\{  e^{\oplus
n}\right\}  \right)  $. As an example, we use the matrix ball $\mathfrak{A}$
of the complemented hermitian subspace to $e$ in an operator Hilbert system
$H$ that stands for the operator Hilbert space $H_{o}$ of G. Pisier. It
follows that $\mathfrak{A}$ is $\min\mathfrak{f}$-bounded for every local
order $\mathfrak{f}$ in $H$ compatible with the duality $\left(
H,\overline{H}\right)  $.

\textbf{Acknowledgment. }We wish to thank Vern Paulsen for his interest to the paper.

\section{Preliminaries\label{sPre}}

All considered vector spaces are assumed to be complex. The algebra of all
complex $n$-square matrices is denoted by $M_{n}$ or $M_{n}\left(
\mathbb{C}\right)  $ whereas $M_{n}\left(  \mathbb{C}\right)  _{h}$ denotes
its hermitian part to be a real vector space. The closed unit ball of a normed
(real or complex) space $X$ is denoted by $\operatorname{ball}X$. We also use
the notation $\operatorname{ball}\left\Vert \cdot\right\Vert $ instead of
$\operatorname{ball}X$ to specify the norm $\left\Vert \cdot\right\Vert $ of
$X$. The normed space of all bounded linear operators from $X$ to another
normed space $Y$ is denoted by $\mathcal{B}(X,Y)$, which is complete whenever
so is $Y$.

\subsection{The dual $\ast$-pairs and ordered $\ast$-normed
spaces\label{subsecDPNS}}

Recall that the vector spaces $V$ and $W$ are said to be in \textit{duality}
if there is a pairing $\left\langle \cdot,\cdot\right\rangle :V\times
W\rightarrow\mathbb{C}$ such that $\left\{  \left\langle v,\cdot\right\rangle
:v\in V\right\}  $ and $\left\{  \left\langle \cdot,w\right\rangle :w\in
W\right\}  $ are separating families of linear functionals on $W$ and $V$,
respectively. We briefly say that $\left(  V,W\right)  $ is \textit{a dual
pair}. The relevant weak topologies are denoted by $\sigma\left(  V,W\right)
$ and $\sigma\left(  W,V\right)  $, respectively.

The vector space of all $m\times n$-matrices $v=\left[  v_{ij}\right]  _{i,j}$
over a complex vector space $V$ is denoted by $M_{m,n}\left(  V\right)  $, and
we set $M_{m}\left(  V\right)  =M_{m,m}\left(  V\right)  $ and $M_{m,n}%
=M_{m,n}\left(  \mathbb{C}\right)  $. Thus $M_{m,m}\left(  V\right)
=M_{m,m}\otimes V$ for all $m,n$. Further, $M\left(  V\right)  $
(respectively, $M$) denotes the vector space of all infinite (respectively,
scalar) matrices over $V$ with only finitely many non-zero entries. The
elements of $M_{m}\left(  V\right)  $ is identified with the matrices from
$M_{m+1}\left(  V\right)  $ whose the last rows and columns are zero's. In
this case, $M\left(  V\right)  =\cup_{n}M_{n}\left(  V\right)  $ is the union
of an upward directed family of its subspaces $M_{n}\left(  V\right)  $ up to
the canonical identifications just noticed above.

A linear mapping $\varphi:V\rightarrow W$ admits the canonical linear
extensions $\varphi^{\left(  n\right)  }:M_{n}\left(  V\right)  \rightarrow
M_{n}\left(  W\right)  $ (respectively, $\varphi^{\left(  \infty\right)
}:M\left(  V\right)  \rightarrow M\left(  W\right)  $) over all matrix spaces
defined as $\varphi^{\left(  n\right)  }\left(  \left[  v_{ij}\right]
_{i,j}\right)  =\left[  \varphi\left(  v_{ij}\right)  \right]  _{i,j}$
(respectively, $\varphi^{\left(  \infty\right)  }|M_{n}\left(  V\right)
=\varphi^{\left(  n\right)  }$). Notice that $\varphi^{\left(  \infty\right)
}$ preserves the standard matrix operations to be the direct sum and the
$M$-bimodule operation considered below.

If $X$ is a normed space with its norm $\left\Vert \cdot\right\Vert $ and its
norm dual space $X^{\ast}=\left(  X,\left\Vert \cdot\right\Vert \right)
^{\ast}$, then $X$ and $X^{\ast}$ are in the canonical duality $\left\langle
x,y\right\rangle =y\left(  x\right)  $, $x\in X$, $y\in X^{\ast}$. If two
norms $\left\Vert \cdot\right\Vert _{i}$, $i=1,2$ are equivalent then we write
$\left\Vert \cdot\right\Vert _{1}\sim\left\Vert \cdot\right\Vert _{2}$, which
in turn is equivalent to $\operatorname{ball}\left\Vert \cdot\right\Vert
_{1}\sim\operatorname{ball}\left\Vert \cdot\right\Vert _{2}$.

The following assertion belongs to the mathematical folklore, and we provide
its proof for the sake of convenience.

\begin{lemma}
\label{lemEq}Let $Z$ be a vector space equipped with some norms $\left\Vert
\cdot\right\Vert _{i}$, $i=1,2$ such that $\left\Vert \cdot\right\Vert
_{1}\leq\left\Vert \cdot\right\Vert _{2}$. If $\left(  Z,\left\Vert
\cdot\right\Vert _{1}\right)  ^{\ast}=\left(  Z,\left\Vert \cdot\right\Vert
_{2}\right)  ^{\ast}$ then $\left\Vert \cdot\right\Vert _{1}\sim\left\Vert
\cdot\right\Vert _{2}$.
\end{lemma}

\begin{proof}
Put $B_{i}=\operatorname{ball}\left\Vert \cdot\right\Vert _{i}$, $i=1,2$.
Since $B_{2}\subseteq B_{1}$, it follows the reverse inclusion $B_{1}^{\circ
}\subseteq B_{2}^{\circ}$ for the absolute polars in $Z^{\ast}$, that is,
$\left\Vert \cdot\right\Vert _{2}^{\ast}\leq\left\Vert \cdot\right\Vert
_{1}^{\ast}$ holds for the dual norms. But $Z^{\ast}$ is a Banach space
equipped with two comparable norms. By the Open Mapping Theorem, they are
equivalent, that is, $B_{1}^{\circ}\sim B_{2}^{\circ}$ or $\left\Vert
\cdot\right\Vert _{2}^{\ast}\sim\left\Vert \cdot\right\Vert _{1}^{\ast}$. It
follows that $\left\Vert \cdot\right\Vert _{2}^{\ast\ast}\sim\left\Vert
\cdot\right\Vert _{1}^{\ast\ast}$ holds on $Z^{\ast\ast}$. But the canonical
embedding $Z\rightarrow Z^{\ast\ast}$ is isometric for both norms, therefore
$\left\Vert \cdot\right\Vert _{1}\sim\left\Vert \cdot\right\Vert _{2}$.
\end{proof}

Let $X$ be a $\ast$-vector space, which means that $X$ is a complex vector
space with an involution. The real vector space of all hermitian elements in
$X$ is denoted by $X_{h}$. If $\left(  X,Y\right)  $ is a dual pair such that
the involution on $X$ is $\sigma\left(  X,Y\right)  $-continuous, and every
$\sigma\left(  X,Y\right)  $-continuous functional corresponds to an element
in $Y$, then $Y$ possesses the canonical involution
\[
y\mapsto y^{\ast},\quad\left\langle x,y^{\ast}\right\rangle =\left\langle
x^{\ast},y\right\rangle ^{\ast}.
\]
Indeed, the linear functional $y^{\ast}$ being a composition of weakly
continuous maps $x\mapsto x^{\ast}$ and $x\mapsto\left\langle x,y\right\rangle
$ turns out to be weakly continuous. Hence $y^{\ast}\in Y$. In this case, we
say that $\left(  X,Y\right)  $ is \textit{a dual }$\ast$\textit{-pair }(see
\cite{Dhjm}, \cite{DCcones}).

If $X$ has a norm $\left\Vert \cdot\right\Vert $ with the property $\left\Vert
x^{\ast}\right\Vert =\left\Vert x\right\Vert $, $x\in X$ or $\left(
\operatorname{ball}X\right)  ^{\ast}=\operatorname{ball}X$, then we say that
$\left\Vert \cdot\right\Vert $ is a $\ast$\textit{-norm,} and $X$ is \textit{a
}$\ast$\textit{-normed space}. The norm dual space $X^{\ast}$ is a $\ast
$-normed space too, that is, $\left\Vert \varphi^{\ast}\right\Vert =\left\Vert
\varphi\right\Vert $ for all $\varphi\in X^{\ast}$, and the involution on $X$
is a $\sigma\left(  X,X^{\ast}\right)  $-continuous map. Thus we come up with
a dual $\ast$-pair $\left(  X,X^{\ast}\right)  $. The real vector space of all
bounded hermitian functionals on $X$ is denoted by $X_{h}^{\ast}$. A $\ast
$-normed space $X$ equipped with a proper, norm-closed cone $X_{+}$ is called
\textit{an ordered }$\ast$\textit{-normed space}. A $\ast$-subspace
$Y\subseteq X$ is also an ordered $\ast$-normed space with the induced
involution and the cone $Y_{+}=X_{+}\cap Y$.

If $X$ and $Y$ are $\ast$-normed spaces, then so is $\mathcal{B}(X,Y)$ with
the involution $T^{\ast}\left(  x\right)  =T\left(  x^{\ast}\right)  ^{\ast}$
and $\left\Vert T^{\ast}\right\Vert =\left\Vert T\right\Vert $. In the case of
$Y=\mathbb{C}$, we come up with the dual space $X^{\ast}=\mathcal{B}%
(X,\mathbb{C})$ and the related involution that turns it into a $\ast$-normed
space considered above. If $X$ and $Y$ are ordered $\ast$-normed spaces, then
$\mathcal{B}(X,Y)_{+}=\left\{  T\in\mathcal{B}(X,Y):T(X_{+})\subseteq
Y_{+}\right\}  $ is a cone in the $\ast$-vector space $\mathcal{B}(X,Y)$,
which converts it into an ordered $\ast$-normed space. The elements of the
cone $\mathcal{B}(X,Y)_{+}$ are called positive operators from $X$ to $Y$.

The projective tensor product $X\widehat{\otimes}Y$ turns out to be a $\ast
$-vector space with the involution $\left(  x\otimes y\right)  ^{\ast}%
=x^{\ast}\otimes y^{\ast}$, $x\in X$, $y\in Y$. If $u\in X\otimes Y$ then
$\left\Vert u\right\Vert +\varepsilon>\sum_{i}\Vert x_{i}\Vert\Vert y_{i}%
\Vert$ for some finite decomposition $u=\sum_{i}x_{i}\otimes y_{i}$. It
follows that $u^{\ast}=\sum_{i}x_{i}^{\ast}\otimes y_{i}^{\ast}$ and
\[
\left\Vert u^{\ast}\right\Vert \leq\sum_{i}\left\Vert x_{i}^{\ast}\right\Vert
\left\Vert y_{i}^{\ast}\right\Vert <\left\Vert u\right\Vert +\varepsilon,
\]
that is, $\left\Vert u^{\ast}\right\Vert \leq\left\Vert u\right\Vert $. In
particular, $\left\Vert u\right\Vert =\left\Vert u^{\ast\ast}\right\Vert
\leq\left\Vert u^{\ast}\right\Vert $ or $\left\Vert u^{\ast}\right\Vert
=\left\Vert u\right\Vert $.

\subsection{Quantum topology and duality\label{subsecQTD}}

Let $V$ be a vector space. A \textit{quantum set} $\mathfrak{B}$\textit{
}on\textit{ }$V$ is said to be a family $\mathfrak{B}=\left(  \mathfrak{B}%
_{n}\right)  $ of subsets $\mathfrak{B}_{n}\subseteq M_{n}\left(  V\right)  $,
$n\geq1$. We also write $\mathfrak{B}\cap M_{n}\left(  V\right)  $ instead of
$\mathfrak{B}_{n}$. We point out that, unlike $M(V)$, quantum sets may not
necessarily satisfy the embedding relation, i.e., $\mathfrak{B}_{n}%
\not \subseteq \mathfrak{B}_{n+1}$. When we write $\mathfrak{B}\subseteq M(V)$
for a quantum set $\mathfrak{B}$, this signifies that $\mathfrak{B}$ admits
embedding property as in $M(V)$.

The inclusion $\mathfrak{B\subseteq C}$ for the quantum sets $\mathfrak{B}$
and $\mathfrak{C}$ on $V$ is given by the family of inclusions $\mathfrak{B}%
_{n}\subseteq\mathfrak{C}_{n}$, $n\geq1$. In a similar way, all set-theoretic
operations and basic algebraic operations can be defined over all quantum sets
on $V$. A subset $\mathfrak{b}\subseteq V$ can be treated as a quantum set on
$V$ with $\mathfrak{b}_{1}=\mathfrak{b}$ and $\mathfrak{b}_{n}=\left\{
0\right\}  $ for all $n>1$.

The Minkowski functional of an absorbent (in $M\left(  V\right)  $) absolutely
matrix convex set (see \cite{EW}) is called a matrix seminorm\textit{ }on $V$.
A quantum topology $\mathfrak{t}$ on $V$ is defined as a polynormed (or
locally convex) topology in $M\left(  V\right)  $ given by a separating family
of matrix seminorms on $V$, and the vector space $V$ equipped with a quantum
topology is called \textit{a quantum space. }Thus $\mathfrak{t}$ can be
identified with a filter base of absorbent, absolutely matrix convex sets on
$V$ such that $\left\{  \varepsilon\mathfrak{U:U\in t},\varepsilon>0\right\}
$ is a neighborhood filter base of the origin in $M\left(  V\right)  $. In
particular, it inherits the polynormed topology $\mathfrak{t}|M_{n}\left(
V\right)  $ on each $M_{n}\left(  V\right)  $ such that $\mathfrak{t}%
|M_{n}\left(  V\right)  =\left(  \mathfrak{t}|V\right)  ^{n^{2}}$ \cite{DNew}
(see also \cite{Djfa}), where $\left(  \mathfrak{t}|V\right)  ^{n^{2}}$
indicates to the direct product topology in $V^{n^{2}}$. A morphism
$\varphi:V\rightarrow W$ of the quantum spaces is a matrix continuous linear
mapping, that is, $\varphi^{\left(  \infty\right)  }:M\left(  V\right)
\rightarrow M\left(  W\right)  $ is a continuous linear mapping of the related
polynormed spaces.

A polynormed topology $t$ in $V$ can be quantized to a quantum topology
$\mathfrak{t}$ in $M\left(  V\right)  $ so that $t=\mathfrak{t}|V$. All
quantizations $\mathfrak{t}$ of $t$ are running within $\min$ and $\max$
quantizations \cite{EW}, that is, $\min t\subseteq\mathfrak{t\subseteq}\max
t$. A quantum space whose quantum topology is given by a matrix norm is a
called an operator (or quantum normed) space.

Let $\left(  V,W\right)  $ be a dual pair of vector spaces with the pairing
$\left\langle \cdot,\cdot\right\rangle :V\times W\rightarrow\mathbb{C}$. The
pairing defines a quantum (or matrix) pairing
\[
\left\langle \left\langle \cdot,\cdot\right\rangle \right\rangle :M_{m}\left(
V\right)  \times M_{n}\left(  W\right)  \rightarrow M_{mn},\quad\left\langle
\left\langle v,w\right\rangle \right\rangle =\left[  \left\langle
v_{ij},w_{st}\right\rangle \right]  _{\left(  i,s\right)  ,\left(  j,t\right)
},
\]
where $v=\left[  v_{ij}\right]  _{i,j}\in M_{m}\left(  V\right)  $, $w=\left[
w_{st}\right]  _{s,t}\in M_{n}\left(  W\right)  $. The same size matrix spaces
$M_{n}\left(  V\right)  $ and $M_{n}\left(  W\right)  $ are also in the
canonical duality determined by the scalar pairing%
\[
\left\langle \cdot,\cdot\right\rangle :M_{n}\left(  V\right)  \times
M_{n}\left(  W\right)  \rightarrow\mathbb{C},\quad\left\langle
v,w\right\rangle =\sum_{i,j}\left\langle v_{ij},w_{ij}\right\rangle .
\]
In particular, we have the weak $\sigma\left(  M_{n}\left(  V\right)
,M_{n}\left(  W\right)  \right)  $ and Mackey $\varkappa\left(  M_{n}\left(
V\right)  ,M_{n}\left(  W\right)  \right)  $ topologies such that
$\sigma\left(  M_{n}\left(  V\right)  ,M_{n}\left(  W\right)  \right)
=\sigma\left(  V,W\right)  ^{n^{2}}$ and $\varkappa\left(  M_{n}\left(
V\right)  ,M_{n}\left(  W\right)  \right)  =\varkappa\left(  V,W\right)
^{n^{2}}$ (see \cite[4.4.2, 4.4.3]{Sh} and \cite{DTrans}).

The following assertion was proved in \cite{DInt}.

\begin{theorem}
\label{tdos}The weak topology $\sigma\left(  V,W\right)  $ admits only one
quantization $\mathfrak{s}\left(  V,W\right)  $ called \textit{the weak
quantum topology of the dual pair }$\left(  V,W\right)  $.
\end{theorem}

The quantum topology $\mathfrak{s}\left(  V,W\right)  $ has the defining
family $\left\{  p_{w}:w\in M\left(  W\right)  \right\}  $ of matrix
seminorms, where $p_{w}\left(  v\right)  =\left\Vert \left\langle \left\langle
v,w\right\rangle \right\rangle \right\Vert $ (see \cite{DInt}). Thus
$\min\sigma\left(  V,W\right)  =\max\sigma\left(  V,W\right)  =\mathfrak{s}%
\left(  V,W\right)  $, and $\mathfrak{s}\left(  V,W\right)  |V^{n^{2}}%
=\sigma\left(  M_{n}\left(  V\right)  ,M_{n}\left(  W\right)  \right)  $ for
all $n$ (see \cite{DNew}, \cite{DInt}).

A quantum topology $\mathfrak{t}$\ on $V$ is said to be compatible with the
duality $\left(  V,W\right)  $ if the continuous dual $\left(  V,\mathfrak{t}%
|V\right)  ^{\prime}$ is reduced $W$. In this case, $\mathfrak{t}$ has a
neighborhood filter base of the origin, which consists of $\mathfrak{s}\left(
V,W\right)  $-closed, absorbent, absolutely matrix convex sets in $M\left(
V\right)  $, and $\mathfrak{s}\left(  V,W\right)  \preceq\mathfrak{t\preceq
r}\left(  V,W\right)  $ \cite[Lemma 5.1]{DNew}, where $\mathfrak{r}\left(
V,W\right)  =\max\varkappa\left(  V,W\right)  $.

\subsection{Quantum cones and Bipolar theorem\label{subsecInv}}

Now let $\left(  X,Y\right)  $ be a dual $\ast$-pair. The involution on $X$ is
extended to an involution over the matrix space $M\left(  X\right)  $. If
$x=\left[  x_{ij}\right]  _{i,j}\in M_{n}\left(  X\right)  $ then we put
$x^{\ast}=\left[  x_{ji}^{\ast}\right]  _{i,j}\in M_{n}\left(  X\right)  $,
whereas $x^{\operatorname{t}}=\left[  x_{ji}\right]  _{i,j}$ indicates to the
transpose of $x$. Thus $M\left(  X\right)  $ turns out to be a $\ast$-vector
space, and $\left(  ayb\right)  ^{\ast}=b^{\ast}y^{\ast}a^{\ast}$ whenever
$a,b\in M$ and $y\in M\left(  Y\right)  $. Note also that $\left\langle
\left\langle x,y^{\ast}\right\rangle \right\rangle =\left\langle \left\langle
x^{\ast},y\right\rangle \right\rangle ^{\ast}$ for all $x\in M\left(
X\right)  $ and $y\in M\left(  Y\right)  $ (see \cite[Lemma 4.1]{Dhjm}). If
$x\in M_{n}\left(  X\right)  $ and $y\in M_{n}\left(  Y\right)  $ then
$\left\langle x,y^{\ast}\right\rangle =\left\langle x^{\ast},y\right\rangle
^{\ast}$ (see \cite{Dhjm} for the details), that is, $\left(  M_{n}\left(
X\right)  ,M_{n}\left(  Y\right)  \right)  $ equipped with the scalar pairing
is a dual $\ast$-pair too.

Let $X$ be a $\ast$-vector space. Then $M\left(  X\right)  _{h}=\left\{  x\in
M\left(  X\right)  :x^{\ast}=x\right\}  $ is a real subspace of $M\left(
X\right)  $. A quantum subset $\mathfrak{C}\subseteq M(X)_{h}$ is said to be a
quantum cone on $X$ if $\mathfrak{C+C\subseteq C}$ and $a^{\ast}%
\mathfrak{C}a\subseteq\mathfrak{C}$ for all $a\in M$. If $\mathfrak{C\cap
}-\mathfrak{C}=\left\{  0\right\}  $, we say that $\mathfrak{C}$ is a
separated quantum cone on $X$. Taking into account that any intersection of
quantum cones is a quantum cone, we come up with the the quantum cone
$\mathfrak{U}^{c}$ generated by a quantum set $\mathfrak{U}$ on $X$.

The quantum polar $\mathfrak{C}^{\boxdot}$ in $M\left(  Y\right)  $ of a
quantum set on $X$ with respect to a dual $\ast$-pair $\left(  X,Y\right)  $
is defined as the quantum set
\[
\mathfrak{C}^{\boxdot}=\left\{  y\in M\left(  Y\right)  _{h}:\left\langle
\left\langle \mathfrak{C},y\right\rangle \right\rangle \geq0\right\}  .
\]
Obviously $\mathfrak{C}^{\boxdot}$ is a $\mathfrak{s}\left(  Y,X\right)
$-closed quantum cone on $Y$. Meanwhile, the quantum ball polar of a quantum
set $\mathfrak{B}$ is defined to be the following quantum set
\[
\mathfrak{B}^{\odot}=\left\{  y\in M\left(  Y\right)  :\sup\left\Vert
\left\langle \left\langle \mathfrak{B},y\right\rangle \right\rangle
\right\Vert \leq1\right\}
\]
on $Y$. In particular, the quantum balls $\left\{  x\right\}  ^{\odot}$, $x\in
M\left(  X\right)  $ define the quantum weak$^{\ast}$ topology $\mathfrak{s}%
\left(  Y,X\right)  $ on $Y$.

The following bipolar theorem for the quantum cones was proved in \cite{Dhjm}.

\begin{theorem}
\label{propBP}Let $\left(  X,Y\right)  $ be a dual $\ast$-pair and let
$\mathfrak{C}$ be a quantum cone on $X$. Then $\mathfrak{C}^{-}\mathfrak{=C}%
^{\boxdot\boxdot}$ holds in $M\left(  X\right)  $.
\end{theorem}

If $\mathfrak{c}$ is a cone in $X_{h}$ then $\mathfrak{c}$ can be treated as a
quantum cone on $X$ (by completing it with zeros) and $\mathfrak{c}^{\boxdot
}\cap Y=\left\{  y\in Y_{h}:\left\langle \mathfrak{c},y\right\rangle
\geq0\right\}  $ is the polar of $\mathfrak{c}$ in $Y$ denoted by
$\mathfrak{c}^{\perp}$. In particular, we come up with the bipolar theorem for
the cones in $X_{h}$. Namely, if $\mathfrak{c}$ is a $\sigma\left(
X,Y\right)  $-closed cone in $X_{h}$, then
\[
\mathfrak{c}=\left(  \mathfrak{c}^{\perp}\right)  ^{\boxdot}\cap
X=\mathfrak{c}^{\perp\perp},
\]
that is, $\mathfrak{c}=\left\{  x\in X_{h}:\left\langle x,\mathfrak{c}^{\perp
}\right\rangle \geq0\right\}  $. The latter can be proven independently by
using the (strong) Separation Theorem (see \cite[2.4.7]{Ped}).

If $X$ is an ordered $\ast$-normed space with $Y=X^{\ast}=\mathcal{B}%
(X,\mathbb{C})$, then the related polar $X_{+}^{\perp}=X_{+}^{\boxdot}\cap
X^{\ast}$ is the cone $\mathcal{B}(X,\mathbb{C})_{+}$ (see Subsection
\ref{subsecDPNS}) of all positive linear functionals on $X$.

\subsection{\textbf{Unital Bipolar Theorem\label{subsecUQC}}}

Now we fix a hermitian element $e$ of $\ast$-vector space $X$, that is,
$\left(  X,e\right)  $ or just $X$ is \textit{a unital space. }The quantum set
$\left(  \left\{  e_{n}\right\}  \right)  $ on $X$ is denoted by
$\mathfrak{e}$, where $e_{n}=e^{\oplus n}\in M_{n}\left(  X\right)  _{h}$.
Recall that a quantum cone $\mathfrak{C}$ on the unital space $\left(
X,e\right)  $ is said to be \textit{a unital quantum cone }if $\mathfrak{C-e}$
is absorbent in $M\left(  X\right)  _{h}$. Note that $\mathfrak{e\subseteq C}%
$, $M\left(  X\right)  _{h}=\mathfrak{C}-\mathfrak{C}$, and $\mathfrak{C-e}$
is a matrix convex set in $M\left(  X\right)  $ containing the origin whenever
$\mathfrak{C}$ is a unital quantum cone (see \cite{Dhjm} for the details). The
quantum set $\cap_{r>0}r\left(  \mathfrak{C-}\mathcal{\mathfrak{e}}\right)  $
is called the algebraic closure of $\mathfrak{C}$ and it is denoted by
$\mathfrak{C}^{-}$. Note that $\mathfrak{C\subseteq C}^{-}$ whenever
$\mathfrak{e\subseteq C}$. We say that $\mathfrak{C}$ is \textit{a closed
}(\textit{or an Archimedean})\textit{ quantum cone }if it coincides with its
algebraic closure, that is, $\mathfrak{C=C}^{-}$. Notice that $\mathfrak{C}%
^{-}$ is smaller than any (polynormed) topological closure of $\mathfrak{C}$.

In a similar way, a cone $\mathfrak{c}$ in $X$ is said to be unital if
$\mathfrak{c}-e$ is absorbent in $X_{h}$, and it is closed if $\mathfrak{c}%
^{-}=\mathfrak{c}$, where $\mathfrak{c}^{-}=\cap_{r>0}r\left(  \mathfrak{c-}%
e\right)  $ is the algebraic closure of $\mathfrak{c}$. In particular,
$X_{h}=\mathfrak{c-c}$ and $e\in\mathfrak{c}$.

Now let $X$ be a unital $\ast$-vector space with its unit $e$ and let $\left(
X,Y\right)  $ be a dual $\ast$-pair. Put $M\left(  Y\right)  _{he}=\left(
\left\{  y\in M_{n}\left(  Y\right)  _{h}:\left\langle \left\langle
e,y\right\rangle \right\rangle =I_{n}\right\}  \right)  $ to be a quantum set
on $Y$. Note that $M(Y)_{he}$ is $\mathfrak{s}\left(  Y,X\right)  $-closed and
matrix additive, but does not possess the embedding property as in $M(V)$. The
following unital bipolar theorem was proved in \cite{DCcones}.

\begin{theorem}
\label{tUBP}Let $\left(  X,Y\right)  $ be a dual $\ast$-pair with the unital
space $X$, and let $\mathfrak{C}$ be a unital quantum cone on $X$. Then
$\mathfrak{C}^{-}=\left(  \mathfrak{C}^{\boxdot}\cap M\left(  Y\right)
_{he}\right)  ^{\boxdot}$ holds.
\end{theorem}

The $\mathfrak{s}\left(  Y,X\right)  $-closed quantum set $\mathfrak{C}%
^{\boxdot}\cap M\left(  Y\right)  _{he}$ from Theorem \ref{tUBP} is called
\textit{the matricial state space of }$\mathfrak{C}$, and it is denoted by
$\mathcal{S}\left(  \mathfrak{C}\right)  $. Notice that $\mathcal{S}\left(
\mathfrak{C}\right)  $ is a matrix additive subset of $M\left(  \mathcal{Y}%
\right)  _{h}$. Actually, it is a matrix convex set. Namely, $a\mathcal{S}%
\left(  \mathfrak{C}\right)  a^{\ast}\subseteq\mathcal{S}\left(
\mathfrak{C}\right)  $ whenever $aa^{\ast}=I$. Indeed, $\left\langle
\left\langle x,aya^{\ast}\right\rangle \right\rangle =\left(  I\otimes
a\right)  \left\langle \left\langle x,y\right\rangle \right\rangle \left(
I\otimes a^{\ast}\right)  \geq0$ for all $x\in\mathfrak{C}$ and $y\in
\mathcal{S}\left(  \mathfrak{C}\right)  $. Moreover, $\left\langle
\left\langle e,aya^{\ast}\right\rangle \right\rangle =a\left\langle
\left\langle e,y\right\rangle \right\rangle a^{\ast}=aa^{\ast}=I$. Thus
$\operatorname{mc}\mathcal{S}\left(  \mathfrak{C}\right)  =\mathcal{S}\left(
\mathfrak{C}\right)  $, where $\operatorname{mc}\left(  \mathcal{S}\left(
\mathfrak{C}\right)  \right)  $ is the matrix convex hull of $\mathcal{S}%
\left(  \mathfrak{C}\right)  $.

In the case, of a $C^{\ast}$-algebra $\mathcal{A}$ we write $\mathcal{S}%
\left(  \mathcal{A}_{+}\right)  $ instead of $\mathcal{S}\left(  M\left(
\mathcal{A}\right)  _{+}\right)  $ keeping in mind the canonical quantum cone
$M\left(  \mathcal{A}\right)  _{+}$ of the positive elements in $M\left(
\mathcal{A}\right)  $.

Notice that $M\left(  Y\right)  _{he}\cap Y$ is reduced to the following
$\sigma\left(  Y,X\right)  $-closed, convex set
\[
Y_{e}=\left\{  y\in Y_{h}:\left\langle e,y\right\rangle =1\right\}  .
\]
If $\mathfrak{c}$ is a unital cone in $X$, then $\mathcal{S}\left(
\mathfrak{C}\right)  \cap Y_{e}$ turns out to be the state space $S\left(
\mathfrak{c}\right)  $ of the cone $\mathfrak{c}$, that is, $S\left(
\mathfrak{c}\right)  $ consists of unital, $\mathfrak{c}$-positive linear
functional $f:X\rightarrow\mathbb{C}$, $f\left(  e\right)  =1$, $f\left(
\mathfrak{c}\right)  \geq0$. The Unital Bipolar Theorem \ref{tUBP} asserts
that if $\mathfrak{c}$ is a $\sigma\left(  X,Y\right)  $-closed, unital cone
in $X$, then
\[
\mathfrak{c}=S\left(  \mathfrak{c}\right)  ^{\boxdot}\cap X
\]
holds (see also \cite{PT}). If $\mathfrak{c}$ is a separated ($\mathfrak{c\cap
-c}=\left\{  0\right\}  $), $\sigma\left(  X,Y\right)  $-closed, unital cone
in $X$, then%
\[
\left\Vert x\right\Vert _{e}=\sup\left\vert \left\langle x,S\left(
\mathfrak{c}\right)  \right\rangle \right\vert ,\quad x\in X
\]
turns out to be an order $\ast$-norm on $X$ in the sense of $\left\Vert
x^{\ast}\right\Vert _{e}=\left\Vert x\right\Vert _{e}$, $x\in X$, and
$\left\Vert x\right\Vert _{e}=\inf\left\{  r>0:-re\leq x\leq re\right\}  $ for
all $x\in X_{h}$ (see \cite{PT}).

The unital quantum cone $S\left(  \mathfrak{c}\right)  ^{\boxdot}$ (with
respect to $\left(  X,Y\right)  $) is called the minimal quantization
$\min\mathfrak{c}$ of the cone $\mathfrak{c}$, whereas $\mathfrak{c}%
^{\boxdot\boxdot}$ is the maximal quantization $\max\mathfrak{c}$ of the cone
$\mathfrak{c}$ (see \cite{DSbM}). Thus for every separated, closed, unital
quantum cone $\mathfrak{C}$ with $\mathfrak{c=C}\cap X$ we have
\[
\max\mathfrak{c\subseteq C\subseteq}\min\mathfrak{c}.
\]
Notice that $\max\mathfrak{c}$ is the $\mathfrak{s}\left(  X,Y\right)
$-closure of the unital quantum cone $\mathfrak{c}^{c}$ generated by
$\mathfrak{c}$.

\subsection{Krein-Rutman extension theorem}

The following well known extension theorem (see \cite[A.3.1]{Stormer-POA} or
\cite[5.5.4]{Sh}) of Krein and Rutman will be used below. We provide its
independent proof.

\begin{theorem}
\label{thKR}Suppose $K$ is a cone in a real polynormed space $X$, and let
$Z\subseteq X$ be a subspace containing an interior point of $K$. Then every
positive linear functional $\varphi:Z\rightarrow\mathbb{R}$, $\left\langle
K\cap Z,\varphi\right\rangle \geq0$ has a positive linear extension
$\psi:X\rightarrow\mathbb{R}$, $\left\langle K,\psi\right\rangle \geq0$.
\end{theorem}

\begin{proof}
Let $e\in Z$ be an interior point of the cone $K$. We can assume that
$\left\langle e,\varphi\right\rangle =1$ without loss of generality. There
exists a neighborhood $U\subseteq X$ of the origin such that $e+U\subseteq K$.
Since $U$ is an absorbing set, it follows that for every $x\in X$ one can find
$r>0$ such that $-x\in rU$. But $rU\subseteq r(K-e)=K-re$, that is, $re-x\in
K$ or $r^{-1}x\leq e$ with respect to the partial order in $X$ defined by the
cone $K$. Thus, we come up with the Minkowski functional on $X$ given by
$p_{e}(x)=\inf\left\{  r\geq0:x\leq re\right\}  $ of the absolutely convex
interval $I_{e}=\left\{  x\in X:x\leq e\right\}  $, which is a seminorm on
$X$. Notice that $-K\subseteq I_{e}$ and $p_{e}(-K)=\left\{  0\right\}  $, for
$-K\leq0\leq e$. Moreover, if $z\in Z$ and $\varepsilon>0$, then $z\leq
(p_{e}(z)+\varepsilon)e$ and
\[
\left\langle z,\varphi\right\rangle \leq(p_{e}(z)+\varepsilon)\left\langle
e,\varphi\right\rangle =p_{e}(z)+\varepsilon
\]
by positivity of the linear functional $\varphi$. It follows that $\varphi\leq
p_{e}$ holds on $Z$. By Hahn-Banach Extension Theorem, we obtain a linear
functional $\psi:X\rightarrow\mathbb{R}$ such that $\psi\leq p_{e}$. Then
$\left\langle -x,\psi\right\rangle \leq p_{e}(-x)=0$, $x\in K$, or
$\left\langle K,\psi\right\rangle \geq0$. Hence $\psi$ is a positive linear
extension of $\varphi$.
\end{proof}

\section{Positive extension theorem for the function systems\label{subsecUNS1}%
}

In this section we introduce the function systems as the basic objects for our
Positive Extension Theorem. They are also known as the commutative operator systems.

\subsection{Function systems}

\label{subsec-FS}

Let $X$ be a $\ast$-normed space with its fixed unit vector $e\in X_{h}$, and
as above we put $X_{e}^{\ast}=\left\{  \varphi\in X_{h}^{\ast}:\left\langle
e,\varphi\right\rangle =1\right\}  $ to be the real hyperplane of all unital
hermitian functionals from $X^{\ast}$ (see Subsection \ref{subsecUQC}). Then
$S_{X}=X_{e}^{\ast}\cap\operatorname{ball}X^{\ast}$ is a nonempty, convex
subset of $X_{h}^{\ast}$. Indeed, by Hahn-Banach Extension Property,
$\left\langle e,\varphi\right\rangle =1$ for some $\varphi\in
\operatorname{ball}X^{\ast}$. But $\operatorname{Re}\varphi\in
\operatorname{ball}X^{\ast}$ and $\left\langle e,\operatorname{Re}%
\varphi\right\rangle =2^{-1}\left(  \left\langle e,\varphi\right\rangle
+\left\langle e,\varphi\right\rangle ^{\ast}\right)  =1$, that is,
$\operatorname{Re}\varphi\in X_{e}^{\ast}\cap\operatorname{ball}X^{\ast}%
=S_{X}$.

The following definition was taken from \cite{DPos23} and plays a central role
in the presentation.

\begin{definition}
\label{defFS}Let $\left(  X,e\right)  $ be a unital $\ast$-normed space. If
$\operatorname{ball}X$ $\sim S_{X}^{\circ}$ holds, then we say that $X$ is
\textit{a function system }with its state space\textit{ }$S_{X}$\textit{.}
\end{definition}

Thus $rS_{X}^{\circ}\subseteq\operatorname{ball}X\subseteq RS_{X}^{\circ}$
holds for some positive real $r$ and $R$. That is the case of a unital
self-adjoint subspace $X$ of $C\left(  \mathcal{T}\right)  $ with $e=1$, where
$\mathcal{T}$ is a compact topological space. In the case of $X=C\left(
\mathcal{T}\right)  $ with $e=1$ we have $S_{X}=P\left(  \mathcal{T}\right)  $
to be the set of all probability measures on $X$.

The following assertion was proved in \cite{DPos23}.

\begin{lemma}
\label{lemU1}If $\left(  X,e\right)  $ is a function system, then
$X_{+}=\left\{  x\in X_{h}:\left\langle x,S_{X}\right\rangle \geq0\right\}  $
is a separated, closed, unital cone in $X$ such that $S\left(  X_{+}\right)
=S_{X}$ and $\left\Vert \cdot\right\Vert \sim\left\Vert \cdot\right\Vert _{e}%
$, where $S\left(  X_{+}\right)  $ is the state space of the cone $X_{+}$, and
$\left\Vert x\right\Vert _{e}=\sup\left\vert \left\langle x,S\right\rangle
\right\vert $, $x\in X$ is the related order norm on $X$.
\end{lemma}

Based on Lemma \ref{lemU1}, we obtain that a function system $\left(
X,e\right)  $ turns out to be an Archimedean ordered $\ast$-normed space with
its order unit $e$ (see \cite{PT}). In this case, $X_{h}=X_{+}-X_{+}$ holds
automatically. Using Kadison type representation, $X$ can be identified with a
unital self-adjoint subspace of $C\left(  S\left(  X_{+}\right)  \right)  $ up
to an order and norm isomorphisms, that is, $\left(  X,X_{+}\right)  $ is a
concrete function system on $S\left(  X_{+}\right)  $ (see \cite{DPos23} or
\cite[Theorem 5.2]{PT}). In particular, $X_{h}^{\ast}=X_{+}^{\perp}%
-X_{+}^{\perp}$, that is, every $\varphi\in X_{h}$ has a decomposition
$\varphi=\varphi_{1}-\varphi_{2}$ for some positive functionals $\varphi_{i}$
on $X$.

\begin{corollary}
\label{corFS1}If $\left(  X,e\right)  $ is a function system, then $e$ is an
interior point of the unital cone $X_{+}$ in the normed space $X_{h}$.
\end{corollary}

\begin{proof}
Put $U=X_{h}\cap\operatorname{ball}\left\Vert \cdot\right\Vert _{e}$ to be an
open neighborhood of the origin in $\left(  X_{h},\left\Vert \cdot\right\Vert
_{e}\right)  $. Since $\left\langle U,S_{X}\right\rangle \subseteq\mathbb{R}$
and $\left\vert \left\langle U,S_{X}\right\rangle \right\vert \leq1$, it
follows that $\left\langle e+U,S_{X}\right\rangle =1+\left\langle
U,S_{X}\right\rangle \geq0$ thanks to Lemma \ref{lemU1}. It follows that
$e+U\subseteq X_{+}$. But $\left\Vert \cdot\right\Vert \sim\left\Vert
\cdot\right\Vert _{e}$ (see Lemma \ref{lemU1}), therefore $V=X_{h}%
\cap\varepsilon\operatorname{ball}\left\Vert \cdot\right\Vert \subseteq U$ for
a small $\varepsilon>0$. Whence $e+V\subseteq X_{+}$, which means that $e$ is
an interior point of the cone $X_{+}$ in the normed space $X_{h}$.
\end{proof}

\begin{corollary}
\label{corFS2}Let $\left(  X,e\right)  $ be a function system, $\varphi
:X\rightarrow\mathbb{C}$ a positive linear functional. Then $\varphi\in
X^{\ast}$ with $\left\Vert \varphi\right\Vert _{e}=\left\langle e,\varphi
\right\rangle $. Thus $\varphi\in X_{+}^{\perp}$.
\end{corollary}

\begin{proof}
First the routine arguments show that $\varphi=\varphi^{\ast}$. Namely,
$\left\langle X_{h},\varphi\right\rangle =\left\langle X_{+}-X_{+}%
,\varphi\right\rangle =\left\langle X_{+},\varphi\right\rangle -\left\langle
X_{+},\varphi\right\rangle \subseteq\mathbb{R}$. It follows that
\[
\left\langle x,\varphi^{\ast}\right\rangle =\left\langle \operatorname{Re}%
x+i\operatorname{Im}x,\varphi^{\ast}\right\rangle =\left\langle
\operatorname{Re}x-i\operatorname{Im}x,\varphi\right\rangle ^{\ast
}=\left\langle \operatorname{Re}x,\varphi\right\rangle +i\left\langle
\operatorname{Im}x,\varphi\right\rangle =\left\langle x,\varphi\right\rangle
\]
for all $x\in X$, that is, $\varphi=\varphi^{\ast}$. As above, put
$U=X_{h}\cap\operatorname{ball}\left\Vert \cdot\right\Vert _{e}$. Since
$e+U\subseteq X_{+}$, we have $\left\vert \left\langle U,\varphi\right\rangle
\right\vert \leq\left\langle e,\varphi\right\rangle $. Note that $\left\vert
\left\langle x,\varphi\right\rangle \right\vert =\left\langle \theta
x,\varphi\right\rangle =\operatorname{Re}\left\langle \theta x,\varphi
\right\rangle =\left\langle \operatorname{Re}\theta x,\varphi\right\rangle $
for all $x\neq0$, therefore
\[
\left\Vert \varphi\right\Vert _{e}=\sup\left\vert \left\langle
\operatorname{ball}\left\Vert \cdot\right\Vert _{e},\varphi\right\rangle
\right\vert =\sup\left\vert \left\langle U,\varphi\right\rangle \right\vert
=\left\langle e,\varphi\right\rangle .
\]
But $\left\Vert \cdot\right\Vert \sim\left\Vert \cdot\right\Vert _{e}$ on $X$
by Lemma \ref{lemU1}. Hence $\varphi\in X^{\ast}$. Actually, $\varphi\in
X_{+}^{\perp}$.
\end{proof}

\subsection{Function subsystems}

A \textit{function subsystem} of a function system $\left(  X,e\right)  $ is
defined as a $\ast$-subspace containing $e$, which is equipped with a $\ast
$-norm equivalent to the induced $\ast$-norm from $X$.

\begin{proposition}
\label{propU1}Let $\left(  X,e\right)  $ be a function system, and let $Z$ be
a function subsystem of $X$. Then $\left(  Z,e\right)  $ is a function system
with $Z_{+}=X_{+}\cap Z$, and the order unit norm of $Z$ is just the
restriction of the norm $\left\Vert \cdot\right\Vert _{e}$ on $X$.
\end{proposition}

\begin{proof}
Put $S_{Z}=Z_{e}^{\ast}\cap\operatorname{ball}Z^{\ast}$. First notice that the
inclusion $\iota:Z\rightarrow X$ of the normed subspace associates the adjoint
(contraction) operator $\iota^{\ast}:X^{\ast}\rightarrow Z^{\ast}$,
$\iota^{\ast}\left(  \varphi\right)  =\varphi\cdot\iota$. Notice that%
\[
\iota^{\ast}\left(  S_{X}\right)  =\iota^{\ast}\left(  X_{e}^{\ast}%
\cap\operatorname{ball}X^{\ast}\right)  \subseteq Z_{e}^{\ast}\cap
\operatorname{ball}Z^{\ast}=S_{Z}.
\]
Conversely, if $s\in S_{Z}$ then $s\in\operatorname{ball}Z^{\ast}$, and by
Hahn-Banach extension property, we have $s=\iota^{\ast}\left(  \varphi\right)
$ for some $\varphi\in\operatorname{ball}X^{\ast}$ with $\left\langle
e,\varphi\right\rangle =\left\langle e,s\right\rangle =1$. Put
$t=\operatorname{Re}\varphi$. Then $t\in\operatorname{ball}X^{\ast}$ holds
too, and $\left\langle e,t\right\rangle =2^{-1}\left(  \left\langle
e,\varphi\right\rangle +\left\langle e,\varphi\right\rangle ^{\ast}\right)
=1$, that is, $t\in S_{X}$. Moreover,
\begin{align*}
\left\langle z,t\right\rangle  &  =2^{-1}\left(  \left\langle z,\varphi
\right\rangle +\left\langle z^{\ast},\varphi\right\rangle ^{\ast}\right)
=2^{-1}\left(  \left\langle z,s\right\rangle +\left\langle z^{\ast
},s\right\rangle ^{\ast}\right)  =2^{-1}\left(  \left\langle z,s\right\rangle
+\left\langle z,s^{\ast}\right\rangle \right) \\
&  =2^{-1}\left(  \left\langle z,s\right\rangle +\left\langle z,s\right\rangle
\right)  =\left\langle z,s\right\rangle
\end{align*}
holds for all $z\in Z$. Thus $s=\iota^{\ast}\left(  t\right)  $ with $t\in
S_{X}$, that is, $S_{Z}=\iota^{\ast}\left(  S_{X}\right)  $. In particular, we
have
\[
\sup\left\vert \left\langle z,S_{Z}\right\rangle \right\vert =\sup\left\vert
\left\langle z,\iota^{\ast}\left(  S_{X}\right)  \right\rangle \right\vert
=\sup\left\vert \left\langle \iota\left(  z\right)  ,S_{X}\right\rangle
\right\vert =\sup\left\vert \left\langle z,S_{X}\right\rangle \right\vert
=\left\Vert z\right\Vert _{e}%
\]
for all $z\in Z$, that is, $S_{Z}^{\circ}=Z\cap S_{X}^{\circ}$. Therefore
\[
\operatorname{ball}Z\sim Z\cap\operatorname{ball}X\sim Z\cap S_{X}^{\circ
}=S_{Z}^{\circ},
\]
which means that $\left(  Z,e\right)  $ is a function system (see Definition
\ref{defFS}). Moreover,
\[
Z_{+}=\left\{  z\in Z_{h}:\left\langle z,S_{Z}\right\rangle \geq0\right\}
=\left\{  z\in Z_{h}:\left\langle z,S_{X}\right\rangle \geq0\right\}  =Z\cap
X_{+}%
\]
by virtue of Lemma \ref{lemU1}.
\end{proof}

In particular, any $\ast$-subspace $Z$ of a function system $\left(
X,e\right)  $ containing $e$ defines a function subsystem $\left(  Z,e\right)
$ (with the induced norm) by virtue of Proposition \ref{propU1}.

\begin{theorem}
\label{thExt}Let $\left(  X,e\right)  $ be a function system with its
subsystem $\left(  Z,e\right)  $. Then every positive linear functional on the
function subsystem $\left(  Z,e\right)  $ admits an extension up to a positive
linear functional on $\left(  X,e\right)  $, which is bounded automatically.
\end{theorem}

\begin{proof}
By Proposition \ref{propU1}, $\left(  Z,e\right)  $ is a function system. Let
$\varphi:Z\rightarrow\mathbb{C}$ be a positive functional, which is bounded by
Corollary \ref{corFS2}. Then $\varphi|Z_{h}$ is a real positive functional on
the real space $Z_{h}$. By Corollary \ref{corFS1}, $e$ is an interior point of
$X_{+}$. Moreover, $Z_{+}=X_{+}\cap Z$ (see Proposition \ref{propU1}), and
$Z_{+}$ contains $e$. By Krein-Rutman Theorem \ref{thKR}, $\varphi|Z_{h}$ has
a positive linear extension $\phi:X_{h}\rightarrow\mathbb{R}$. Put
$\psi:X\rightarrow\mathbb{C}$, $\left\langle x,\psi\right\rangle =\left\langle
\operatorname{Re}x,\phi\right\rangle +i\left\langle \operatorname{Im}%
x,\phi\right\rangle $ to be a complex linear functional. If $x\in X_{+}$ then
$\left\langle x,\psi\right\rangle =\left\langle \operatorname{Re}%
x,\psi\right\rangle =\left\langle \operatorname{Re}x,\phi\right\rangle
=\left\langle x,\phi\right\rangle \geq0$, that is, $\psi\geq0$. If $z\in Z$
then $\operatorname{Re}z$, $\operatorname{Im}z\in Z_{h}$ and
\[
\left\langle z,\psi\right\rangle =\left\langle \operatorname{Re}%
z,\phi\right\rangle +i\left\langle \operatorname{Im}z,\phi\right\rangle
=\left\langle \operatorname{Re}z,\varphi\right\rangle +i\left\langle
\operatorname{Im}z,\varphi\right\rangle =\left\langle \operatorname{Re}%
z+i\operatorname{Im}z,\varphi\right\rangle =\left\langle z,\varphi
\right\rangle ,
\]
which means $\psi|Z=\varphi$. Finally, $\psi$ is bounded by Corollary
\ref{corFS2}.
\end{proof}

\section{Positive $M_{n}$-valued maps and their extensions}

In this section we analyze the extension property of positive $M_{n}$-valued
maps on the function systems.

\subsection{The projective tensor product of cones}

Let $X$ and $Y$ be ordered $\ast$-normed spaces with their cones $X_{+}$ and
$Y_{+}$. The algebraic tensor product $X\otimes Y$ equipped with the
projective tensor product norm possesses the natural order (see \cite[Section
2.1]{tensor}) given by the following cone
\begin{equation}
\left(  X\otimes Y\right)  _{+}=\left(  \sum X_{+}\otimes Y_{+}\right)  ^{-}
\label{cone}%
\end{equation}
to be the norm closure of the set $\sum X_{+}\otimes Y_{+}$ of all finite sums
$X_{+}\otimes Y_{+}=\left\{  x\otimes y:x\in X_{+},y\in Y_{+}\right\}  $. Thus
$(X\otimes Y)_{+}\subseteq\left(  X\otimes Y\right)  _{h}$ is a closed cone,
and $X\otimes Y$ turns out to be an ordered $\ast$-normed space. Recall (see
\cite[p.\thinspace\ 24]{tensor}, \cite[Ch. II]{Hel}) that $\left(  X\otimes
Y\right)  ^{\ast}=(X\widehat{\otimes}Y)^{\ast}$ and the canonical map
\begin{equation}
\theta:\mathcal{B}(X,Y^{\ast})\rightarrow(X\otimes Y)^{\ast},\quad\left\langle
x\otimes y,\theta(t)\right\rangle =\left\langle y,t(x)\right\rangle \label{Tt}%
\end{equation}
implements an isometric isomorphism of the Banach spaces. It turns out to be
an order isomorphism as follows from the following assertion.

\begin{lemma}
\label{lemT1}Let $X$ and $Y$ be ordered $\ast$-normed spaces. Then
$\theta\left(  \mathcal{B}(X,Y^{\ast})_{+}\right)  =(X\otimes Y)_{+}^{\perp}$,
that is, $\theta$ is an isometric order $\ast$-isomorphism from $\mathcal{B}%
(X,Y^{\ast})$ onto $(X\otimes Y)^{\ast}$.
\end{lemma}

\begin{proof}
First notice that
\begin{align*}
\left\langle x\otimes y,\theta(t^{\ast})\right\rangle  &  =\left\langle
y,t^{\ast}(x)\right\rangle =\left\langle y,t(x^{\ast})^{\ast}\right\rangle
=\left\langle y^{\ast},t(x^{\ast})\right\rangle ^{\ast}=\left\langle x^{\ast
}\otimes y^{\ast},\theta(t)\right\rangle ^{\ast}\\
&  =\left\langle \left(  x\otimes y\right)  ^{\ast},\theta(t)\right\rangle
^{\ast}=\left\langle x\otimes y,\theta(t)^{\ast}\right\rangle ,
\end{align*}
which means that $\theta$ preserves the involutions. In particular,
$\theta\left(  \mathcal{B}(X,Y^{\ast})_{h}\right)  \subseteq(X\otimes
Y)_{h}^{\ast}$.

Now take $t\in\mathcal{B}(X,Y^{\ast})_{+}$. Since $t\left(  X_{+}\right)
\subseteq Y_{+}^{\perp}$ , it follows that $\left\langle X_{+}\otimes
Y_{+},\theta(t)\right\rangle =\left\langle Y_{+},t(X_{+})\right\rangle
\subseteq\left\langle Y_{+},Y_{+}^{\perp}\right\rangle \geq0$. In particular,
$\left\langle \sum X_{+}\otimes Y_{+},\theta(t)\right\rangle \geq0$. But
$\theta(t)$ is a bounded linear functional on $X\otimes Y$, therefore
$\left\langle (X\otimes Y)_{+},\theta(t)\right\rangle \geq0$, that is,
$\theta(t)\in(X\otimes Y)_{+}^{\perp}$.

Conversely, suppose that $\theta\left(  t\right)  \in(X\otimes Y)_{+}^{\perp}%
$. Then $\left\langle Y_{+},t(X_{+})\right\rangle =\left\langle X_{+}\otimes
Y_{+},\theta(t)\right\rangle \geq0$, which means that $t(X_{+})\subseteq
Y_{+}^{\perp}$. Whence $t\in\mathcal{B}(X,Y^{\ast})_{+}$.
\end{proof}

Since $\sum X_{+}\otimes Y_{+}$ is a convex set, it follows that the cone
$\left(  X\otimes Y\right)  _{+}$ from (\ref{cone}) is just the weak closure
of that convex set.

\subsection{The max-quantization of a function system\label{subsecMaxQ}}

Let $\left(  X,e\right)  $ be a function system with its unital cone $X_{+}$,
and put $Y=X^{\ast}$ to be its norm dual. Since $\left(  X,Y\right)  $ is a
dual $\ast$-pair, we have the max-quantization $\max X_{+}=\left(  \left(
\max X_{+}\right)  _{n}\right)  $ to be an $\mathfrak{s}\left(  X,Y\right)
$-closed, quantum cone in $M\left(  X\right)  _{h}$ generated by $X_{+}$ (see
Subsection \ref{subsecUQC}). As above in (\ref{cone}), we have the cone
$\left(  M_{n}\otimes X\right)  _{+}$ to be the $\sigma\left(  M_{n}\left(
X\right)  ,M_{n}\left(  Y\right)  \right)  $-closure of $\sum M_{n}\left(
\mathbb{C}\right)  _{+}\otimes X_{+}$. Thus $\left(  M\otimes X\right)
_{+}=\left(  \left(  M_{n}\otimes X\right)  _{+}\right)  _{n}$ is a quantum
set on $X$, which is just $\mathfrak{s}\left(  X,Y\right)  $-closure of $\sum
M_{+}\otimes X_{+}$ in $M\left(  X\right)  $.

\begin{lemma}
\label{lemMX}The quantum set $\left(  M\otimes X\right)  _{+}$ is a unital
quantum cone on $X$, and the equality $X_{+}^{c}=\sum M_{+}\otimes X_{+}$
holds. In particular,
\[
\left(  M\otimes X\right)  _{+}=\max X_{+}.
\]

\end{lemma}

\begin{proof}
The quantum cone $X_{+}^{c}$ generated by $X_{+}$ (see Subsection
\ref{subsecInv}) consists of matrices $x=a\left(  x_{1}\oplus\cdots\oplus
x_{m}\right)  a^{\ast}$ with $\left\{  x_{i}\right\}  \subseteq X_{+}$ and
$a\in M$. If $x\in M_{n}\left(  X\right)  $ then $a\in M_{n,m}$ and
\[
x=\sum_{i=1}^{m}a\left(  \epsilon_{ii}^{\left(  m\right)  }\otimes
x_{i}\right)  a^{\ast}=\sum_{i=1}^{m}a\epsilon_{ii}^{\left(  m\right)
}a^{\ast}\otimes x_{i}=\sum_{i=1}^{m}a_{i}\otimes x_{i},
\]
where $\left\{  \epsilon_{ij}^{\left(  m\right)  }:1\leq i,j\leq m\right\}  $
are matrix units in $M_{m}$, and $a_{i}=a\epsilon_{ii}^{\left(  m\right)
}a^{\ast}\geq0$ for all $i$. It follows that $x\in\sum M_{+}\otimes X_{+}$. In
particular, $X_{+}^{c}\subseteq\sum M_{+}\otimes X_{+}$ implies
\[
\max X_{+}=\left(  X_{+}^{c}\right)  ^{-}\subseteq\left(  \sum M_{+}\otimes
X_{+}\right)  ^{-}=\left(  M\otimes X\right)  _{+}.
\]
Conversely, take an elementary tensor $u=a\otimes x$ with $a\in M_{n}^{+}$ and
$x\in X_{+}$. Then
\[
u=a^{1/2}\left(  I_{n}\otimes x\right)  a^{1/2}=a^{1/2}\left(  x\oplus
\cdots\oplus x\right)  a^{1/2}\in X_{+}^{c}.
\]
Therefore $\sum M_{+}\otimes X_{+}\subseteq X_{+}^{c}$, which in turn implies
that $\left(  M\otimes X\right)  _{+}=\max X_{+}$. In particular, $\left(
M\otimes X\right)  _{+}$ is a unital quantum cone on $X$.
\end{proof}

\begin{remark}
\label{remMax}Notice that $\max X_{+}$ is actually the algebraic closure of
$X_{+}^{c}$ (see \cite[Proposition 3.20]{PaulTT}). Indeed, the quantum ball
$\widehat{X_{+}^{c}}$ corresponding to the unital quantum cone defines the
operator space topology in $M\left(  X\right)  $ such that $\widehat{X_{+}%
^{c}}\cap X\sim\operatorname{ball}\left\Vert \cdot\right\Vert _{e}$
\cite[Lemma 5.6]{DSbM}. By Definition \ref{defFS}, that is the original
topology of the function system $X$. Thus $Y=X^{\ast}$ is the operator dual of
$X$ with the quantum ball $\widehat{X_{+}^{c}}^{\odot}$. Moreover, the
algebraic closure of $X_{+}^{c}$ is reduced to its the quantum $\widehat{X_{+}%
^{c}}$-norm closure \cite[Theorem 5.1]{DCcones} (see also \cite[Proposition
3.20]{PaulTT}). By Mazur's Theorem, $\max X_{+}=\left(  X_{+}^{c}\right)
^{-}$ is just $\mathfrak{s}\left(  X,Y\right)  $-closure of $X_{+}^{c}$.
\end{remark}

Let $\left(  Z,e\right)  $ be a function subsystem of $\left(  X,e\right)  $.
Since $Z_{+}=X_{+}\cap Z$ (see Proposition \ref{propU1}), it follows using
Remark \ref{remMax} and Bipolar Theorem \ref{propBP} that
\[
\max Z_{+}=Z_{+}^{\boxdot\boxdot}\subseteq M\left(  Z\right)  \cap
X_{+}^{\boxdot\boxdot}=M\left(  Z\right)  \cap\max X_{+}%
\]
The inclusion can not be replaced by the equality as shows the following
example considered above in Section \ref{secInt}.

\bigskip

\textbf{Example.} Let $X=C\left(  \mathbb{T}\right)  $ and let
$Z=\operatorname{span}\left\{  1,z,z^{\ast}\right\}  \subseteq X$ be a finite
dimensional $\ast$-subspace. Thus $\left(  Z,1\right)  $ is a function
subsystem of $\left(  X,1\right)  $ with $Z_{+}=Z\cap X_{+}$ (see Proposition
\ref{propU1}). Notice that $Z_{h}=\left\{  \alpha+2\operatorname{Re}\left(
\beta z\right)  :\alpha\in\mathbb{R}\right\}  $ whereas
\[
Z_{+}=\left\{  \alpha+2\operatorname{Re}\left(  \beta z\right)  :2\left\vert
\beta\right\vert \leq\alpha\right\}  .
\]
is the unital cone of $\left(  Z,1\right)  $. If $x\in Z_{+}^{c}$ then
\[
x=a\oplus_{k}\left(  \lambda_{k}+2\operatorname{Re}\left(  \mu_{k}z\right)
\right)  a^{\ast}=a\left(  \oplus_{k}\lambda_{k}\right)  a^{\ast
}+2\operatorname{Re}\left(  a\left(  \oplus_{k}\mu_{k}\right)  a^{\ast
}z\right)  =\alpha+2\operatorname{Re}\left(  \beta z\right)  ,
\]
where $\alpha=a\left(  \oplus_{k}\lambda_{k}\right)  a^{\ast}\in M_{+}$ and
$\beta=a\left(  \oplus_{k}\mu_{k}\right)  a^{\ast}\in M$ with $2\left\vert
\mu_{k}\right\vert \leq\lambda_{k}$. Consider the following matrix-valued
functions $\theta\left(  z\right)  =\left[
\begin{array}
[c]{cc}%
0 & z\\
z^{\ast} & 0
\end{array}
\right]  $ and $\rho\left(  z\right)  =I_{2}+\theta\left(  z\right)  $ from
$M_{2}\left(  Z\right)  _{h}$. First prove that $\rho\left(  z\right)  \notin
Z_{+}^{c}$. In the contrary case, we have
\begin{equation}
\rho\left(  z\right)  =\alpha+2\operatorname{Re}\left(  \beta z\right)
\text{, \quad}\alpha=a\left(  \oplus_{k}\lambda_{k}\right)  a^{\ast}\text{,
\ }\beta=a\left(  \oplus_{k}\mu_{k}\right)  a^{\ast}\text{, \ }a\in
M_{2,m},\text{ }2\left\vert \mu_{k}\right\vert \leq\lambda_{k} \label{ab}%
\end{equation}
for all $k$. Since $\rho\left(  i\right)  =\alpha-2\operatorname{Im}\left(
\beta\right)  $ and $\rho\left(  -i\right)  =\alpha+2\operatorname{Im}\left(
\beta\right)  $ (for $z=\pm i$), it follows that $\alpha=I_{2}$ and
$2\operatorname{Re}\left(  \beta z\right)  =\theta\left(  z\right)  $. In
particular, we have $2\operatorname{Re}\left(  \beta\right)  =\theta\left(
1\right)  $ and $2\operatorname{Im}\left(  \beta\right)  =\theta\left(
-i\right)  $. Therefore
\[
\beta=2^{-1}\theta\left(  1\right)  +i2^{-1}\theta\left(  -i\right)  =\left[
\begin{array}
[c]{cc}%
0 & 1\\
0 & 0
\end{array}
\right]  ,\text{ and }\rho\left(  z\right)  =I_{2}+2\operatorname{Re}\left[
\begin{array}
[c]{cc}%
0 & 1\\
0 & 0
\end{array}
\right]  z.
\]
Using (\ref{ab}), we obtain that the rows of the matrix $a$ have the following
constraints
\[
\sum_{k}\left\vert a_{jk}\right\vert ^{2}\lambda_{k}=1,\sum_{k}a_{1k}%
a_{2k}^{\ast}\lambda_{k}=0\text{ and }\sum_{k}\left\vert a_{jk}\right\vert
^{2}\mu_{k}=0,\sum_{k}a_{1k}a_{2k}^{\ast}\mu_{k}=1
\]
for $j=1,2$. Then
\begin{align*}
1  &  =\sum_{k}a_{1k}\left\vert \mu_{k}\right\vert ^{1/2}a_{2k}^{\ast
}\left\vert \mu_{k}\right\vert ^{1/2}e^{i\arg\left(  \mu_{k}\right)  }%
\leq\left(  \sum_{k}\left\vert a_{1k}\right\vert ^{2}\left\vert \mu
_{k}\right\vert \right)  ^{1/2}\left(  \sum_{k}\left\vert a_{2k}\right\vert
^{2}\left\vert \mu_{k}\right\vert \right)  ^{1/2}\\
&  \leq\frac{1}{2}\sum_{k}\left\vert a_{1k}\right\vert ^{2}\lambda_{k}%
=\frac{1}{2},
\end{align*}
a contradiction. Thus $\rho\left(  z\right)  \notin Z_{+}^{c}$. Actually,
$\rho\left(  z\right)  \notin\left(  \max Z_{+}\right)  _{2}$ holds too.
Indeed, based on Remark \ref{remMax}, we have
\[
\rho\left(  z\right)  +n^{-1}e_{2}=\left(  1+n^{-1}\right)  I_{2}%
+2\operatorname{Re}\left[
\begin{array}
[c]{cc}%
0 & 1\\
0 & 0
\end{array}
\right]  z,
\]
which again can not belong to $Z_{+}^{c}$. Hence $\rho\left(  z\right)
\notin\left(  \max Z_{+}\right)  _{2}$.

Finally, $X$ is a commutative $C^{\ast}$-algebra, therefore $\max X_{+}=\min
X_{+}$ \cite[Proposition 5.2]{PaulTT}, and it defines the original $C^{\ast}%
$-positivity of $M\left(  X\right)  _{+}$ (see Subsection \ref{subsecUQC}).
The spectrum of $\rho\left(  z\right)  $ consists of $0$, $2$ for all
$z\in\mathbb{T}$, which means that $\rho\left(  z\right)  \in M_{2}\left(
X\right)  _{+}$. Consequently, $\rho\left(  z\right)  \in M_{2}\left(
Z\right)  \cap\max X_{+}$ whereas $\rho\left(  z\right)  \notin\left(  \max
Z_{+}\right)  _{2}$. Whence $\max Z_{+}\neq M\left(  Z\right)  \cap\max X_{+}%
$. $\square$

Let us notify (see Section \ref{secInt}) the subspace $Z$ has a positive
linear map $Z\rightarrow M_{2}$, which does not admit a positive linear
extension to $X$. Below we resolve that phenomenon.

\subsection{The hereditary subsystems}

As we have just seen above, the equality $\max Z_{+}=M\left(  Z\right)
\cap\max X_{+}$ may fail indeed. Nonetheless, in some cases the equality
holds, which depends on the choice of the function subsystem $\left(
Z,e\right)  $. In that concern let us introduce the following definition.

\begin{definition}
\label{defS1}Let $\left(  X,e\right)  $ be a function systems with its
function subsystem $\left(  Z,e\right)  $. We say that $\left(  Z,e\right)  $
is a hereditary subsystem of $\left(  X,e\right)  $ if $x\leq z$ for some
$x\in X_{+}$ and $z\in Z_{+}$ implies that $x\in Z_{+}$.
\end{definition}

The class of all hereditary $C^{\ast}$-subalgebras (see \cite[3.2]{Mur}) is an
important class of the hereditary subsystems.

The subspace $Z$ generated by $\left\{  1,z,z^{\ast}\right\}  $ in the
$C^{\ast}$-algebra $X=C\left(  \mathbb{T}\right)  $ considered above is an
example of a non-hereditary subsystem. Namely, if $x_{\pm}=2+\operatorname{Re}%
\left(  z\right)  \pm\operatorname{Re}\left(  z^{2}\right)  $, which are
positive elements of $X$, and $y=x_{+}+x_{-}=2\left(  2+\operatorname{Re}%
\left(  z\right)  \right)  $, then $y\in Z_{+}$ whereas $x_{\pm}\notin Z_{+}$
and $x_{\pm}\leq y$.

The following simply assertion states a key property of the hereditary subsystems.

\begin{proposition}
\label{propH1}If $\left(  Z,e\right)  $ is a hereditary subsystem of a
function system $\left(  X,e\right)  $, then
\[
\max Z_{+}=M\left(  Z\right)  \cap\max X_{+}.
\]

\end{proposition}

\begin{proof}
Take $z\in M_{n}\left(  Z\right)  \cap\max X_{+}$. Using Remark \ref{remMax},
we deduce that $\left\{  z+k^{-1}e_{n}:k\in\mathbb{N}\right\}  \subseteq
X_{+}^{c}$. But $e\in Z$, therefore $\left\{  z+k^{-1}e_{n}\right\}  \subseteq
M_{n}\left(  Z\right)  _{h}\cap X_{+}^{c}$. Thus, we can assume that $z\in
M_{n}\left(  Z\right)  _{h}\cap X_{+}^{c}$. In this case, we have $z=a\left(
x_{1}\oplus\cdots\oplus x_{m}\right)  a^{\ast}$ for some $a\in M_{n,m}$ and
$\left\{  x_{k}\right\}  \subseteq X_{+}$. Notice that $z=\left[  \sum
_{k=1}^{m}a_{ik}a_{jk}^{\ast}x_{k}\right]  _{\left(  i,j\right)  }$, and we
put $z_{i}=\sum_{k=1}^{m}\left\vert a_{ik}\right\vert ^{2}x_{k}$ to be the
diagonal entries of $z$. One can easily be seen that $z_{i}\in Z_{+}$ and%
\[
\left\{  \left\vert a_{ik}\right\vert ^{2}x_{k}:1\leq k\leq m\right\}  \leq
z_{i},\quad1\leq i\leq n.
\]
Since $Z$ is a hereditary subsystem, it follows that $\left\{  x_{k}:1\leq
k\leq m\right\}  \subseteq Z_{+}$. It means that $z=a\left(  x_{1}\oplus
\cdots\oplus x_{m}\right)  a^{\ast}\in Z_{+}^{c}$. Whence $z\in\max Z_{+}$.
\end{proof}

\subsection{Hilbert function systems\label{subsecHFS}}

Let $H$ be a complex Hilbert space with its inner product $\left(  \cdot
,\cdot\right)  $. By an involution on $H$ we mean a $\ast$-linear mapping
$H\rightarrow H$, $\zeta\mapsto\zeta^{\ast}$ such that $\zeta^{\ast\ast}%
=\zeta$ and $\left(  \zeta^{\ast},\eta^{\ast}\right)  =\left(  \zeta
,\eta\right)  ^{\ast}$ for all $\zeta,\eta\in H$. In the case of $H=\ell
^{2}\left(  F\right)  $ the mapping $\zeta\mapsto\zeta^{\ast}$ with
$\zeta^{\ast}=\sum_{f\in F}\zeta_{f}^{\ast}f$ for $\zeta=\sum_{f\in F}%
\zeta_{f}f$ is a natural involution on $H$, where $\zeta_{f}=\left(
\zeta,f\right)  $, $f\in F$. The set of all hermitian vectors from a Hilbert
$\ast$-space $H$ is denoted by $H_{h}$. Notice that $H_{h}$ is a real Hilbert
space, for $\left(  \zeta_{,}\eta\right)  \in\mathbb{R}$ whenever $\zeta
,\eta\in H_{h}$.

The conjugate Hilbert space to $H$ is denoted by $\overline{H}$, whose vectors
are denoted by $\overline{\zeta}$, $\zeta\in H$. Thus $\lambda\overline{\zeta
}=\overline{\lambda^{\ast}\zeta}$ and $\left(  \overline{\zeta},\overline
{\eta}\right)  =\left(  \zeta,\eta\right)  ^{\ast}=\left(  \zeta^{\ast}%
,\eta^{\ast}\right)  $ for all $\zeta,\eta\in H$ and $\lambda\in\mathbb{C}$.
Since the canonical map $\psi:\overline{H}\rightarrow H^{\ast}$, $\psi\left(
\overline{\eta}\right)  =\left(  \cdot,\eta\right)  $ is an isometric
isomorphism, it follows that $\left(  H,\overline{H}\right)  $ is a dual pair
with the duality $\left\langle \zeta,\overline{\eta}\right\rangle =\left(
\zeta,\eta\right)  $, $\zeta,\eta\in H$. Moreover, it is a dual $\ast$-pair.
For any $\zeta,\eta\in H$, we have $\left\langle \zeta^{\ast},\overline{\eta
}\right\rangle =\left(  \zeta^{\ast},\eta\right)  =\left(  \zeta,\eta^{\ast
}\right)  ^{\ast}=\left\langle \zeta,\overline{\eta^{\ast}}\right\rangle
^{\ast}$, which means that the involution is weakly continuous. This means
that the involution on $\overline{H}$ induced by the pairing is of the form
$\overline{\eta}\mapsto\overline{\eta^{\ast}}$, i.e., $\overline{\eta}^{\ast
}=\overline{\eta^{\ast}}$(see Subsection \ref{subsecInv}). In particular,
$\left(  \overline{\zeta}^{\ast},\overline{\eta}^{\ast}\right)  =\left(
\overline{\zeta^{\ast}},\overline{\eta^{\ast}}\right)  =\left(  \zeta^{\ast
},\eta^{\ast}\right)  ^{\ast}=\left(  \zeta,\eta\right)  =\left(
\overline{\zeta},\overline{\eta}\right)  ^{\ast}$, $\zeta,\eta\in H$, which
means that $\overline{H}$ is a Hilbert $\ast$-space as well.

Fix a hermitian unit vector $e$ from $H$, that is, $\left(  H,e\right)  $ is a
unital space with the related dual $\ast$-pair $\left(  H,\overline{H}\right)
$. Since $\overline{e}^{\ast}=\overline{e^{\ast}}=\overline{e}$, it follows
that $\left(  \overline{H},\overline{e}\right)  $ is a unital Hilbert $\ast
$-space either. The following closed (or $\sigma\left(  H,\overline{H}\right)
$-closed) cone
\[
\mathfrak{c}=\left\{  \zeta\in H_{h}:\left\Vert \zeta\right\Vert \leq\sqrt
{2}\left(  \zeta,e\right)  \right\}
\]
in $H$ is a separated, unital cone with its state space $S\left(
\mathfrak{c}\right)  =\operatorname{ball}\left(  \overline{H_{h}^{e}}\right)
+\overline{e}$ (see \cite[Lemma 3.1]{Dohs}), where $H_{h}^{e}$ denotes the
hermitian part of the orthogonal complement of $e$ in $H$, namely $H_{h}%
^{e}=H_{h}\cap e^{\perp}$. Thus, $\mathfrak{c}\cap\mathfrak{-c}=\left\{
0\right\}  $, $\mathfrak{c}-e$ is an absorbent set in $H_{h}$ and
$-e\leq\operatorname{ball}\left(  H_{h}^{e}\right)  \leq e$ with respect to
the order in $H_{h}$ defined by $\mathfrak{c}$. Recalling the orthogonal
decomposition $H_{h}=H_{h}^{e}\oplus\mathbb{R}e$, one can verify that the unit
norm is equivalent to the Hilbert space norm. Thus $\left(  H,e\right)  $ is a
function system with its cone $\mathfrak{c}$ of positive elements called a
Hilbert function system. By symmetry we have the unital cones $\overline
{\mathfrak{c}}=\left\{  \overline{\zeta}\in\overline{H}_{h}:\left\Vert
\overline{\zeta}\right\Vert \leq\sqrt{2}\left(  \overline{\zeta},\overline
{e}\right)  \right\}  $ in $\left(  \overline{H},\overline{e}\right)  $ with
$S\left(  \overline{\mathfrak{c}}\right)  =\operatorname{ball}\left(
H_{h}^{e}\right)  +e$. Thus $S\left(  \overline{\mathfrak{c}}\right)
\subseteq\mathfrak{c}$ and $S\left(  \mathfrak{c}\right)  \subseteq
\overline{\mathfrak{c}}$.

A closed subspace $Z\subseteq H$ containing $e$ defines a function subsystem
$\left(  Z,e\right)  $ of $\left(  H,e\right)  $ with its cone $\mathfrak{c}%
_{Z}=\mathfrak{c}\cap H_{h}$, that is, $\left(  Z,e\right)  $ is in turn a
Hilbert function system. It turns out $\left(  Z,e\right)  $ is not a
hereditary subsystem apart from the trivial cases.

\textbf{Example. }Suppose $H=\mathbb{C}^{3}$ with its standard bases $\left\{
\mathbf{i},\mathbf{j},\mathbf{k}\right\}  $ and put $e=\mathbf{k}$ defining
the $z$-axis $Z=\mathbb{C}e$. Notice that $H_{h}=\mathbb{R}^{3}$,
$Z_{h}=\mathbb{R}e$, $H_{h}^{e}=\mathbb{R}\mathbf{i}\mathbb{\oplus
R}\mathbf{j}$ and $\operatorname{ball}H_{h}^{e}=\mathbb{D}$ is the unit closed
disk of the $xy$-plane centered at the origin. Take $\zeta=\left(
2^{-1},0,2^{-1}\right)  \in H_{h}$. Then $\zeta=\zeta_{0}+2^{-1}e$ with
$\zeta_{0}=\left(  2^{-1},0,0\right)  \in\mathbb{D}$ ($\left\Vert \zeta
_{0}\right\Vert =2^{-1}$). In this case, we have $\left\Vert \zeta\right\Vert
=\left(  \left\Vert \zeta_{0}\right\Vert ^{2}+\left\Vert 2^{-1}e\right\Vert
^{2}\right)  ^{1/2}=2^{-1/2}=\sqrt{2}/2=\sqrt{2}\left(  \zeta,e\right)  $,
that is, $\zeta\in\mathfrak{c}$. Moreover, $e-\zeta=-\zeta_{0}+2^{-1}e$ and
$\left\Vert e-\zeta\right\Vert =\left(  \left\Vert \zeta_{0}\right\Vert
^{2}+\left\Vert 2^{-1}e\right\Vert ^{2}\right)  ^{1/2}=\sqrt{2}\left(
e-\zeta,e\right)  $, which means that $e-\zeta\in\mathfrak{c}$. Thus
$0\leq\zeta\leq e$ holds in $H_{h}$ but $\zeta\notin Z_{h}$ whereas $e\in
Z_{h}$. Hence $\left(  Z,e\right)  $ is a function subsystem of $\left(
H,e\right)  $ which is not hereditary (see Definition \ref{defS1}).
$\ \square$

Now we prove that every function subsystem of a Hilbert function system
possesses the property on the max-quantization. Firstly, we claim that (see
\cite{Dohs}, \cite{DohsA})
\[
\left(  \min\mathfrak{c}\right)  \cap M_{n}\left(  H\right)  _{h}=\left\{
\zeta\in M_{n}\left(  H\right)  _{h}:\left\Vert a^{\ast}\zeta a\right\Vert
\leq\sqrt{2}\left(  a^{\ast}\zeta a,e\right)  ,a\in M_{n,1}\right\}  ,\quad
n\in\mathbb{N}\text{.}%
\]
Take $\zeta\in M_{n}\left(  H\right)  _{h}$. Taking into account that
$\min\mathfrak{c}=S\left(  \mathfrak{c}\right)  ^{\boxdot}$, we conclude that
$\zeta\in\min\mathfrak{c}$ iff $\left\langle \left\langle \zeta,\overline
{\eta_{0}}+\overline{e}\right\rangle \right\rangle \geq0$ in $M_{n}$ for all
$\eta_{0}\in\operatorname{ball}\left(  H_{h}^{e}\right)  $, which is
equivalent to $\left(  \left\langle \left\langle \zeta,\overline{\eta_{0}%
}+\overline{e}\right\rangle \right\rangle a,a\right)  \ge0$. But $\left(
\left\langle \left\langle \zeta,\overline{\eta_{0}}+\overline{e}\right\rangle
\right\rangle a,a\right)  =\left\langle a^{\ast}\zeta a,\overline{\eta_{0}%
}+\overline{e}\right\rangle $, $a\in M_{n,1}$, therefore $\zeta\in
\min\mathfrak{c}$ iff $a^{\ast}\zeta a\in S\left(  \mathfrak{c}\right)
^{\boxdot}\cap H$ for all $a\in M_{n,1}$. But $S\left(  \mathfrak{c}\right)
^{\boxdot}\cap H=\mathfrak{c}$ by the Unital Bipolar Theorem \ref{tUBP}. Hence
$\zeta\in\min\mathfrak{c}$ iff $a^{\ast}\zeta a\in\mathfrak{c}$ for all $a\in
M_{n,1}$. In particular, if $\left(  Z,e\right)  $ is a closed function
subsystem then%
\begin{align*}
\left(  \min\mathfrak{c}\right)  \cap M_{n}\left(  Z\right)  _{h}  &
=\left\{  \eta\in M_{n}\left(  Z\right)  _{h}:\left\Vert a^{\ast}\eta
a\right\Vert \leq\sqrt{2}\left(  a^{\ast}\eta a,e\right)  ,a\in M_{n,1}%
\right\} \\
&  =\left(  \min\mathfrak{c}_{Z}\right)  \cap M_{n}\left(  Z\right)
_{h},\quad n\in\mathbb{N}\text{.}%
\end{align*}
Hence $\left(  \min\mathfrak{c}\right)  \cap M\left(  Z\right)  _{h}%
=\min\mathfrak{c}_{Z}$ holds.

\begin{proposition}
\label{propHFS}If $\left(  Z,e\right)  $ is a function subsystem of a Hilbert
function system $\left(  H,e\right)  $, then $\left(  \max\mathfrak{c}\right)
\cap M\left(  Z\right)  _{h}=\max\mathfrak{c}_{Z}$ holds.
\end{proposition}

\begin{proof}
Since $\min\overline{\mathfrak{c}}_{\overline{Z}}\subseteq\min\overline
{\mathfrak{c}}$ in $M\left(  \overline{H}\right)  $, it follows that
\[
\left(  \max\mathfrak{c}\right)  \cap M\left(  Z\right)  _{h}=\left(
\min\overline{\mathfrak{c}}\right)  ^{\boxdot}\cap M\left(  Z\right)
_{h}\subseteq\left(  \min\overline{\mathfrak{c}}_{\overline{Z}}\right)
^{\boxdot}\cap M\left(  Z\right)  _{h}=\left(  Z,\overline{Z}\right)
\text{-}\left(  \min\overline{\mathfrak{c}}_{\overline{Z}}\right)  ^{\boxdot}%
\]
(see \cite[Proposition 4.1]{Dohs}), where $\left(  Z,\overline{Z}\right)
$-$\left(  \min\overline{\mathfrak{c}}_{\overline{Z}}\right)  ^{\boxdot}$ is
the quantum polar of $\min\overline{\mathfrak{c}}_{\overline{Z}}$ with respect
to the matrix duality of the dual $\ast$-pair $\left(  Z,\overline{Z}\right)
$. Using again min and max duality property \cite[Proposition 4.1]{Dohs}
applied to the dual $\ast$-pair $\left(  Z,\overline{Z}\right)  $, we conclude
that $\left(  Z,\overline{Z}\right)  $-$\left(  \min\overline{\mathfrak{c}%
}_{\overline{Z}}\right)  ^{\boxdot}=\max\mathfrak{c}_{Z}$. Hence $\left(
\max\mathfrak{c}\right)  \cap M\left(  Z\right)  _{h}\subseteq\max
\mathfrak{c}_{Z}$.

Conversely, if $\mathfrak{c}_{Z}^{c}$ is the quantum cone generated by
$\mathfrak{c}_{Z}$ in $M\left(  Z\right)  $, then
\[
\mathfrak{c}_{Z}^{c}\subseteq\mathfrak{c}^{c}\cap M\left(  Z\right)
_{h}\subseteq\left(  \max\mathfrak{c}\right)  \cap M\left(  Z\right)  _{h}.
\]
Note that $\max\mathfrak{c}_{Z}=\left(  \mathfrak{c}_{Z}^{c}\right)  ^{-}$ is
the $\mathfrak{s}\left(  Z,\overline{Z}\right)  $-closure of $\mathfrak{c}%
_{Z}^{c}$. Since $\mathfrak{s}\left(  Z,\overline{Z}\right)  \preceq
\mathfrak{s}\left(  H,\overline{H}\right)  |M\left(  Z\right)  $, $\left(
M_{n}\left(  Z\right)  ,\mathfrak{s}\left(  H,\overline{H}\right)
|M_{n}\left(  Z\right)  \right)  ^{\prime}=M_{n}\left(  \overline{H}\right)
|M_{n}\left(  \overline{Z}\right)  =M_{n}\left(  \overline{Z}\right)  $,
$n\in\mathbb{N}$, and $\max\mathfrak{c}$ is an $\mathfrak{s}\left(
H,\overline{H}\right)  $-closed, convex subset, it follows that $\left(
\max\mathfrak{c}\right)  \cap M\left(  Z\right)  _{h}$ is $\mathfrak{s}\left(
Z,\overline{Z}\right)  $-closed. Optionally, one can use the actual equality
$\mathfrak{s}\left(  Z,\overline{Z}\right)  =\mathfrak{s}\left(
H,\overline{H}\right)  |M\left(  Z\right)  $, which is due to the fact a
closed subspace of a Hilbert space is complemented. Therefore $\max
\mathfrak{c}_{Z}\subseteq\left(  \max\mathfrak{c}\right)  \cap M\left(
Z\right)  _{h}$. Whence $\left(  \max\mathfrak{c}\right)  \cap M\left(
Z\right)  _{h}=\max\mathfrak{c}_{Z}$.
\end{proof}

\subsection{Positive Extension Theorem}

Recall that $M_{n}\left(  \mathbb{C}\right)  $ is the dual space of the trace
class matrix space $T_{n}\left(  \mathbb{C}\right)  $. The relevant dual
$\ast$-pairing is given by
\begin{equation}
\left\langle \cdot,\cdot\right\rangle :T_{n}\left(  \mathbb{C}\right)  \times
M_{n}\left(  \mathbb{C}\right)  \rightarrow\mathbb{C},\quad\left\langle
b,a\right\rangle =\operatorname{tr}(ba^{\mathrm{t}}). \label{tr1}%
\end{equation}
Note that the cone $T_{n}\left(  \mathbb{C}\right)  $ consists of all
semi-positive matrices. In addition, the identity matrix $n^{-1}I_{n}$ is an
order unit for $T_{n}\left(  \mathbb{C}\right)  $. Now we state the following result.

\begin{proposition}
\label{propT1}Let $\left(  X,e\right)  $ be a function system with its order
unit $e$. Then $X\otimes T_{n}\left(  \mathbb{C}\right)  $ is a function
system with its order unit $e\otimes n^{-1}I_{n}$. In particular, $e\otimes
n^{-1}I_{n}$ is an interior point of the cone $(X\otimes T_{n}\left(
\mathbb{C}\right)  )_{+}$.
\end{proposition}

\begin{proof}
For brevity, we set $T=T_{n}\left(  \mathbb{C}\right)  $, $M=M_{n}\left(
\mathbb{C}\right)  $, and $e_{n}=e\otimes n^{-1}I_{n}$. Thus $M=T^{\ast}$,
$X\otimes T$ is a $\ast$-normed space with $\left\Vert e_{n}\right\Vert
=\left\Vert e\right\Vert \left\Vert n^{-1}I_{n}\right\Vert _{1}=1$. Moreover,
$\left(  X\otimes T\right)  ^{\ast}=\left(  X\widehat{\otimes}T\right)
^{\ast}$ and $\left(  X\otimes T\right)  _{h}^{\ast}$ is identified with
$\mathcal{B}(X,M)_{h}$. We come up with the dual $\ast$-pair $\left(  X\otimes
T,\mathcal{B}(X,M)\right)  $ thanks to Lemma \ref{lemT1}. First, take a
nonzero $\phi\in(X\otimes T)_{+}^{\perp}$ (see (\ref{cone})) and prove that
$\left\langle e_{n},\phi\right\rangle >0$. One can assume that $\left\Vert
\phi\right\Vert =1$. In fact, based on Lemma \ref{lemT1}, we consider
$t=\theta^{-1}(\phi)$, which belongs to the cone $\mathcal{B}(X,M)_{+}$ and
$\left\Vert t\right\Vert =\left\Vert \phi\right\Vert =1$. Since the original
norm of $X$ is equivalent to the order norm $\left\Vert \cdot\right\Vert _{e}$
defined by $e$, we deduce that $\varepsilon\operatorname{ball}X\subseteq
\operatorname{ball}\left\Vert \cdot\right\Vert _{e}$ holds for some
$\varepsilon>0$. It follows that $\left\vert \left\langle \varepsilon
\operatorname{ball}X,S_{X}\right\rangle \right\vert \leq1$, which in turn
implies that $\left\langle \varepsilon\operatorname{ball}X_{h},S_{X}%
\right\rangle \subseteq\mathbb{R}$ and $\left\vert \left\langle \varepsilon
\operatorname{ball}X_{h},S_{X}\right\rangle \right\vert \leq1=\left\langle
e,S_{X}\right\rangle $, where $S_{X}=S\left(  X_{+}\right)  $ as introduced in
Subsection \ref{subsec-FS}. Thus $\left\langle \varepsilon^{-1}e\pm
\operatorname{ball}X_{h},S_{X}\right\rangle \geq0$ holds. By Lemma
\ref{lemU1}, we conclude that $-\varepsilon^{-1}e\leq\operatorname{ball}%
X_{h}\leq\varepsilon^{-1}e$. Taking into account the positivity property of
$t$, we get $t\left(  e\right)  \geq0$ and $-\varepsilon^{-1}t\left(
e\right)  \leq t\left(  \operatorname{ball}X_{h}\right)  \leq\varepsilon
^{-1}t\left(  e\right)  $ holds in the matrix algebra $M$, that is,
$\sup\left\Vert t\left(  \operatorname{ball}X_{h}\right)  \right\Vert
\leq\varepsilon^{-1}\left\Vert t\left(  e\right)  \right\Vert $. But
$\operatorname{ball}X_{h}\subseteq\operatorname{ball}X\subseteq
2\operatorname{ball}X_{h}$, therefore
\[
1=\left\Vert t\right\Vert =\sup\left\Vert t\left(  \operatorname{ball}%
X\right)  \right\Vert \leq2\sup\left\Vert t\left(  \operatorname{ball}%
X_{h}\right)  \right\Vert \leq2\varepsilon^{-1}\left\Vert t\left(  e\right)
\right\Vert .
\]
Thus $t\left(  e\right)  \geq0$ with $\left\Vert t\left(  e\right)
\right\Vert \geq2^{-1}\varepsilon$. Using (\ref{Tt}) and (\ref{tr1}), we
obtain that
\[
\left\vert \left\langle e_{n},\phi\right\rangle \right\vert =\left\vert
\left\langle e_{n},\theta\left(  t\right)  \right\rangle \right\vert
=n^{-1}\left\vert \left\langle I_{n},t\left(  e\right)  \right\rangle
\right\vert =n^{-1}\left\vert \operatorname{tr}(I_{n}t(e)^{\mathrm{t}%
})\right\vert =n^{-1}\operatorname{tr}(t(e))\geq\left(  2n\right)
^{-1}\varepsilon.
\]
Moreover, $\phi\geq0$ and $e_{n}\in(X\otimes T)_{+}$. Hence $\left\langle
e_{n},\phi\right\rangle \geq\left(  2n\right)  ^{-1}\varepsilon$ whenever
$\left\Vert \phi\right\Vert =1$.

Now take any $u\in\left(  X\otimes T\right)  _{h}$ with $\left\Vert
u\right\Vert <\left(  2n\right)  ^{-1}\varepsilon$, and a unit vector $\phi
\in(X\otimes T)_{+}^{\perp}$. Since $\left\langle -u,\phi\right\rangle
\leq\left\vert \left\langle -u,\phi\right\rangle \right\vert \leq\left\Vert
u\right\Vert <\left(  2n\right)  ^{-1}\varepsilon\leq\left\langle e_{n}%
,\phi\right\rangle $, it follows that $\left\langle e_{n}+u,\phi\right\rangle
=\left\langle e_{n},\phi\right\rangle +\left\langle u,\phi\right\rangle >0$.
That is $\left\langle e_{n}+\left(  2n\right)  ^{-1}\varepsilon
\operatorname{ball}\left(  X\otimes T\right)  _{h},(X\otimes T)_{+}^{\perp
}\right\rangle >0$. Using the Bipolar Theorem \ref{propBP} with the closure
property, we obtain that
\begin{equation}
e_{n}+\left(  3n\right)  ^{-1}\varepsilon\operatorname{ball}\left(  X\otimes
T\right)  _{h}\subseteq(X\otimes T)_{+}, \label{ep}%
\end{equation}
which means that $(X\otimes T)_{+}-e_{n}$ absorbs $\left(  X\otimes T\right)
_{h}$. Thus $(X\otimes T)_{+}$ is a weakly closed, unital cone with respect to
the dual $\ast$-pair $\left(  X\otimes T,\mathcal{B}(X,M)\right)  $. Put
\[
S_{n}=(X\otimes T)_{+}^{\perp}\cap\mathcal{B}(X,M)_{e_{n}}%
\]
to be the state space of the cone $(X\otimes T)_{+}$. By Unital Bipolar
Theorem \ref{tUBP}, we have $(X\otimes T)_{+}=S_{n}^{\perp}$ and $e_{n}$ is an
order unit for $(X\otimes T)_{+}$. The state space $S_{n}$ generates its own
order norm $\left\Vert \cdot\right\Vert _{e_{n}}$ of the absolute polar
$S_{n}^{\circ}$ denoted by $\left\Vert \cdot\right\Vert _{n}$. Using
(\ref{ep}), we deduce that $1+\left(  3n\right)  ^{-1}\varepsilon\left\langle
\operatorname{ball}\left(  X\otimes T\right)  _{h},S_{n}\right\rangle \geq0$,
which means that
\[
\operatorname{ball}\left\Vert \cdot\right\Vert =\operatorname{ball}\left(
X\otimes T\right)  \subseteq2\operatorname{ball}\left(  X\otimes T\right)
_{h}\subseteq6n\varepsilon^{-1}S_{n}^{\circ}=6n\varepsilon^{-1}%
\operatorname{ball}\left\Vert \cdot\right\Vert _{n}.
\]
Hence $\left\Vert \cdot\right\Vert _{n}\leq k\left\Vert \cdot\right\Vert $
holds on $X\otimes T$ for some $k>0$. In particular, $\left(  X\otimes
T,\left\Vert \cdot\right\Vert _{n}\right)  ^{\ast}\subseteq\left(  X\otimes
T,\left\Vert \cdot\right\Vert \right)  ^{\ast}=\left(  X\otimes T\right)
^{\ast}$.

Actually, $\left(  X\otimes T,\left\Vert \cdot\right\Vert _{n}\right)  ^{\ast
}=\left(  X\otimes T\right)  ^{\ast}$. Indeed, take a nonzero $\phi\in\left(
X\otimes T\right)  ^{\ast}$. Since $\left(  X\otimes T\right)  ^{\ast
}=\mathcal{B}\left(  X,M\right)  $ and $\left(  X\otimes T,\mathcal{B}%
(X,M)\right)  $ is a dual $\ast$-pair, we obtain that $\phi=\operatorname{Re}%
\phi+i\operatorname{Im}\phi$, that is, we can assume that $\phi\in\left(
X\otimes T\right)  _{h}^{\ast}$ and $\phi=\sum_{j}a_{j}\odot\varphi_{j}$ is a
finite-rank operator from $\mathcal{B}\left(  X,M\right)  $ with $a_{j}\in
M_{h}$ and $\varphi_{j}\in X_{h}^{\ast}$. In particular, we can assume that
$\phi=a\odot\varphi$ with $a\in M_{h}$ and $\varphi\in X_{h}^{\ast}$. But
$a=a_{1}-a_{2}$ and $\varphi=\varphi_{1}-\varphi_{2}$ for some positive
$a_{i}$ and $\varphi_{i}$, that is, we can assume that $a\in M_{+}$ and
$\varphi\in X_{+}^{\perp}$. In this case, $\phi\left(  X_{+}\right)
=\left\langle X_{+},\varphi\right\rangle a\geq0$, that is, $\phi\in(X\otimes
T)_{+}^{\perp}$. But
\[
\left\langle e_{n},\phi\right\rangle =\left\langle n^{-1}I_{n},\left\langle
e,\varphi\right\rangle a\right\rangle =n^{-1}\left\langle e,\varphi
\right\rangle \operatorname{tr}\left(  a\right)  >0,
\]
therefore $\left\langle e_{n},\phi\right\rangle ^{-1}\phi\in(X\otimes
T)_{+}^{\perp}\cap\mathcal{B}(X,M)_{e_{n}}=S_{n}$. This implies $\left\langle
e_{n},\phi\right\rangle ^{-1}\phi\in\left(  X\otimes T,\left\Vert
\cdot\right\Vert _{n}\right)  ^{\ast}$, as the norm $\|\cdot\|_{n}$ is induced
by $S_{n}$.

Hence $\left(  X\otimes T,\left\Vert \cdot\right\Vert _{n}\right)  ^{\ast
}=\left(  X\otimes T\right)  ^{\ast}$. Using Lemma \ref{lemEq}, we conclude
that $\left\Vert \cdot\right\Vert _{n}\sim\left\Vert \cdot\right\Vert $, which
means that $X\otimes T$ is a function system. In particular, $e_{n}$ is an
interior point of the cone $(X\otimes T)_{+}$ by virtue of Corollary
\ref{corFS1}.
\end{proof}

The main result of this section is the following Positive Extension Theorem.

\begin{theorem}
\label{thS}Let $\left(  X,e\right)  $ be a function system, and let $\left(
Z,e\right)  $ be its function subsystem such that $\max Z_{+}=M\left(
Z\right)  \cap\max X_{+}$. Then every positive linear map $s:Z\rightarrow
M_{n}$ admits a positive linear extension $t:X\rightarrow M_{n}$.
\end{theorem}

\begin{proof}
As above we set $T=T_{n}\left(  \mathbb{C}\right)  $ and $M=T_{n}\left(
\mathbb{C}\right)  $. Since $s\in\mathcal{B}\left(  Z,M\right)  _{+}$, it
follows that $\varphi=\theta(s)$ is a positive linear functional on $Z\otimes
T$ by virtue of Lemma \ref{lemT1}. Since $T$ is finite-dimensional and
$Z\subseteq X$, the embedding $\iota:Z\otimes T\rightarrow X\otimes T$ holds
in the sense of the norm equivalence. The image $\iota(Z\otimes T)$ being
identified with $Z\otimes T$ is a $\ast$-subspace of $X\otimes T$. By
Proposition \ref{propT1}, $\left(  X\otimes T,e_{n}\right)  $ is a function
system, where $e_{n}=e\otimes n^{-1}I_{n}$. By the assumption, $\left(
Z\otimes T,e_{n}\right)  $ turns out to be its function subsystem. Namely,
using Lemma \ref{lemMX}, we derive that
\begin{align*}
\left(  Z\otimes T\right)  _{+}  &  =\left(  \sum M_{+}\otimes Z_{+}\right)
^{-}=\left(  \max Z_{+}\right)  _{n}=M_{n}\left(  Z\right)  _{h}\cap\left(
\max X_{+}\right)  _{n}\\
&  =\left(  Z\otimes T\right)  _{h}\cap\left(  X\otimes T\right)  _{+},
\end{align*}
that is, $\left(  Z\otimes T,e_{n}\right)  $ is a function subsystem of
$\left(  X\otimes T,e_{n}\right)  $. Using Extension Theorem \ref{thExt}, we
obtain that $\varphi$ has a positive extension $\psi$ on $X\otimes T$, which
is bounded by Corollary \ref{corFS2}. Thus $\psi\in(X\otimes T)_{+}^{\ast}$.
Using again Lemma \ref{lemT1}, we obtain $t=\theta^{-1}\left(  \psi\right)
\in\mathcal{B}\left(  X,M\right)  _{+}$. Given any $z\in Z$, for each $b\in T$
we obtain (see (\ref{Tt}))
\[
\left\langle b,t\left(  z\right)  \right\rangle =\left\langle \iota\left(
z\otimes b\right)  ,\psi\right\rangle =\left\langle \iota(z\otimes
b),\varphi\circ\iota^{-1}\right\rangle =\left\langle z\otimes b,\varphi
\right\rangle =\left\langle b,s\left(  z\right)  \right\rangle ,
\]
that is, $t$ is a positive extension of $s$.
\end{proof}

\begin{remark}
The assertion is also true for a local function system (see \cite{DLob}) with
its filter base of closed, unital cones. Namely, every local positive linear
map $s:Z\rightarrow M_{n}$ admits a local positive linear extension
$t:X\rightarrow M_{n}$. We skip the details.
\end{remark}

\begin{corollary}
\label{corS1}Let $\left(  X,e\right)  $ be a function system, with its
hereditary function subsystem $Z$. Then every positive linear map
$s:Z\rightarrow M_{n}$ admits a positive linear extension $t:X\rightarrow
M_{n}$.
\end{corollary}

\begin{proof}
One needs to use Proposition \ref{propH1} and Theorem \ref{thS}.
\end{proof}

In particular, if $\mathcal{A}$ is a unital $C^{\ast}$-algebra,
$\mathcal{Z\subseteq A}$ its hereditary $C^{\ast}$-subalgebra, then every
positive linear map $s:\mathcal{Z}\rightarrow M_{n}$ admits a positive linear
extension $t:\mathcal{A}\rightarrow M_{n}$ thanks to Corollary \ref{corS1}.

\begin{corollary}
If $\left(  H,e\right)  $ is a Hilbert function system, with its closed
function subsystem $\left(  Z,e\right)  $, then every positive linear map
$s:Z\rightarrow M_{n}$ admits a positive linear extension $t:H\rightarrow
M_{n}$.
\end{corollary}

\begin{proof}
One needs to apply Proposition \ref{propHFS} and Theorem \ref{thS}.
\end{proof}

\section{The weak quantum system of the weak $\ast$-topology}

In this section we investigate the weak quantum system corresponding to the
weak quantum $\ast$-topology. It is proved that the local order of the weak
$\ast$-topology admits only one quantization within the category of quantum systems.

\subsection{The weak quantum $\ast$-topology}

Let $(X,Y)$ be a dual $\ast$-pair of vector spaces with the unital $\ast
$-vector space $\left(  X,e\right)  $. Recall that the weak quantum topology
$\mathfrak{s}\left(  X,Y\right)  $ (see Subsection \ref{subsecQTD})
corresponding to the dual pair $\left(  X,Y\right)  $ has the defining family
$\left\{  p_{y}:y\in M\left(  Y\right)  \right\}  $ of matrix seminorms with
$p_{y}\left(  x\right)  =\left\Vert \left\langle \left\langle x,y\right\rangle
\right\rangle \right\Vert $, $x\in M\left(  X\right)  $. Notice that
$\operatorname{ball}p_{y}=\left\{  y\right\}  ^{\odot}$ and $\max\{p_{y}%
,p_{z}\}=p_{y\oplus z}$ for all $y,z\in M\left(  Y\right)  $. Thus, the
operator polars $\left\{  y\right\}  ^{\odot}$, $y\in M\left(  Y\right)  $
form a neighborhood filter base of the origin in $M\left(  X\right)  $. Since
\[
p_{y}\left(  x\right)  =\left\Vert \left\langle \left\langle x,y\right\rangle
\right\rangle \right\Vert \leq2\max\{\left\Vert \langle\langle
x,\operatorname{Re}y\rangle\rangle\right\Vert ,\left\Vert \langle\langle
x,\operatorname{Im}y\rangle\rangle\right\Vert \}=2p_{\operatorname{Re}%
y\oplus\operatorname{Im}y}\left(  x\right)  ,\quad x\in M\left(  X\right)  ,
\]
it follows that $\left\{  p_{y}:y\in M\left(  Y\right)  _{h}\right\}  $ is a
defining family of matrix seminorms of $\mathfrak{s}\left(  X,Y\right)  $.
Moreover,
\[
p_{y}\left(  x^{\ast}\right)  =\left\Vert \left\langle \left\langle x^{\ast
},y\right\rangle \right\rangle \right\Vert =\left\Vert \left\langle
\left\langle x^{\ast},y\right\rangle \right\rangle ^{\ast}\right\Vert
=\left\Vert \left\langle \left\langle x,y^{\ast}\right\rangle \right\rangle
\right\Vert =\left\Vert \left\langle \left\langle x,y\right\rangle
\right\rangle \right\Vert =p_{y}\left(  x\right)  ,\quad x\in M\left(
X\right)
\]
whenever $y\in M\left(  Y\right)  _{h}$. Thus $\mathfrak{s}\left(  X,Y\right)
$ is a quantum $\ast$-topology on $X$.

\begin{lemma}
\label{lemWQT}The quantum $\ast$-topology $\mathfrak{s}(X,Y)$ has the defining
family $\left\{  p_{y}:y\in M\left(  Y\right)  _{he}\right\}  $ of matrix
$\ast$-seminorms. Thus $\{\varepsilon\operatorname{ball}p_{y}:\varepsilon
>0,y\in M(Y)_{he}\}$ is a neighborhood filter base of the origin in $M\left(
Y\right)  $ defining $\mathfrak{s}(X,Y)$.
\end{lemma}

\begin{proof}
Take $z\in M_{n}\left(  Y\right)  $. Then $\left\langle \left\langle
e,z\right\rangle \right\rangle \in M_{n}$ and it has the polar decomposition
$\left\langle \left\langle e,z\right\rangle \right\rangle =\mu\left\vert
\left\langle \left\langle e,z\right\rangle \right\rangle \right\vert $ with a
unitary $\mu$. Put $y=\mu^{\ast}z$. Then $\left\langle \left\langle
e,y\right\rangle \right\rangle =\mu^{\ast}\left\langle \left\langle
e,z\right\rangle \right\rangle =\left\vert \left\langle \left\langle
e,z\right\rangle \right\rangle \right\vert \geq0$, $\left\langle \left\langle
e,\operatorname{Re}y\right\rangle \right\rangle =\operatorname{Re}\left\langle
\left\langle e,y\right\rangle \right\rangle =\left\langle \left\langle
e,y\right\rangle \right\rangle $, $\left\langle \left\langle
e,\operatorname{Im}y\right\rangle \right\rangle =\operatorname{Im}\left\langle
\left\langle e,y\right\rangle \right\rangle =0$, and
\[
p_{z}\left(  x\right)  =\left\Vert \left\langle \left\langle x,z\right\rangle
\right\rangle \right\Vert =\left\Vert \left\langle \left\langle x,\mu
y\right\rangle \right\rangle \right\Vert =\left\Vert \left(  I\otimes
\mu\right)  \left\langle \left\langle x,y\right\rangle \right\rangle
\right\Vert \leq p_{y}\left(  x\right)  \leq2p_{\operatorname{Re}%
y\oplus\operatorname{Im}y}\left(  x\right)  ,\quad x\in M\left(  X\right)  ,
\]
where $\left\langle \left\langle e,\operatorname{Re}y\oplus\operatorname{Im}%
y\right\rangle \right\rangle =\left\langle \left\langle e,y\right\rangle
\right\rangle \oplus0\geq0$. Thus the matrix seminorms $p_{y}$ with $y\in
M\left(  Y\right)  _{h}$, $\left\langle \left\langle e,y\right\rangle
\right\rangle \geq0$ define the quantum $\ast$-topology $\mathfrak{s}(X,Y)$.

Now take $z\in M_{n}\left(  Y\right)  _{h}$ with $a=\left\langle \left\langle
e,z\right\rangle \right\rangle \geq0$, and assume additionally that $a$ is
invertible. Put $y=a^{-1/2}za^{-1/2}$. Then $\left\langle \left\langle
e,y\right\rangle \right\rangle =I_{n}$, that is, $y\in M\left(  Y\right)
_{he}$, and
\[
p_{z}\left(  x\right)  =\left\Vert \left\langle \left\langle x,a^{1/2}%
ya^{1/2}\right\rangle \right\rangle \right\Vert =\left\Vert \left(  I\otimes
a^{1/2}\right)  \left\langle \left\langle x,y\right\rangle \right\rangle
\left(  I\otimes a^{1/2}\right)  \right\Vert \leq\left\Vert a\right\Vert
p_{y}\left(  x\right)  ,\quad x\in M\left(  X\right)  .
\]
If $a=\left\langle \left\langle e,z\right\rangle \right\rangle $ is not
invertible, we use the argument from the proof of \cite[Lemma 3.1]{DSbM}.
Namely, $a=\gamma^{\ast}\left(  r_{1}\oplus r_{2}\oplus\cdots\oplus
r_{n}\right)  \gamma$ thanks to the finite-dimensional spectral theorem, where
$r_{1}\geq r_{2}\geq\cdots\geq r_{n}\geq0$ are the eigenvalues of the positive
matrix $a$, and $\gamma\in M_{n}$ is a unitary. By assumption, $r_{1}%
=\left\Vert a\right\Vert $ and $r_{k}>r_{k+1}=\cdots=r_{n}=0$ for a certain
$k$, $k\geq1$. Take $y\in Y_{h}$ with $\left\langle e,y\right\rangle =1$, that
is, $y\in M_{1}\left(  Y\right)  _{he}$. Put
\begin{equation}
u=\gamma z\gamma^{\ast}+0_{k}\oplus2^{-1}y^{\oplus\left(  n-k\right)  }\in
M_{n}\left(  Y\right)  _{h}. \label{uyo}%
\end{equation}
Notice that
\begin{align*}
\left\langle \left\langle e,u\right\rangle \right\rangle  &  =\gamma
\left\langle \left\langle e,z\right\rangle \right\rangle \gamma^{\ast}%
+0_{k}\oplus2^{-1}\left\langle \left\langle e,y^{\oplus\left(  n-k\right)
}\right\rangle \right\rangle =\gamma a\gamma^{\ast}+0_{k}\oplus2^{-1}I_{n-k}\\
&  =r_{1}\oplus\cdots\oplus r_{n}+0_{k}\oplus2^{-1}I_{n-k}=r_{1}\oplus
\cdots\oplus r_{k}\oplus2^{-1}I_{n-k},
\end{align*}
and it turns out to be an invertible, positive matrix. Put
\[
b=\sqrt{r_{1}}\oplus\cdots\oplus\sqrt{r_{k}}\oplus2^{-1/2}I_{n-k}%
\quad\text{and\quad}c=0_{k}\oplus2^{-1/2}I_{n-k}.
\]
Then $\left\langle \left\langle e,u\right\rangle \right\rangle =b^{2}$ or
$b^{-1}\left\langle \left\langle e,u\right\rangle \right\rangle b^{-1}=I_{n}$.
If $v=b^{-1}ub^{-1}$ then $v\in M\left(  Y\right)  _{he}$. Taking into account
that $y^{\oplus n}\in M\left(  Y\right)  _{he}$, we obtain from (\ref{uyo})
that
\begin{align*}
\gamma z\gamma^{\ast}  &  =u-0_{k}\oplus2^{-1}y^{\oplus\left(  n-k\right)
}=bvb-cy^{\oplus n}c=\left[
\begin{array}
[c]{cc}%
b & -c
\end{array}
\right]  \left[
\begin{array}
[c]{cc}%
v & 0\\
0 & y^{\oplus n}%
\end{array}
\right]  \left[
\begin{array}
[c]{c}%
b\\
c
\end{array}
\right] \\
&  =\alpha w\beta
\end{align*}
with $\alpha=\left[
\begin{array}
[c]{cc}%
b & -c
\end{array}
\right]  $, $w=v\oplus y^{\oplus n}$, and $\beta=\left[
\begin{array}
[c]{c}%
b\\
c
\end{array}
\right]  $. Notice that $\left\langle \left\langle e,w\right\rangle
\right\rangle =\left\langle \left\langle e,v\right\rangle \right\rangle
\oplus\left\langle \left\langle e,y^{\oplus n}\right\rangle \right\rangle
=I_{n}\oplus I_{n}=I_{2n}$ or $w\in M_{2n}\left(  Y\right)  _{e}$, and we have%
\[
p_{z}\left(  x\right)  =\left\Vert \left\langle \left\langle x,z\right\rangle
\right\rangle \right\Vert =\left\Vert \left(  I\otimes\gamma^{\ast}%
\alpha\right)  \left\langle \left\langle x,w\right\rangle \right\rangle
\left(  I\otimes\beta\gamma^{\ast}\right)  \right\Vert \leq\left\Vert
\alpha\right\Vert p_{w}\left(  x\right)  \left\Vert \beta\right\Vert ,\quad
x\in M\left(  X\right)  ,
\]
where
\begin{align*}
\alpha\alpha^{\ast}  &  =\left[
\begin{array}
[c]{cc}%
b & -c
\end{array}
\right]  \left[
\begin{array}
[c]{c}%
b^{\ast}\\
-c^{\ast}%
\end{array}
\right]  =\beta^{\ast}\beta=\left[
\begin{array}
[c]{cc}%
b^{\ast} & c^{\ast}%
\end{array}
\right]  \left[
\begin{array}
[c]{c}%
b\\
c
\end{array}
\right] \\
&  =b^{2}+c^{2}=r_{1}\oplus\cdots\oplus r_{k-1}\oplus I_{n-k}\leq r_{1}%
I_{n}=\left\Vert a\right\Vert I_{n},
\end{align*}
that is, $\left\Vert \alpha\right\Vert ,\left\Vert \beta\right\Vert
\leq\left\Vert a\right\Vert ^{1/2}$. Hence $\left\{  p_{y}:y\in M\left(
Y\right)  _{he}\right\}  $ is a defining family of matrix $\ast$-seminorms for
the quantum $\ast$-topology $\mathfrak{s}(X,Y)$.
\end{proof}

\subsection{The $\ast$-representation of a matricial state\label{subsecRMS}}

In this subsection, we fix a matricial state $y\in M_{n}(Y)_{he}$ for some
$n\in\mathbb{N}$. The unit sphere centered at the origin in the complex space
$\mathbb{C}^{n}$ is denoted by $S^{n}$, that is, $S^{n}=\partial
\operatorname{ball}\mathbb{C}^{n}$ is the topological boundary of the unit
ball of $\mathbb{C}^{n}$. For every $\eta\in S^{n}$ (by treating it as an
$n$-column) we define $y_{\eta}=\eta^{\ast}y\eta$ to be an element of $Y_{he}%
$. Indeed,
\begin{equation}
\left\langle e,y_{\eta}\right\rangle =\eta^{\ast}\left\langle \left\langle
e,y\right\rangle \right\rangle \eta=\left(  \left\langle \left\langle
e,y\right\rangle \right\rangle \eta,\eta\right)  =\left(  I_{n}\eta
,\eta\right)  =\left\Vert \eta\right\Vert _{2}^{2}=1, \label{ey}%
\end{equation}
where $\left(  \cdot,\cdot\right)  $ indicates to the scalar product in
$\mathbb{C}^{n}$.

For brevity we use the notation $p_{\eta}$ instead of the matrix seminorm
$p_{y_{\eta}}$ for $\eta\in S^{n}$. We also put $S_{y}^{n}=\left\{  y_{\eta
}:\eta\in S^{n}\right\}  $ to be a subset of $Y_{he}$, which is the image of
$S^{n}$ through the continuous map $\eta\mapsto y_{\eta}$. Since $y_{\eta
}=\sum_{k,s}\eta_{k}^{\ast}\eta_{s}y_{ks}$, it follows that $S_{y}^{n}$ is a
compact subset of the finite dimensional subspace $F_{y}\subseteq Y$ generated
by the entries $\left\{  y_{ij}\right\}  $ of the matrix $y$, that is,
$S_{y}^{n}$ is a compact, connected subset of the hyperplane $F_{y}%
\cap\left\{  \left\langle e,\cdot\right\rangle =1\right\}  $. Fix a basis
$\left\{  y_{\zeta}:\zeta\in B\right\}  $ for $\operatorname{span}\left(
S_{y}^{n}\right)  $, where $B\subseteq S^{n}$ is a finite subset. Then
$y_{\eta}=\sum_{\zeta\in B}\lambda_{\eta\zeta}y_{\zeta}$ for the uniquely
defined family $\left\{  \lambda_{\eta\zeta}:\eta\in S^{n},\zeta\in B\right\}
\subseteq\mathbb{R}$ with $\sum_{\zeta\in B}\lambda_{\eta\zeta}=\sum_{\zeta\in
B}\lambda_{\eta\zeta}\left\langle e,y_{\zeta}\right\rangle =\left\langle
e,y_{\eta}\right\rangle =1$. Moreover, all maps $S^{n}\rightarrow\mathbb{R}$,
$\eta\mapsto\lambda_{\eta\zeta}$ being continuous are bounded, and we put
$c=\max\left\{  \sum_{\zeta\in B}\left\vert \lambda_{\eta\zeta}\right\vert
:\eta\in S^{n}\right\}  $.

\begin{lemma}
\label{lemMS1}The inclusions
\[
X\cap\operatorname{ball}p_{y}\subseteq\cap_{\zeta\in B}\left(  X\cap
\operatorname{ball}p_{\zeta}\right)  \subseteq2c(X\cap\operatorname{ball}%
p_{y})
\]
hold. Moreover,
\[
X_{h}\cap\operatorname{ball}p_{y}\subseteq\cap_{\zeta\in B}\left(  X_{h}%
\cap\operatorname{ball}p_{\zeta}\right)  \subseteq c\left(  X_{h}%
\cap\operatorname{ball}p_{y}\right)  .
\]

\end{lemma}

\begin{proof}
Notice that $S_{y}^{n}\subseteq\operatorname{amc}\{y\}$, for $y_{\eta}%
=\eta^{\ast}y\eta$ with $\eta^{\ast}\eta=\left\Vert \eta\right\Vert _{2}%
^{2}=1$. Moreover,
\[
\left(  S_{y}^{n}\right)  ^{\circ}=X\cap\left(  S_{y}^{n}\right)  ^{\odot
}=\cap_{\eta\in S^{n}}(X\cap\operatorname{ball}p_{\eta}).
\]
The inclusion $S_{y}^{n}\subseteq\operatorname{amc}\{y\}$ implies that
\[
X\cap\operatorname{ball}p_{y}=X\cap\{y\}^{\odot}=X\cap(\operatorname{amc}%
\{y\})^{\odot}\subseteq X\cap\left(  S_{y}^{n}\right)  ^{\odot}=\left(
S_{y}^{n}\right)  ^{\circ}.
\]
In particular, $X_{h}\cap\operatorname{ball}p_{y}\subseteq\cap_{\eta\in S^{n}%
}(X_{h}\cap\operatorname{ball}p_{\eta})\subseteq\cap_{\zeta\in B}\left(
X_{h}\cap\operatorname{ball}p_{\zeta}\right)  $ hold.

Now take $x\in\cap_{\zeta\in B}(X_{h}\cap\operatorname{ball}p_{\zeta})$. Then
$\langle\langle x,y\rangle\rangle\in M_{n}(\mathbb{C})_{h}$ and using
(\ref{ey}), we deduce that
\begin{align*}
p_{y}\left(  x\right)   &  =\left\Vert \left\langle \left\langle
x,y\right\rangle \right\rangle \right\Vert =\sup\left\{  \left\vert \left(
\left\langle \left\langle x,y\right\rangle \right\rangle \eta,\eta\right)
\right\vert :\eta\in S^{n}\right\}  =\sup\left\{  \left\vert \left\langle
x,y_{\eta}\right\rangle \right\vert :\eta\in S^{n}\right\} \\
&  \leq c\max\left\{  \left\vert \left\langle x,y_{\zeta}\right\rangle
\right\vert :\zeta\in B\right\}  =c\sup\left\{  p_{\zeta}\left(  x\right)
:\zeta\in B\right\}  \leq c,
\end{align*}
that is, $x\in c\left(  X_{h}\cap\operatorname{ball}p_{y}\right)  $. Thus
$\cap_{\zeta\in B}\left(  X_{h}\cap\operatorname{ball}p_{\zeta}\right)
\subseteq c\left(  X_{h}\cap\operatorname{ball}p_{y}\right)  $.

Finally, if $x\in\cap_{\zeta\in B}\left(  X\cap\operatorname{ball}p_{\zeta
}\right)  $ then $\operatorname{Re}x$, $\operatorname{Im}x\in\cap_{\zeta\in
B}\left(  X_{h}\cap\operatorname{ball}p_{\zeta}\right)  $, and $p_{y}(x)\leq
p_{y}(\operatorname{Re}x)+p_{y}(\operatorname{Im}x)\leq2c$. Whence
$x\in2c(X\cap\operatorname{ball}p_{y})$.
\end{proof}

Now consider the simplex $\mathcal{K}$ generated by $\left\{  y_{\zeta}%
:\zeta\in B\right\}  $ (or the convex hull of $B$) in $\operatorname{span}%
\left(  S_{y}^{n}\right)  $. For an element of $\mathcal{K}$ we use the
notation $y_{\omega}=\sum_{\zeta\in B}\lambda_{\omega\zeta}y_{\zeta}$ with
$\lambda_{\omega\zeta}\geq0$, $\zeta\in B$ and $\sum_{\zeta\in B}%
\lambda_{\omega\zeta}=1$. Thus, $\mathcal{K}\subseteq F_{y}\cap\left\{
\left\langle e,\cdot\right\rangle =1\right\}  $, and we define the following
$\ast$-representation
\[
\Psi_{y}:X\rightarrow\ell^{\infty}\left(  \mathcal{K}\right)  \quad\Psi
_{y}(x)=\left(  \left\langle x,y_{\omega}\right\rangle \right)  _{\omega}%
\]
to be a unital, linear $\ast$-mapping. Namely, $\Psi_{y}(e)=\left(
\left\langle e,y_{\omega}\right\rangle \right)  _{\omega}=\left(  1\right)
_{\omega}=1$ (see (\ref{ey})), and $\Psi_{y}(x^{\ast})=\left(  \left\langle
x^{\ast},y_{\omega}\right\rangle \right)  _{\omega}=\left(  \left\langle
x,y_{\omega}\right\rangle ^{\ast}\right)  _{\omega}=\Psi_{y}(x)^{\ast}$ for
all $x\in X$. Thus $\Psi_{y}\left(  X\right)  $ is a function subsystem of the
commutative $C^{\ast}$-algebra $\ell^{\infty}\left(  \mathcal{K}\right)  $
with its unital cone $\Psi_{y}\left(  X\right)  _{+}=\Psi_{y}\left(  X\right)
\cap\ell^{\infty}\left(  \mathcal{K}\right)  _{+}$. Using the canonical
identifications $M_{r}\left(  \ell^{\infty}\left(  \mathcal{K}\right)
\right)  =\ell^{\infty}\left(  \mathcal{K},M_{r}\right)  $, $r\in\mathbb{N}$,
we derive that
\[
\Psi_{y}^{\left(  r\right)  }(z)=\left[  \left(  \left\langle z_{ij}%
,y_{\omega}\right\rangle \right)  _{\omega}\right]  _{i,j}=\left(  \left[
\left\langle z_{ij},y_{\omega}\right\rangle \right]  _{i,j}\right)  _{\omega
}=\left(  \left\langle \left\langle z,y_{\omega}\right\rangle \right\rangle
\right)  _{\omega}\text{ for all }z\in M_{r}\left(  X\right)  .
\]
Moreover, we have
\[
\left\Vert \Psi_{y}(x)\right\Vert _{\infty}=\sup\left\vert \left\langle
x,\mathcal{K}\right\rangle \right\vert =\max\left\{  \left\vert \left\langle
x,y_{\zeta}\right\rangle \right\vert :\zeta\in B\right\}  \leq\sup\left\vert
\left\langle x,S_{y}^{n}\right\rangle \right\vert =p_{y}\left(  x\right)
\text{ for all }x\in X
\]
thanks to Lemma \ref{lemMS1}.

\begin{lemma}
\label{lemMaxL}The equality
\[
\max\Psi_{y}\left(  X\right)  _{+}=M\left(  \Psi_{y}\left(  X\right)  \right)
_{h}\cap\max\ell^{\infty}\left(  \mathcal{K}\right)  _{+}%
\]
holds.
\end{lemma}

\begin{proof}
First notice that $\max\ell^{\infty}\left(  \mathcal{K}\right)  _{+}=\min
\ell^{\infty}\left(  \mathcal{K}\right)  _{+}=\left(  \ell^{\infty}\left(
\mathcal{K}\right)  _{+}^{c}\right)  ^{-}$ due to the fact that $\ell^{\infty
}\left(  \mathcal{K}\right)  $ is a commutative $C^{\ast}$-algebra. Put
$Z=\Psi_{y}\left(  X\right)  $ and take $\theta\in M_{r}\left(  Z\right)  _{h}
\cap\max\ell^{\infty}\left(  \mathcal{K}\right)  _{+}$. Using Remark
\ref{remMax}, we deduce that $\left\{  \theta+k^{-1}1_{r}:k\in\mathbb{N}%
\right\}  \subseteq\ell^{\infty}\left(  \mathcal{K}\right)  _{+}^{c}$. But
$1\in Z$, therefore $\left\{  \theta+k^{-1}1_{r}\right\}  \subseteq
M_{r}\left(  Z\right)  _{h}\cap\ell^{\infty}\left(  \mathcal{K}\right)
_{+}^{c}$. Thus, as in the proof of Proposition \ref{propH1}, we can assume
that $\theta\in M_{r}\left(  Z\right)  _{h}\cap\ell^{\infty}\left(
\mathcal{K}\right)  _{+}^{c}$, and one needs to prove that $\theta\in
Z_{+}^{c}$.

By its proper definition, we have $\theta=\alpha\left(  \oplus_{i=1}%
^{m}l^{(i)}\right)  \alpha^{\ast}$ for some $\left\{  l^{(i)}\right\}
\subseteq\ell^{\infty}\left(  \mathcal{K}\right)  _{+}$ and $\alpha\in
M_{r,m}$. Thus $l^{(i)}=\left(  l_{\omega}^{(i)}\right)  _{\omega}$ with
$l_{\omega}^{(i)}\in\mathbb{R}_{+}$, $\omega\in\mathcal{K}$. Up to the
canonical identification, we conclude that $\theta=\left(  \alpha\left(
\oplus_{i=1}^{m}l_{\omega}^{(i)}\right)  \alpha^{\ast}\right)  _{\omega}$ or
$\theta_{\omega}=\alpha\left(  \oplus_{i=1}^{m}l_{\omega}^{(i)}\right)
\alpha^{\ast}$ for all $\omega\in\mathcal{K}$. Since $M_{r}\left(  Z\right)
=\Psi_{y}^{\left(  r\right)  }\left(  M_{r}\left(  X\right)  \right)  $ and
$\theta\in M_{r}\left(  Z\right)  _{h}$, it follows that $\theta=\Psi
_{y}^{\left(  r\right)  }\left(  z\right)  =\left(  \left\langle \left\langle
z,y_{\omega}\right\rangle \right\rangle \right)  _{\omega}$ for some $z\in
M_{r}\left(  X\right)  _{h}$ (one can replace $z$ by $\operatorname{Re}z$ if
that is necessary). Thus
\[
\alpha\left(  \oplus_{i=1}^{m}l_{\omega}^{(i)}\right)  \alpha^{\ast
}=\left\langle \left\langle z,y_{\omega}\right\rangle \right\rangle
=\theta_{\omega}\text{ for all }\omega\in\mathcal{K}.
\]
We set $\alpha=\left[  \alpha_{k}\right]  $ to be an $r$-column of the
$m$-rows $\alpha_{k}$, $1\leq k\leq r$. It follows that $\left\langle
z_{ks},y_{\omega}\right\rangle =\alpha_{k}\left(  \oplus_{i=1}^{m}l_{\omega
}^{(i)}\right)  \alpha_{s}^{\ast}$ for all $1\leq k,s\leq r$, $\omega
\in\mathcal{K}$. Moreover, we have
\begin{align*}
\theta_{\omega}  &  =\left\langle \left\langle z,y_{\omega}\right\rangle
\right\rangle =\sum_{\zeta}\lambda_{\omega\zeta}\left\langle \left\langle
z,y_{\zeta}\right\rangle \right\rangle =\sum_{\zeta}\lambda_{\omega\zeta
}\left[  \alpha_{k}\left(  \oplus_{i=1}^{m}l_{\zeta}^{(i)}\right)  \alpha
_{s}^{\ast}\right]  _{k,s}\\
&  =\left[  \alpha_{k}\left(  \oplus_{i=1}^{m}\sum_{\zeta}\lambda_{\omega
\zeta}l_{\zeta}^{(i)}\right)  \alpha_{s}^{\ast}\right]  _{k,s}.
\end{align*}
Thus we can assume that $l_{\omega}^{\left(  i\right)  }=\sum_{\zeta}%
\lambda_{\omega\zeta}l_{\zeta}^{(i)}\geq0$ for all $\omega\notin\left\{
y_{\zeta}:\zeta\in B\right\}  $.

Now using the basis $B$ for $\operatorname{span}\left(  S_{y}^{n}\right)  $,
we define the following linear functionals
\[
x_{i}:\operatorname{span}\left(  S_{y}^{n}\right)  \rightarrow\mathbb{C},\quad
x_{i}\left(  y_{\zeta}\right)  =l_{\zeta}^{\left(  i\right)  },\quad\zeta\in
B,\quad1\leq i\leq m.
\]
They have $\sigma\left(  Y,X\right)  $-continuous, linear extensions
$x_{i}:Y\rightarrow\mathbb{C}$ by Hahn-Banach Extension Theorem. Based on the
duality property, we conclude that $\left\{  x_{i}\right\}  \subseteq X$ with
$\left\langle x_{i},y_{\zeta}\right\rangle =l_{\zeta}^{\left(  i\right)  }$,
$\zeta\in B$. Put $x=\alpha\left(  \oplus_{i=1}^{m}x_{i}\right)  \alpha^{\ast
}\in M_{r}\left(  X\right)  _{h}$. Then
\[
\Psi_{y}^{\left(  r\right)  }\left(  x\right)  =\alpha\left(  \oplus_{i=1}%
^{m}\Psi_{y}\left(  x_{i}\right)  \right)  \alpha^{\ast}=\left(  \alpha\left(
\oplus_{i=1}^{m}\left\langle x_{i},y_{\omega}\right\rangle \right)
\alpha^{\ast}\right)  _{\omega}.
\]
But $\left\langle x_{i},y_{\omega}\right\rangle =\sum_{\zeta\in B}%
\lambda_{\omega\zeta}\left\langle x_{i},y_{\zeta}\right\rangle =\sum_{\zeta\in
B}\lambda_{\omega\zeta}l_{\zeta}^{\left(  i\right)  }=l_{\eta}^{\left(
i\right)  }$ for all $\omega\notin\left\{  y_{\zeta}:\zeta\in B\right\}  $,
that is, $\Psi_{y}^{\left(  r\right)  }\left(  x_{i}\right)  =\left(
\left\langle x_{i},y_{\omega}\right\rangle \right)  _{\omega}=\left(
l_{\omega}^{\left(  i\right)  }\right)  _{\omega}=l^{\left(  i\right)  }\in
Z_{+}$ for all $i$. Hence $\Psi_{y}^{\left(  r\right)  }\left(  x\right)
=\left(  \alpha\left(  \oplus_{i=1}^{m}l_{\omega}^{\left(  i\right)  }\right)
\alpha^{\ast}\right)  _{\omega}=\left(  \left\langle \left\langle z,y_{\omega
}\right\rangle \right\rangle \right)  _{\omega}=\theta$ and $\theta\in
Z_{+}^{c}$. The rest follows.
\end{proof}

\begin{remark}
The function subsystem $\Psi_{y}\left(  X\right)  \subseteq\ell^{\infty
}\left(  \mathcal{K}\right)  $ provides an example of a non-hereditary
subsystem (see Definition \ref{defS1}) with that key property on the
max-quantization (see Proposition \ref{propH1}). Namely, take $l\in
\ell^{\infty}\left(  \mathcal{K}\right)  _{+}$ with $l\leq\Psi_{y}\left(
x\right)  $ for some $x\in X_{h}$, and assume that $l_{\tau}\neq\sum_{\zeta
}\lambda_{\tau\zeta}l_{\zeta}$ for some $\tau\in\mathcal{K}$. Then $l_{\zeta
}\leq\left\langle x,y_{\zeta}\right\rangle $, $\zeta\in B$ and $l_{\omega}%
\leq\left\langle x,y_{\omega}\right\rangle =\sum_{\zeta}\lambda_{\omega\eta
}\left\langle x,y_{\zeta}\right\rangle $ for all $\omega\notin\left\{
y_{\zeta}:\zeta\in B\right\}  $. For every $z\in X_{h}$ with $l\in\Psi_{y}%
(z)$, we have $\left\langle z,y_{\zeta}\right\rangle =l_{\zeta}$, $\zeta\in
B$. Then we deduce that $\left\langle z,y_{\omega}\right\rangle =\sum_{\zeta
}\lambda_{\omega\eta}l_{\zeta}$ holds for all $\omega\in\mathcal{K}$. But
$\left\langle z,y_{\tau}\right\rangle \neq l_{\tau}$, which is a
contradiction. Thus the assertion of Proposition \ref{propH1} can not be reversed.
\end{remark}

Now we can prove the following key assertion.

\begin{proposition}
\label{propMB1}The inclusions
\[
\left(  X\cap\left(  \cap_{\zeta\in B}\operatorname{ball}p_{\zeta}\right)
\right)  ^{\odot}\cap M(Y)_{he}\subseteq\operatorname{mc}\{y\}^{-}%
\subseteq(\operatorname{ball}p_{y})^{\odot}\cap M(Y)_{he}\subseteq
(X\cap\operatorname{ball}p_{y})^{\odot}\cap M(Y)_{he}%
\]
hold, where $\operatorname{mc}\{y\}^{-}$ is the family of closure $\left(
\operatorname{mc}\{y\}\cap M_{r}(Y)\right)  ^{-}$ with respect to the topology
$\mathfrak{s}\left(  Y,X\right)  |M_{r}(Y)$.
\end{proposition}

\begin{proof}
If $u\in\operatorname{mc}\{y\}\cap M_{r}\left(  Y\right)  $, then
$u=ay^{\oplus m}a^{\ast}$ for some $a\in M_{r,nm}$ with $aa^{\ast}=I_{r}$.
Notice that $\left\langle \left\langle e,u\right\rangle \right\rangle
=a\left\langle \left\langle e,y\right\rangle \right\rangle ^{\oplus m}a^{\ast
}=aa^{\ast}=I_{r}$ and
\[
\sup\left\Vert \left\langle \left\langle \operatorname{ball}p_{y}
,u\right\rangle \right\rangle \right\Vert =\sup\left\Vert I\otimes
a\left\langle \left\langle \operatorname{ball}p_{y},y^{\oplus m}\right\rangle
\right\rangle I\otimes a^{\ast}\right\Vert \leq\sup\left\Vert \left\langle
\left\langle \operatorname{ball}p_{y},y^{\oplus m}\right\rangle \right\rangle
\right\Vert \leq1.
\]
It follows that $u\in(\operatorname{ball}p_{y})^{\odot}\cap M_{r}(Y)_{he}$,
that is, $\operatorname{mc}\{y\}\cap M_{r}(Y)\subseteq(\operatorname{ball}%
p_{y})^{\odot}\cap M_{r}(Y)_{he}$. But $(\operatorname{ball}p_{y})^{\odot}\cap
M(Y)_{he}$ is $\mathfrak{s}\left(  Y,X\right)  $-closed, therefore
\[
(\operatorname{mc}\{y\}\cap M_{r}(Y)) ^{-} \subseteq(\operatorname{ball}%
p_{y})^{\odot}\cap M_{r}(Y)_{he} \subseteq(X\cap\operatorname{ball}%
p_{y})^{\odot}\cap M_{r}(Y)_{he}.
\]

Conversely, take $u\in\left(  X\cap\left(  \cap_{\zeta\in B}
\operatorname{ball}p_{\zeta}\right)  \right)  ^{\odot}\cap M_{r}(Y)_{he}$ for
some $r\in\mathbb{N}$, which is identified with a unital, linear $\ast
$-mapping $u:X\rightarrow M_{r}$ such that $\left\Vert u\left(  x\right)
\right\Vert \leq p\left(  x\right)  $, $x\in X$, where $p=\max\left\{
p_{\zeta}:\zeta\in B\right\}  $. Notice that $p\left(  x\right)
=\sup\left\vert \left\langle x,\mathcal{K}\right\rangle \right\vert
=\left\Vert \Psi_{y}\left(  x\right)  \right\Vert _{\infty}$, $x\in X$. In
particular, $\ker\Psi_{y}=\ker p\subseteq\ker u$ or $u=u_{y}\Psi_{y}$ for a
certain bounded linear map $u_{y}:Z\rightarrow M_{r}$ with $\left\Vert
u_{y}\right\Vert \leq1$, where $Z=\operatorname{im}\Psi_{y}$. If $\theta
=\Psi_{y}\left(  x\right)  \in Z_{h}$, then we can assume that $x\in X_{h}$
and $\left\Vert u_{y}\left(  \theta\right)  \right\Vert =\left\Vert u\left(
x\right)  \right\Vert \leq p\left(  x\right)  =\left\Vert \Psi_{y}\left(
x\right)  \right\Vert _{\infty}=\left\Vert \theta\right\Vert _{\infty}$, that
is, $\left\Vert u_{y}|_{Z_{h}}\right\Vert \leq1$. Moreover, $u_{y}$ is a
unital, linear $\ast$-map. If $\theta=\Psi_{y}\left(  x\right)  \in Z_{h}$
with $0\leq\theta\leq1$ (where $1$ denotes the unit element in $\ell^{\infty
}\left(  \mathcal{K}\right)  $), then $2\theta-1\in Z_{h}$ and $\left\Vert
u_{y}\left(  2\theta-1\right)  \right\Vert \leq\left\Vert 2\theta-1\right\Vert
_{\infty}\leq1$. On the other hand, $u_{y}\left(  2\theta-1\right)
=2u_{y}\left(  \theta\right)  -I_{r}\in M_{r}\left(  \mathbb{C}\right)  _{h}$.
Therefore, $2u_{y}\left(  \theta\right)  -I_{r}\geq-I_{r}$, which means that
$u_{y}\left(  \theta\right)  \geq0$. Consequently, $u_{y}:Z\rightarrow M_{r}$
is a unital, positive map. Using Lemma \ref{lemMaxL} and Theorem \ref{thS}, we
derive that $u_{y}$ has a positive, linear extension $\widehat{u}:\ell
^{\infty}\left(  \mathcal{K}\right)  \rightarrow M_{r}$, that is, the diagram
\[%
\begin{array}
[c]{ccccc}%
X & \overset{\Psi_{y}}{\longrightarrow} & Z & \hookrightarrow & \ell^{\infty
}\left(  \mathcal{K}\right) \\
& _{u}\searrow & \downarrow_{u_{y}} & \swarrow_{\widehat{u}} & \\
&  & M_{r} &  &
\end{array}
\]
commutes. But a unital, positive linear map $\widehat{u}:\ell^{\infty}\left(
\mathcal{K}\right)  \rightarrow M_{r}$ on the commutative $C^{\ast}$-algebra
is completely positive. In particular, $\left\Vert \widehat{u}\right\Vert
_{cb}\leq1$.

Now we can use \cite[Proposition 7.5]{DSbM} applied to the semifinite
(abelian) von Neumann algebra $\ell^{\infty}\left(  \mathcal{K}\right)  $. It
follows that
\[
\widehat{u}\left(  l\right)  =\lim_{f}a_{f}\bigoplus_{\omega\in f}l_{\omega
}^{\oplus r\left\vert f\right\vert }a_{f}^{\ast},\quad l\in\ell^{\infty
}\left(  \mathcal{K}\right)
\]
for some matrices $a_{f}\in M_{r,r\left\vert f\right\vert ^{2}}$ indexed by
means of the finite subsets $f\subseteq\mathcal{K}$, where $\left\vert
f\right\vert $ is the cardinality of $f$. Notice that
\[
u\left(  x\right)  =u_{y}\left(  \Psi_{y}\left(  x\right)  \right)
=\widehat{u}\left(  \left(  \left\langle x,y_{\omega}\right\rangle \right)
_{\omega}\right)  =\lim_{f}a_{f}\bigoplus_{\omega\in f}\left\langle
x,y_{\omega}\right\rangle ^{\oplus r\left\vert f\right\vert }a_{f}^{\ast}
=\lim_{f}\left\langle \left\langle x,a_{f}\oplus_{\omega\in f}y_{\omega
}^{\oplus r\left\vert f\right\vert }a_{f}^{\ast}\right\rangle \right\rangle
\]
for all $x\in X$, that is, $u=\mathfrak{s}\left(  Y,X\right)  $-$\lim_{f}
a_{f}\oplus_{\omega\in f}y_{\omega}^{\oplus r\left\vert f\right\vert }
a_{f}^{\ast}$. But $y_{\omega}=\sum_{\zeta\in B}\lambda_{\omega\zeta}
\zeta^{\ast}y\zeta$ for every $\omega\in\lambda$, where $y\in M_{n}(Y)_{he}$.
It follows that
\begin{align*}
\oplus_{\omega\in f}y_{\omega}^{\oplus r\left\vert f\right\vert }  &
=\sum_{\zeta\in B}\lambda_{\omega\zeta}\oplus_{\omega\in f}\left(  \zeta
^{\ast}y\zeta\right)  ^{\oplus r\left\vert f\right\vert }=\sum_{\zeta\in
B}\lambda_{\omega\zeta}^{1/2}\left(  \zeta^{\ast}\right)  ^{\oplus r\left\vert
f\right\vert ^{2}}y^{\oplus r\left\vert f\right\vert ^{2}}\lambda_{\omega
\zeta}^{1/2}\zeta^{\oplus r\left\vert f\right\vert ^{2}}\\
&  =\left[  \lambda_{\omega\zeta}^{1/2}\zeta^{\oplus r\left\vert f\right\vert
^{2}}\right]  _{\zeta}^{\ast}y^{\oplus r\left\vert f\right\vert ^{2}\left\vert
B\right\vert }\left[  \lambda_{\omega\zeta}^{1/2}\zeta^{\oplus r\left\vert
f\right\vert ^{2}}\right]  _{\zeta}=b_{f}y^{\oplus r\left\vert f\right\vert
^{2}\left\vert B\right\vert }b_{f}^{\ast},
\end{align*}
where $b_{f}^{\ast}=\left[  \lambda_{\omega\zeta}^{1/2}\zeta^{\oplus
r\left\vert f\right\vert ^{2}}\right]  _{\zeta}$ is the column matrix of size
$rn\left\vert f\right\vert ^{2}\left\vert B\right\vert \times r\left\vert
f\right\vert ^{2}$. Thus, we obtain that
\[
u=\mathfrak{s}\left(  Y,X\right)  \text{-}\lim_{f}a_{f}b_{f}y^{\oplus
r\left\vert f\right\vert ^{2}\left\vert B\right\vert }b_{f}^{\ast}a_{f}^{\ast
}=\mathfrak{s}\left(  Y,X\right)  \text{-}\lim_{f}c_{f}y^{\oplus r\left\vert
f\right\vert ^{2}\left\vert B\right\vert }c_{f}^{\ast}
\]
with $c_{f}=a_{f}b_{f}\in M_{r,rn\left\vert f\right\vert ^{2}\left\vert
B\right\vert }$. If we set $d_{f}=c_{f}c_{f}^{\ast}$, then
\[
\lim_{f}d_{f}=\lim_{f}c_{f}c_{f}^{\ast}=\lim_{f} c_{f}\left\langle
\left\langle e,y^{\oplus r\left\vert f\right\vert ^{2}\left\vert B\right\vert
}\right\rangle \right\rangle c_{f}^{\ast}=u\left(  e\right)  =I_{r}.
\]
So, we can assume that all positive matrices $d_{f}$ are invertible, and
$\lim_{f}d_{f}=I_{r}$. By the functional calculus property, we have $\lim
_{f}d_{f}^{1/2}=I_{r}$. Put
\[
u_{f}=d_{f}^{-1/2}c_{f}y^{\oplus r\left\vert f\right\vert ^{2}\left\vert
B\right\vert }c_{f}^{\ast}d_{f}^{-1/2}\in\operatorname{mc}\left\{  y\right\}
\cap M_{r}(Y).
\]
By the continuity of the multiplication, we deduce that
\[
u=\mathfrak{s}\left(  Y,X\right)  \text{-}\lim_{f}d_{f}^{1/2}u_{f}d_{f}%
^{1/2}=\mathfrak{s}\left(  Y,X\right)  \text{-}\lim_{f}u_{f},
\]
which means that $u$ belongs to the $\mathfrak{s}\left(  Y,X\right)  $-closure
of $\operatorname{mc}\left\{  y\right\}  \cap M_{r}(Y)$. Hence
\[
\left(  X\cap\left(  \cap_{\zeta\in B}\operatorname{ball}p_{\zeta}\right)
\right)  ^{\odot}\cap M_{r}(Y)_{he}\subseteq\left(  \operatorname{mc}\{y\}\cap
M_{r}(Y)\right)  ^{-}.
\]

\end{proof}

Put $\mathfrak{b}=X\cap\left(  \cap_{\zeta\in B}\operatorname{ball}p_{\zeta
}\right)  $ to be $\sigma\left(  X,Y\right)  $-closed, absolutely convex,
neighborhood of the origin in $\left(  X,\sigma\left(  X,Y\right)  \right)  $.
The set $\mathfrak{b}$ is unital in the sense of $\mathfrak{b}=\left(
\mathfrak{b}^{\circ}\cup Y_{he}\right)  ^{\circ}$. Indeed, since
$\mathfrak{b}=\left\{  y_{\zeta}:\zeta\in B\right\}  ^{\circ}$ and $\left\{
y_{\zeta}:\zeta\in B\right\}  \subseteq Y_{he}$, it follows that
$\operatorname{co}\left\{  y_{\zeta}:\zeta\in B\right\}  ^{-}=\mathfrak{b}%
^{\circ}\cup Y_{he}$. In particular, $\mathfrak{b}=\left(  \operatorname{co}%
\left\{  y_{\zeta}:\zeta\in B\right\}  ^{-}\right)  ^{\circ}=\left(
\mathfrak{b}^{\circ}\cup Y_{he}\right)  ^{\circ}$.

\section{The min and max quantizations of a local order}

In this section, we prove our second central result on the weak quantum system.

\subsection{The $\ast$-quantizations of a $\ast$-topology\label{subsecQST}}

Let $\left(  X,Y\right)  $ be a dual $\ast$-pair with the unital space
$\left(  X,e\right)  $, and let $t$ be a polynormed topology in $X$ compatible
with the duality. If $t$ has a neighborhood filter base of hermitian sets
(that is, $e\in\mathfrak{b}$ and $\mathfrak{b}^{\ast}=\mathfrak{b}$ for all
$\mathfrak{b}\in t$) then we say that $t$ is a $\ast$\textit{-topology in} $X$
compatible with the duality $\left(  X,Y\right)  $. A $\ast$-topology $t$ can
be given by means of the unital neighborhood filter base. Recall that the
unitization of a neighborhood $\mathfrak{b}\in t$ is defined by
$\widetilde{\mathfrak{b}}=\left(  \mathfrak{b}^{\circ}\cap Y_{he}\right)
^{\circ}$. If $\mathfrak{b}=\widetilde{\mathfrak{b}}$, then we say that
$\mathfrak{b}$ is unital. So is $\widetilde{\mathfrak{b}}$ for any
$\mathfrak{b}\in t$. Put $\widetilde{t}=\left\{  \widetilde{\mathfrak{b}%
}:\mathfrak{b}\in t\right\}  $. It is proved \cite[Proposition 5.1]{DSbM} that
$\widetilde{t}=t$ for a $\ast$-topology $t$ in $X$. A similar result takes
place for a quantum $\ast$-topology on $X$ \cite[Theorem 4.2]{DSbM}, whose
filter base $\mathfrak{t}$ is given by a family of hermitian quantum sets
$\mathfrak{B}$, that is, $\mathfrak{e}\subseteq\mathfrak{B}$ and
$\mathfrak{B}^{\ast}=\mathfrak{B}$. The unitization of $\mathfrak{B}$ is
defined by $\widetilde{\mathfrak{B}}=\left(  \mathfrak{B}^{\odot}\cap M\left(
Y\right)  _{he}\right)  ^{\odot}$, and we put $\widetilde{\mathfrak{t}%
}=\left\{  \widetilde{\mathfrak{B}}:\mathfrak{B\in t}\right\}  $. Thus
$\mathfrak{t}$ is a quantum $\ast$-topology on $X$ iff $\mathfrak{t}$ is
unital, that is, $\widetilde{\mathfrak{t}}=\mathfrak{t}$. So is the weak
quantum topology $\mathfrak{s}\left(  X,Y\right)  $.

Recall that by a $\ast$-quantization of a $\ast$-topology $t$ we mean a
quantum $\ast$-topology $\mathfrak{t}$ on $X$ such that $t=\mathfrak{t}|X$. In
this case, $\mathfrak{t}$ is compatible with the quantum duality $\left(
X,Y\right)  $ automatically and $\mathfrak{s}\left(  X,Y\right)
\preceq\mathfrak{t}\preceq\widetilde{\mathfrak{r}}\left(  X,Y\right)  $ (see
\cite{DSbM} for the details), where $\widetilde{\mathfrak{r}}\left(
X,Y\right)  $ is the unitization of $\mathfrak{r}\left(  X,Y\right)  $.

\subsection{The quantizations of a local order\label{subsecQLO}}

As above, let $t$ be a $\ast$-topology compatible with the dual $\ast$-pair
$\left(  X,Y\right)  $. Fix a $\sigma\left(  X,Y\right)  $-closed, absorbent,
absolutely convex set (a neighborhood) $\mathfrak{b}$ from $t$, which can
assume to be unital. It defines the following $\sigma\left(  X,Y\right)
$-closed, unital, cone
\[
\mathfrak{c}=\left\{  x\in X_{h}:\left\langle x,\mathfrak{b}^{\circ}\cap
Y_{he}\right\rangle \geq0\right\}
\]
in $X$. It turns out that $S\left(  \mathfrak{c}\right)  =\mathfrak{b}^{\circ
}\cap Y_{he}$, where $S\left(  \mathfrak{c}\right)  $ is the state space of
the cone $\mathfrak{c}$ in $Y$. Moreover, $\mathfrak{f}=\left\{
\mathfrak{c}:\mathfrak{b}\in t\right\}  $ is a filter base of $\sigma\left(
X,Y\right)  $-closed, unital, cones such that $\cap\mathfrak{f}$ is a
separated cone. That filter base $\mathfrak{f}$ with its \textit{state spaces}
$S\left(  \mathfrak{f}\right)  =\left\{  S\left(  \mathfrak{c}\right)
:\mathfrak{c\in f}\right\}  $ is called a local order in $X$ corresponding to
$t$. In this case, the absolute polars $S\left(  \mathfrak{f}\right)  ^{\circ
}=\left\{  S\left(  \mathfrak{c}\right)  ^{\circ}:\mathfrak{c\in f}\right\}  $
defines the original topology $t$, and we write $S\left(  \mathfrak{f}\right)
^{\circ}=t$.

Now for every $\mathfrak{c\in f}$ we define its maximal envelope
$\overline{\mathfrak{c}}=S\left(  \mathfrak{c}\right)  ^{\boxdot}$ with
respect to $\left(  X,Y\right)  $ to be an $\mathfrak{s}\left(  X,Y\right)
$-closed, unital, quantum cone on $X$. The filter base $\min\mathfrak{f}%
=\left\{  \overline{\mathfrak{c}}:\mathfrak{c\in f}\right\}  $ of
$\mathfrak{s}\left(  X,Y\right)  $-closed, unital, quantum cones on $X$ is
called the $\min$-quantization of the local order $\mathfrak{f}$. It was
proved in \cite{DSbM}, that
\[
\mathcal{S}\left(  \overline{\mathfrak{c}}\right)  =\underline{S\left(
\mathfrak{c}\right)  }\cap M\left(  Y\right)  _{he},
\]
where $\underline{S\left(  \mathfrak{c}\right)  }$ is the minimal envelope of
the state space $S\left(  \mathfrak{c}\right)  $ in $M\left(  Y\right)  $,
that is, $\underline{S\left(  \mathfrak{c}\right)  }=S\left(  \mathfrak{c}%
\right)  ^{\odot\odot}=\operatorname{amc}\left(  S\left(  \mathfrak{c}\right)
\right)  ^{-}$. In this case, $\min\mathfrak{f}=\left\{  \left(
\mathfrak{b}^{\circ}\cap Y_{he}\right)  ^{\boxdot}:\mathfrak{b}\in t\right\}
$ is the $\mathfrak{s}\left(  X,Y\right)  $-quantum order that corresponds to
$\min t$ with its matricial state spaces $\mathcal{S}\left(  \min
\mathfrak{f}\right)  =\left\{  \mathcal{S}\left(  \overline{\mathfrak{c}%
}\right)  :\mathfrak{c\in f}\right\}  $. Moreover, the operator polars
$\mathcal{S}\left(  \min\mathfrak{f}\right)  ^{\odot}=\left\{  \mathcal{S}%
\left(  \overline{\mathfrak{c}}\right)  ^{\odot}:\mathfrak{c\in f}\right\}  $
defines the min quantization $\min t$ of the $\ast$-topology $t$, and we write
$\mathcal{S}\left(  \min\mathfrak{f}\right)  ^{\odot}=\min t$. The quantum
system $\left(  X,\min\mathfrak{f}\right)  $ is called the minimal quantum
system associated with the $\ast$-topology $t$ in $X$.

In a similar way, we define the minimal envelope of the cone $\mathfrak{c}$
with respect to $\left(  X,Y\right)  $ to be $\underline{\mathfrak{c}%
}=\mathfrak{c}^{\boxdot\boxdot}$, and put $\max\mathfrak{f}=\left\{
\underline{\mathfrak{c}}:\mathfrak{c\in f}\right\}  $ called the maximal
quantization of the local order $\mathfrak{f}$. It turns out that%
\[
\mathcal{S}\left(  \underline{\mathfrak{c}}\right)  =\overline{S\left(
\mathfrak{c}\right)  }\cap M\left(  Y\right)  _{he},
\]
where $\overline{S\left(  \mathfrak{c}\right)  }=\left(  S\left(
\mathfrak{c}\right)  ^{\circ}\right)  ^{\odot}$ is the maximal envelope of the
state space $S\left(  \mathfrak{c}\right)  $. Since $S\left(  \mathfrak{c}%
\right)  ^{\circ}=\mathfrak{b}$, it follows that $\mathcal{S}\left(
\underline{\mathfrak{c}}\right)  =\mathfrak{b}^{\odot}\cap M\left(  Y\right)
_{he}$. As above we put $\mathcal{S}\left(  \max\mathfrak{f}\right)  =\left\{
\mathcal{S}\left(  \underline{\mathfrak{c}}\right)  :\mathfrak{c\in
f}\right\}  $ to be the matricial state space of $\max\mathfrak{f}$. In this
case, $\mathcal{S}\left(  \max\mathfrak{f}\right)  ^{\odot}=\max t$.

Finally, for every $\mathfrak{s}\left(  X,Y\right)  $-closed quantization
$\mathfrak{C}$ of $\mathfrak{c}$, that is, $\mathfrak{C}$ is a weakly closed,
unital, quantum cone on $X$ with $\mathfrak{C}\cap X=\mathfrak{c}$, we have
$\underline{\mathfrak{c}}\subseteq\mathfrak{C\subseteq}\overline{\mathfrak{c}%
}$. A quantization of the local order $\mathfrak{f}$ in $X$ is defined as a a
filter base $\mathfrak{F}$ of $\mathfrak{s}\left(  X,Y\right)  $-closed,
unital quantum cones such that $\cap\mathfrak{F}$ is a separated, quantum cone
(a quantum order on $X$) and $\mathfrak{F}\cap X=\mathfrak{f}$. Thus,
$\mathfrak{F}$ is a quantum order on $X$ compatible with the duality $\left(
X,Y\right)  $, and we have
\begin{equation}
\min\mathfrak{f\preceq F\preceq\max f} \label{iQ}%
\end{equation}
as the filter bases. In this case, $\mathcal{S}\left(  \mathfrak{F}\right)
^{\odot}$ is a quantum topology on $X$ compatible with the duality $\left(
X,Y\right)  $ that corresponds to the quantum order $\mathfrak{F}$, and $\min
t\preceq\mathcal{S}\left(  \mathfrak{F}\right)  ^{\odot}\preceq\max t$ (see
\cite{DSbM} for the details).

\subsection{The weak quantum order}

The weak quantum order of the dual $\ast$-pair $\left(  X,Y\right)  $ is
defined as a quantum order $\mathfrak{os}\left(  X,Y\right)  $ on $X$
corresponding to $\mathfrak{s}\left(  X,Y\right)  $. Namely, by Lemma
\ref{lemWQT}, $\mathfrak{s}\left(  X,Y\right)  $ has a a neighborhood filter
base of the origin in $M\left(  Y\right)  $ given by $\{\varepsilon
\operatorname{ball}p_{y}:\varepsilon>0,y\in M(Y)_{he}\}$. For brevity we write
$\mathfrak{s}\left(  X,Y\right)  =\left\{  \left\{  y\right\}  ^{\odot}:y\in
M(Y)_{he}\right\}  $ as a filter base in $M\left(  X\right)  $. Let us confirm
that $\left\{  y\right\}  ^{\odot}$ is unital, for $\left\{  y\right\}
\subseteq\left\{  y\right\}  ^{\odot\odot}\cap M\left(  Y\right)  _{he}$,
which means for the unitization (see Subsection \ref{subsecQST}) that
$\widetilde{\left\{  y\right\}  ^{\odot}}=\left(  \left\{  y\right\}
^{\odot\odot}\cap M\left(  Y\right)  _{he}\right)  ^{\odot}\subseteq\left\{
y\right\}  ^{\odot}$.

For every $y\in M(Y)_{he}$, we put $\mathfrak{b}_{y}=X\cap\left\{  y\right\}
^{\odot}$ (or $\mathfrak{b}_{y}=X\cap\operatorname{ball}p_{y}$), which is
unital automatically. Indeed, taking into account that $\left\{  y\right\}
^{\odot}=\left(  \left\{  y\right\}  ^{\odot\odot}\cap M\left(  Y\right)
_{he}\right)  ^{\odot}$, we deduce that
\[
\mathfrak{b}_{y}=\left(  \left\{  y\right\}  ^{\odot\odot}\cap Y_{he}\right)
^{\circ}=\left(  \mathfrak{b}_{y}^{\circ}\cap Y_{he}\right)  ^{\circ}.
\]
Thus $\mathcal{\sigma}\left(  X,Y\right)  =\left\{  \mathfrak{b}_{y}:y\in
M(Y)_{he}\right\}  $ as a filter base. For every $\mathfrak{b}_{y}$ there
corresponds a $\sigma\left(  X,Y\right)  $-closed, unital cone $\mathfrak{c}%
_{y}$ with its state space $S\left(  \mathfrak{c}_{y}\right)  =\mathfrak{b}%
_{y}^{\circ}\cap Y_{he}$. It means that we come up with the following local
order
\[
o\sigma\left(  X,Y\right)  =\left\{  \mathfrak{c}_{y}:y\in M\left(  Y\right)
_{he}\right\}
\]
in $X$ corresponding to the weak topology $\sigma\left(  X,Y\right)  $. For
every $y\in M(Y)_{he}$ we also define the following $\mathfrak{s}\left(
X,Y\right)  $-closed, unital, quantum cone
\[
\mathfrak{C}_{y}=\left\{  y\right\}  ^{\boxdot}%
\]
on $X$. If $x\in M_{m}\left(  X\right)  _{h}$ and $r\geq p_{y}\left(
x\right)  $, then $\left\langle \left\langle x+re_{m},y\right\rangle
\right\rangle =\left\langle \left\langle x,y\right\rangle \right\rangle
+rI\geq0$, which means that $x+re_{m}\in\mathfrak{C}_{y}$, that is,
$\mathfrak{C}_{y}$ is a unital, quantum cone. Moreover, $\mathfrak{C}_{y}%
\cap\mathfrak{C}_{z}=\mathfrak{C}_{y\oplus z}$ whenever $y,z\in M\left(
Y\right)  _{he}$. Thus
\[
\mathfrak{os}\left(  X,Y\right)  =\left\{  \mathfrak{C}_{y}:y\in
M(Y)_{he}\right\}
\]
is a filter base of the $\mathfrak{s}\left(  X,Y\right)  $-closed, unital,
quantum cones on $X$. Since $\cap_{y}\mathfrak{C}_{y}$ is a separated quantum
cone (see Lemma \ref{lemWQT}), it follows that $\mathfrak{os}\left(
X,Y\right)  $ is a quantum order on the unital space $X$ called the
\textit{weak quantum order of the dual }$\ast$\textit{-pair }$\left(
X,Y\right)  $.

\begin{lemma}
\label{lemW1}If $y\in M(Y)_{he}$ then $\mathfrak{C}_{y}$ is a quantization of
$\mathfrak{c}_{y}$, that is, $X\cap\mathfrak{C}_{y}=\mathfrak{c}_{y}$ and
$\underline{\mathfrak{c}_{y}}\subseteq\mathfrak{C}_{y}\subseteq\overline
{\mathfrak{c}_{y}}$. Thus
\[
X\cap\mathfrak{os}\left(  X,Y\right)  =o\sigma\left(  X,Y\right)  \text{ \quad
and\quad}\min o\sigma\left(  X,Y\right)  \preceq\mathfrak{os}\left(
X,Y\right)  \preceq\max o\sigma\left(  X,Y\right)  .
\]

\end{lemma}

\begin{proof}
To be certain, we assume that $y\in M_{n}(Y)_{he}$ for some $n$. If
$x\in\mathfrak{c}_{y}$ then $\left\langle x,S\left(  \mathfrak{c}_{y}\right)
\right\rangle \geq0$, and
\[
S\left(  \mathfrak{c}_{y}\right)  =\mathfrak{b}_{y}^{\circ}\cap Y_{he}%
=\mathfrak{b}_{y}^{\odot}\cap Y_{he}=\left(  \mathfrak{b}_{y}^{\odot}\cap
M\left(  Y\right)  _{he}\right)  \cap Y.
\]
If $w\in\mathfrak{b}_{y}^{\odot}\cap M_{m}\left(  Y\right)  _{he}$ and
$\zeta\in\mathbb{C}^{m}$ with $\left\Vert \zeta\right\Vert =1$, then
$\zeta^{\ast}w\zeta\in\mathfrak{b}_{y}^{\odot}\cap Y_{he}$ (or $\zeta^{\ast
}w\zeta\in S\left(  \mathfrak{c}_{y}\right)  $) and $\left(  \left\langle
\left\langle x,w\right\rangle \right\rangle \zeta,\zeta\right)  =\left\langle
x,\zeta^{\ast}w\zeta\right\rangle \geq0$, that is, $\left\langle \left\langle
x,w\right\rangle \right\rangle \geq0$ in $M_{m}$. Thus $\left\langle
\left\langle x,\mathfrak{b}_{y}^{\odot}\cap M\left(  Y\right)  _{he}%
\right\rangle \right\rangle \geq0$. But $\operatorname{mc}\{y\}^{-}%
\subseteq\mathfrak{b}_{y}^{\odot}\cap M(Y)_{he}$ (see Proposition
\ref{propMB1}), therefore $\left\langle \left\langle x,y\right\rangle
\right\rangle \geq0$ or $x\in\mathfrak{C}_{y}$.

Conversely, take $x_{0}\in X\cap\mathfrak{C}_{y}$ and $w\in S\left(
\mathfrak{c}_{y}\right)  $. Then $w:X\rightarrow\mathbb{C}$ is a unital,
hermitian functional with $\left\vert w\left(  x\right)  \right\vert \leq
p_{y}\left(  x\right)  $, $x\in X$. Note that $\left\langle \left\langle
X,y\right\rangle \right\rangle $ is an operator system in $M_{n}$. There
exists a unital contraction $w_{1}:\left\langle \left\langle X,y\right\rangle
\right\rangle \rightarrow\mathbb{C}$ such that
\[
w=w_{1}\cdot y\text{, }w_{1}\left(  I_{n}\right)  =w_{1}\left(  y\left(
e\right)  \right)  =w\left(  e\right)  =1\text{\quad and\quad}\left\vert
w_{1}\left(  y\left(  x\right)  \right)  \right\vert \leq\left\Vert
\left\langle \left\langle x,y\right\rangle \right\rangle \right\Vert
=\left\Vert y\left(  x\right)  \right\Vert \text{, }x\in X.
\]
By Hahn-Banach Extension Theorem, $w_{1}$ has a linear extension
$\widehat{w}:M_{n}\rightarrow\mathbb{C}$, which is a contraction too. The
unital contraction $\widehat{w}$ turns out to be a positive map, that is,
$\widehat{w}=\operatorname{tr}\left(  a\circ\cdot\right)  $ for a uniquely
defined density matrix $a\in T_{n}\left(  \mathbb{C}\right)  _{+}$. It follows
that $\left\langle x,w\right\rangle =\widehat{w}\left(  y\left(  x\right)
\right)  =\operatorname{tr}\left(  a\left\langle \left\langle x,y\right\rangle
\right\rangle \right)  $ for all $x\in X$. By assumption $\left\langle
\left\langle x_{0},y\right\rangle \right\rangle \geq0$, therefore
$\operatorname{tr}\left(  a\left\langle \left\langle x_{0},y\right\rangle
\right\rangle \right)  \geq0$ or $\left\langle x_{0},w\right\rangle \geq0$.
Hence $\left\langle x_{0},S\left(  \mathfrak{c}_{y}\right)  \right\rangle
\geq0$. By the Unital Bipolar Theorem \ref{tUBP}, we conclude that $x_{0}%
\in\mathfrak{c}_{y}$. Thus $X\cap\mathfrak{C}_{y}=\mathfrak{c}_{y}$. The rest
follows from (\ref{iQ}).
\end{proof}

Recall that in Proposition \ref{propMB1}, we have $\left(  X\cap\left(
\cap_{\zeta\in B}\operatorname{ball}p_{\zeta}\right)  \right)  ^{\odot}\cap
M(Y)_{he}\subseteq\operatorname{mc}\{y\}^{-}$, where $B\subseteq
S^{n}=\operatorname{ball}\mathbb{C}^{n}$ is a finite subset (see Subsection
\ref{subsecRMS} for more details).

\begin{corollary}
\label{corW1}Suppose $\mathfrak{b}=X\cap\left(  \cap_{\zeta\in B}%
\operatorname{ball}p_{\zeta}\right)  $ and let $\mathfrak{c}$ be the related
$\sigma\left(  X,Y\right)  $-closed, unital, cone in $X$. Then $\mathfrak{C}%
_{y}\subseteq\underline{\mathfrak{c}}$.
\end{corollary}

\begin{proof}
Notice that $\mathfrak{b=\cap}_{\zeta\in B}\left\{  y_{\zeta}\right\}
^{\circ}=\left\{  y_{\zeta}:\zeta\in B\right\}  ^{\circ}=X\cap\left\{
y_{\zeta}:\zeta\in B\right\}  ^{\odot}$ and $\left\{  y_{\zeta}:\zeta\in
B\right\}  \subseteq Y_{he}$, therefore
\[
\mathfrak{b}^{\circ}\cap Y_{he}=\operatorname{co}\left\{  y_{\zeta}:\zeta\in
B\right\}  ^{-}\cap Y_{he}=\operatorname{co}\left\{  y_{\zeta}:\zeta\in
B\right\}  ^{-}%
\]
by virtue of the Bipolar Theorem. Taking into account that $S\left(
\mathfrak{c}\right)  ^{\circ}=\mathfrak{b}$, we deduce that $\mathcal{S}%
\left(  \underline{\mathfrak{c}}\right)  =\mathfrak{b}^{\odot}\cap M\left(
Y\right)  _{he}$ (see Subsection \ref{subsecQLO}), and
\[
\mathfrak{C}_{y}=\left\{  y\right\}  ^{\boxdot}=\left(  \operatorname{mc}%
\{y\}^{-}\right)  ^{\boxdot}\subseteq\left(  \mathfrak{b}^{\odot}\cap
M(Y)_{he}\right)  ^{\boxdot}=\mathcal{S}\left(  \underline{\mathfrak{c}%
}\right)  ^{\boxdot}=\underline{\mathfrak{c}},
\]
that is, $\mathfrak{C}_{y}\subseteq\underline{\mathfrak{c}}$.
\end{proof}

Now we can prove the following central result on the quantum order
$\mathfrak{os}\left(  X,Y\right)  $ on $X$ corresponding to $\mathfrak{s}%
\left(  X,Y\right)  $.

\begin{theorem}
\label{thMM}Let $\left(  X,Y\right)  $ be a dual $\ast$-pair with the unital
space $\left(  X,e\right)  $. Then
\[
\mathfrak{os}\left(  X,Y\right)  =\min o\sigma\left(  X,Y\right)  =\max
o\sigma\left(  X,Y\right)  .
\]

\end{theorem}

\begin{proof}
Take a unital neighborhood $\mathfrak{b}$ from $\sigma\left(  X,Y\right)  $
with its unital cone $\mathfrak{c}$. Then $\mathfrak{b}^{\circ}\cap Y_{he}$ is
a closed convex hull of a finite subset $\Xi\subseteq Y_{he}$. Recall that
$\sigma\left(  X,Y\right)  $ is given by the polar of the bornology of finite
subsets in $Y$. It follows that $\mathfrak{b}^{\circ}\cap Y_{he}$ is a compact
simplex in the finite dimensional subspace $\operatorname{span}\left(
\Xi\right)  $, which lies down in the hyperplane $Y_{he}\cap
\operatorname{span}\left(  \Xi\right)  $. Then $\mathfrak{b}^{\circ}\cap
Y_{he}$ can be inscribed in a compact simplex generated by a finite number of
linearly independent vectors $\left\{  y_{i}:1\leq i\leq n\right\}  \subseteq
Y_{he}$ (for example, any polygon in a hyperplane in $\mathbb{R}^{3}$ can be
inscribed in a larger triangle from the same hyperplane), that is,
$\mathfrak{b}^{\circ}\cap Y_{he}\subseteq\operatorname{co}\left\{
y_{i}\right\}  ^{-}$. It follows that $\mathfrak{\cap}_{i}\left\{
y_{i}\right\}  ^{\circ}\subseteq\left(  \mathfrak{b}^{\circ}\cap
Y_{he}\right)  ^{\circ}=\mathfrak{b}$. Put $y=\oplus_{i}y_{i}\in M_{n}\left(
Y\right)  _{he}$ to be a diagonal matrix such that $y_{i}=\epsilon_{i}^{\ast
}y\epsilon_{i}$, $1\leq i\leq n$ for the standard basis $B=\left\{
\epsilon_{i}\right\}  $ for $\mathbb{C}^{n}$. In this way, $\mathfrak{b}$ is
defined exactly as in Subsection \ref{subsecRMS}, via this $y$.

Let $\mathfrak{c}$ be the unital cone related to $\mathfrak{b}$, using
Corollary \ref{corW1}, we conclude that $\mathfrak{C}_{y}\subseteq
\underline{\mathfrak{c}}$. Thus $\max o\sigma\left(  X,Y\right)
\preceq\mathfrak{os}\left(  X,Y\right)  $. But $\mathfrak{os}\left(
X,Y\right)  \preceq$ $\max o\sigma\left(  X,Y\right)  $ holds (see
(\ref{iQ})). Hence $\mathfrak{os}\left(  X,Y\right)  =\max o\sigma\left(
X,Y\right)  $.

To prove the result on the min-quantization, we first notice that
$\mathfrak{s}\left(  X,Y\right)  =\min\sigma\left(  X,Y\right)  $ \cite{DInt}.
Take $y\in M\left(  Y\right)  _{he}$. Taking into account that $\left\{
y\right\}  ^{\odot}\in\mathfrak{s}\left(  X,Y\right)  $, we deduce that
$\overline{\mathfrak{b}}\subseteq\left\{  y\right\}  ^{\odot}$ for a certain
unital $\mathfrak{b}\in\sigma\left(  X,Y\right)  $. In this case,
$\mathfrak{b}^{\circ}=\left(  \mathfrak{b}^{\circ}\cap Y_{he}\right)
^{\circ\circ}=\operatorname{co}\left(  \mathfrak{b}^{\circ}\cap Y_{he}\right)
^{-}$, $\overline{\mathfrak{b}}=\left(  \mathfrak{b}^{\circ}\right)  ^{\odot}%
$, and we have
\[
\left\{  y\right\}  \subseteq\operatorname{amc}\left\{  y\right\}
^{-}=\left\{  y\right\}  ^{\odot\odot}\subseteq\overline{\mathfrak{b}}^{\odot
}=\left(  \operatorname{co}\left(  \mathfrak{b}^{\circ}\cap Y_{he}\right)
^{-}\right)  ^{\odot\odot}=\left(  \mathfrak{b}^{\circ}\cap Y_{he}\right)
^{\odot\odot}=\operatorname{amc}\left(  \mathfrak{b}^{\circ}\cap
Y_{he}\right)  ^{-}.
\]
But $y\in M\left(  Y\right)  _{he}$, therefore
\[
\left\{  y\right\}  \subseteq\operatorname{amc}\left(  \mathfrak{b}^{\circ
}\cap Y_{he}\right)  ^{-}\cap M\left(  Y\right)  _{he}.
\]
Recall that $\mathfrak{c}$ is the unital cone corresponding to $\mathfrak{b}$,
then $S\left(  \mathfrak{c}\right)  =\mathfrak{b}^{\circ}\cap Y_{he}$ and
\begin{align*}
\mathcal{S}\left(  \overline{\mathfrak{c}}\right)   &  =\underline{S\left(
\mathfrak{c}\right)  }\cap M\left(  Y\right)  _{he}=S\left(  \mathfrak{c}%
\right)  ^{\odot\odot}\cap M\left(  Y\right)  _{he}=\operatorname{amc}\left(
S\left(  \mathfrak{c}\right)  \right)  ^{-}\cap M\left(  Y\right)  _{he}\\
&  =\operatorname{amc}\left(  \mathfrak{b}^{\circ}\cap Y_{he}\right)  ^{-}\cap
M\left(  Y\right)  _{he}.
\end{align*}
It follows that
\[
\overline{\mathfrak{c}}=\mathcal{S}\left(  \overline{\mathfrak{c}}\right)
^{\boxdot}=\left(  \operatorname{amc}\left(  \mathfrak{b}^{\circ}\cap
Y_{he}\right)  ^{-}\cap M\left(  Y\right)  _{he}\right)  ^{\boxdot}%
\subseteq\left\{  y\right\}  ^{\boxdot}=\mathfrak{C}_{y},
\]
that is, $\overline{\mathfrak{c}}\subseteq\mathfrak{C}_{y}$. Hence
$\mathfrak{os}\left(  X,Y\right)  \preceq\min o\sigma\left(  X,Y\right)  $.
Using again (\ref{iQ}), we conclude that $\mathfrak{os}\left(  X,Y\right)
=\min o\sigma\left(  X,Y\right)  $.
\end{proof}

Thus the local order $o\sigma\left(  X,Y\right)  $ admits only one
quantization $\mathfrak{os}\left(  X,Y\right)  $ within the category of
quantum systems.

\subsection{The representation theorem for $\mathfrak{os}\left(  X,Y\right)
$}

Now consider an ordered pair $\left(  J,n\right)  $ of the set $J=M\left(
Y\right)  _{he}$ and the mapping $n:J\rightarrow\mathbb{N}$, $n\left(
y\right)  =m$ whenever $y\in M_{m}\left(  Y\right)  _{he}$. For every $y\in J$
there corresponds an atomic algebra $M_{n\left(  y\right)  }$ of $n\left(
y\right)  $-squared complex matrices. They are in turn result in the following
semifinite von Neumann algebra $\mathcal{M}_{\left(  J,n\right)  }%
=\bigoplus\limits_{y\in J}^{\infty}M_{n\left(  y\right)  }$ (see \cite[Section
7]{DSbM}). Notice that $M_{k}\left(  \mathcal{M}_{\left(  J,n\right)
}\right)  =\bigoplus\limits_{y\in J}^{\infty}M_{k}\left(  M_{n\left(
y\right)  }\right)  =\mathcal{M}_{\left(  J,kn\right)  }$ holds up to the
canonical identification, where $kn:J\rightarrow\mathbb{N}$, $\left(
kn\right)  \left(  y\right)  =kn\left(  y\right)  $. The algebra
$\mathcal{M}_{\left(  J,n\right)  }$ can also be treated as the commutant of
the family of finite-dimensional projections $\mathcal{E}=\left\{  q_{y}:y\in
J\right\}  $ on the Hilbert space $H=\bigoplus\limits_{y\in J}^{2}%
\mathbb{C}^{n\left(  y\right)  }$ such that $w^{\ast}$-$\sum_{y\in J}%
q_{y}=1_{H}$, where $q_{y}\in\mathcal{B}\left(  H\right)  $ is the (hermitian)
projection onto $\mathbb{C}^{n\left(  y\right)  }$. The family $\left\{
q_{y}:y\in J\right\}  $ is in turn defines the $C^{\ast}$-seminorms
$\left\Vert \omega\right\Vert _{y}=\left\Vert \omega q_{y}\right\Vert $,
$\omega\in\mathcal{M}_{\left(  J,n\right)  }$, $y\in J$ on $\mathcal{M}%
_{\left(  J,n\right)  }$. The polynormed completion $\widetilde{\mathcal{M}%
}_{\left(  J,n\right)  }$ of $\mathcal{M}_{\left(  J,n\right)  }$ with respect
to the family $\left\{  \left\Vert \cdot\right\Vert _{y}:y\in J\right\}  $ of
$C^{\ast}$-seminorms turns out to be a multinormed von Neumann algebra
\cite{DMul}. The bounded part of $\widetilde{\mathcal{M}}_{\left(  J,n\right)
}$ is reduced to $\mathcal{M}_{\left(  J,n\right)  }$ itself.

Another treatment of $\widetilde{\mathcal{M}}_{\left(  J,n\right)  }$ is the
$\ast$-algebra $C_{\mathcal{E}}^{\ast}\left(  \mathcal{D}\right)  $ of all
noncommutative continuous functions on the quantum domain $\mathcal{E}$ with
its union (graded) space $\mathcal{D=}\sum_{y\in J}\mathbb{C}^{n\left(
y\right)  }$ \cite{Djfa}. Namely, an element $T\in C_{\mathcal{E}}^{\ast
}\left(  \mathcal{D}\right)  $ is an unbounded operator on $\mathcal{D}$ such
that $q_{y}T\subseteq Tq_{y}$ for all $y\in J$, and $\left\Vert T\right\Vert
_{y}=\left\Vert Tq_{y}\right\Vert $, $y\in J$ is a defining family of its
$C^{\ast}$-seminorms.

The multinormed $C^{\ast}$-algebra $C_{\mathcal{E}}^{\ast}\left(
\mathcal{D}\right)  $ possesses the original quantum order given by the local
positivity. Namely, $T\in C_{\mathcal{E}}^{\ast}\left(  \mathcal{D}\right)
_{h}$ is $y$-positive if $q_{y}Tq_{y}\geq0$, and we write $T\geq_{y}0$. That
defines the closed, unital, quantum cone on $C_{\mathcal{E}}^{\ast}\left(
\mathcal{D}\right)  $, and the family of these quantum cones is in turn
defines quantum order of $C_{\mathcal{E}}^{\ast}\left(  \mathcal{D}\right)  $.
Recall that (see \cite{DCcones}) an $L^{\infty}$-system in $C_{\mathcal{E}%
}^{\ast}\left(  \mathcal{D}\right)  $ is defined as a unital $\ast$-subspace
of $V\subseteq C_{\mathcal{E}}^{\ast}\left(  \mathcal{D}\right)  $ equipped
with the quantum order induced from $C_{\mathcal{E}}^{\ast}\left(
\mathcal{D}\right)  $. Thereby $V$ is a quantum system.

\begin{theorem}
\label{thWR}Let $\left(  X,Y\right)  $ be a dual $\ast$-pair with the unital
space $\left(  X,e\right)  $. The following operator $\ast$-representation
\[
\Gamma:X\longrightarrow C_{\mathcal{E}}^{\ast}\left(  \mathcal{D}\right)
,\quad\Gamma\left(  x\right)  =\sum_{y\in J}q_{y}\left\langle \left\langle
x,y\right\rangle \right\rangle q_{y}%
\]
allows to identify the quantum system $\left(  X,\mathfrak{os}\left(
X,Y\right)  \right)  $ with an $L^{\infty}$-system $\Gamma\left(  X\right)  $
up to quantum order and quantum space isomorphisms simultaneously.
\end{theorem}

\begin{proof}
First notice that $\Gamma\left(  x\right)  :\mathcal{D\rightarrow D}$ is a
linear transformation given by
\[
\Gamma\left(  x\right)  \left(  \eta\right)  =\sum_{y\in f}\left\langle
\left\langle x,y\right\rangle \right\rangle \eta_{y}%
\]
for every finite sum $\eta=\sum_{y\in f}\eta_{y}\in\mathcal{D}$. In
particular, $\Gamma\left(  x\right)  q_{y}=\left\langle \left\langle
x,y\right\rangle \right\rangle q_{y}$ holds for all $y\in J$. Thus
$\Gamma\left(  x\right)  \in C_{\mathcal{E}}^{\ast}\left(  \mathcal{D}\right)
$ and $\Gamma$ is a well defined linear map. Further, $\Gamma\left(  x^{\ast
}\right)  =\sum_{y\in J}q_{y}\left\langle \left\langle x^{\ast},y\right\rangle
\right\rangle q_{y}=\sum_{y\in J}\left(  q_{y}\left\langle \left\langle
x,y\right\rangle \right\rangle q_{y}\right)  ^{\ast}=\Gamma\left(  x\right)
^{\ast}$, $x\in X$, and $\Gamma\left(  e\right)  =\sum_{y\in J}q_{y}%
\left\langle \left\langle e,y\right\rangle \right\rangle q_{y}=\sum_{y\in
J}q_{y}=1_{\mathcal{D}}$, that is, $\Gamma$ is a unital, $\ast$%
-representation. Moreover, $\left\Vert \Gamma^{\left(  m\right)  }\left(
x\right)  \right\Vert _{y}=\left\Vert \left[  \Gamma\left(  x_{ij}\right)
\right]  _{i,j}q_{y}^{\oplus m}\right\Vert =\left\Vert \left\langle
\left\langle x,y\right\rangle \right\rangle \right\Vert =p_{y}\left(
x\right)  $, $x\in M_{m}\left(  X\right)  $, that is, $\Gamma$ is a quantum
space isomorphism.

Finally, for $x\in M\left(  X\right)  _{h}$ we have $\Gamma^{\left(
\infty\right)  }\left(  x\right)  \geq_{y}0$ iff $x\in\mathfrak{C}_{y}$. By
Theorem \ref{thMM}, we conclude that $\mathfrak{os}\left(  X,Y\right)
=\left\{  \mathfrak{C}_{y}:y\in J\right\}  $. Therefore $\Gamma$ implements a
quantum order isomorphism.
\end{proof}

Thus Theorem \ref{thWR} allows to have a concrete operator realization of the
weak quantum order $\mathfrak{os}\left(  X,Y\right)  $.

\subsection{Noncommutative order Mackey theorem}

As above let $\left(  X,Y\right)  $ be a dual $\ast$-pair with the unital
space $\left(  X,e\right)  $. Noncommutative Mackey Theorem from \cite[Theorem
3.1]{DInt} asserts that an absolutely matrix convex subset $\mathfrak{B}%
\subseteq M\left(  X\right)  $ is $\mathfrak{s}\left(  X,Y\right)  $-bounded
if and only if $\mathfrak{B}$ is $\min t$-bounded for every polynormed
topology $t$ compatible with the duality $\left(  X,Y\right)  $. Our final
intention is to prove its quantum system (or quantum order) version based on
Theorem \ref{thMM}.

The following hermitian boundedness concept for the quantum systems plays a
key role. Let $\mathfrak{F}$ be a quantum order on $X$ compatible with the
duality $\left(  X,Y\right)  $, and let $\mathfrak{A}\subseteq M\left(
X\right)  _{h}$ be a hermitian quantum set on $X$. We say that $\mathfrak{A}$
is $\mathfrak{F}$-bounded if for every unital quantum cone $\mathfrak{C\in F}$
there corresponds a real $r_{\mathfrak{C}}\geq0$ such that $r_{\mathfrak{C}%
}\mathfrak{e}\pm\mathfrak{A}\subseteq\mathfrak{C}$ or
\[
-r_{\mathfrak{C}}\mathfrak{e}\leq\mathfrak{A}\leq r_{\mathfrak{C}}\mathfrak{e}%
\]
holds with respect to the local order in $M\left(  X\right)  _{h}$ given by
$\mathfrak{C}$, where $\mathfrak{e}=\left(  \left\{  e_{n}\right\}  \right)
$. Thus $-r_{\mathfrak{C}}e_{n}\leq\mathfrak{A}\cap M_{n}\left(  X\right)
\leq r_{\mathfrak{C}}e_{n}\mathfrak{\ }$holds for all $n$.

\begin{theorem}
\label{thNM}Let $\left(  X,Y\right)  $ be a dual $\ast$-pair with the unital
space $\left(  X,e\right)  $, and let $\mathfrak{A}\subseteq M\left(
X\right)  _{h}$ be a hermitian quantum set on $X$. Then $\mathfrak{A}$ is
$\mathfrak{os}\left(  X,Y\right)  $-bounded if and only if $\mathfrak{A}$ is
$\min\mathfrak{f}$-bounded for every local order $\mathfrak{f}$ in $X$
compatible with the duality $\left(  X,Y\right)  $.
\end{theorem}

\begin{proof}
First assume that $\mathfrak{A}$ is $\mathfrak{os}\left(  X,Y\right)
$-bounded. It means that for every $y\in M(Y)_{he}$ there corresponds
$r_{y}\geq0$ such that $r_{y}\mathfrak{e}\pm\mathfrak{A}\subseteq
\mathfrak{C}_{y}$ or $\left\langle \left\langle r_{y}\mathfrak{e}%
\pm\mathfrak{A},y\right\rangle \right\rangle \geq0$. It follows that
\[
-r_{y}I\leq\left\langle \left\langle \mathfrak{A},y\right\rangle \right\rangle
\leq r_{y}I\mathfrak{,}%
\]
which in turn implies that $\sup p_{y}\left(  \mathfrak{A}\right)  \leq r_{y}%
$. But $\sup p_{y}\left(  \operatorname{amc}\left(  \mathfrak{A}\right)
\right)  =\sup p_{y}\left(  \mathfrak{A}\right)  $, therefore $\sup
p_{y}\left(  \operatorname{amc}\left(  \mathfrak{A}\right)  \right)  <\infty$
holds for all $y\in M(Y)_{he}$. Using Lemma \ref{lemWQT}, we conclude that
$\operatorname{amc}\left(  \mathfrak{A}\right)  $ is $\mathfrak{s}\left(
X,Y\right)  $-bounded. By Noncommutative Mackey Theorem \cite[Theorem
3.1]{DInt}, we conclude that $\operatorname{amc}\left(  \mathfrak{A}\right)  $
is $\min t$-bounded for every polynormed topology $t$ in $X$ compatible with
the duality $\left(  X,Y\right)  $. But for every local order $\mathfrak{f}%
=\left\{  \mathfrak{c}\right\}  $ in $X$ corresponds to a certain polynormed
topology $t=\left\{  \mathfrak{b}\right\}  $ in $X$ compatible with the
duality. In this case, we have $\min\mathfrak{f}=\left\{  \overline
{\mathfrak{c}}:\mathfrak{c\in f}\right\}  $ and $\min t=\left\{  S\left(
\mathfrak{c}\right)  ^{\odot}:\mathfrak{c\in f}\right\}  $.

Taking into account that $\operatorname{amc}\left(  \mathfrak{A}\right)  $ is
$\min t$-bounded, we obtain that for every $\mathfrak{c\in f}$ there
corresponds $r_{\mathfrak{c}}>0$ such that $r_{\mathfrak{c}}^{-1}%
\mathfrak{A}\subseteq S\left(  \mathfrak{c}\right)  ^{\odot}$, that is,
$\sup\left\Vert \left\langle \left\langle \mathfrak{A},S\left(  \mathfrak{c}%
\right)  \right\rangle \right\rangle \right\Vert \leq r_{\mathfrak{c}}$. But
$\left\langle \left\langle \mathfrak{A},S\left(  \mathfrak{c}\right)
\right\rangle \right\rangle \subseteq M_{h}$, therefore $-r_{\mathfrak{c}%
}\mathfrak{e\leq}\left\langle \left\langle \mathfrak{A},S\left(
\mathfrak{c}\right)  \right\rangle \right\rangle \leq r_{\mathfrak{c}%
}\mathfrak{e}$ or $\left\langle \left\langle r_{y}\mathfrak{e}\pm
\mathfrak{A},S\left(  \mathfrak{c}\right)  \right\rangle \right\rangle \geq0$.
It follows that $r_{\mathfrak{c}}\mathfrak{e}\pm\mathfrak{A\subseteq}S\left(
\mathfrak{c}\right)  ^{\boxdot}=\overline{\mathfrak{c}}$ holds for every
$\mathfrak{c\in f}$. Hence $\mathfrak{A}$ is $\min\mathfrak{f}$-bounded.

Conversely, if $\mathfrak{A}$ is $\min\mathfrak{f}$-bounded for every local
order $\mathfrak{f}$ in $X$ compatible with the duality, then $\mathfrak{A}$
is $\min o\sigma\left(  X,Y\right)  $-bounded. By Theorem \ref{thMM}, the
equality $\mathfrak{os}\left(  X,Y\right)  =\min o\sigma\left(  X,Y\right)  $
holds. Whence $\mathfrak{A}$ is $\mathfrak{os}\left(  X,Y\right)  $-bounded.
\end{proof}

\textbf{Example. }Let $\left(  H,e\right)  $ be a Hilbert function system,
$H_{o}$ the operator Hilbert space of Pisier equipped with its matrix norm
$\left\Vert \zeta\right\Vert _{o}=\left\Vert \left\langle \left\langle
\zeta,\overline{\zeta}\right\rangle \right\rangle \right\Vert ^{1/2}$,
$\zeta\in M\left(  H\right)  $, and let $\mathfrak{B=}\operatorname{ball}%
\left\Vert \cdot\right\Vert _{o}$ to be the quantum ball of the operator space
$H_{o}$. Put $M_{n}\left(  H\right)  _{h}^{e}=\left\{  \zeta\in M_{n}\left(
H\right)  :\left\langle \left\langle \zeta,\overline{e}\right\rangle
\right\rangle =0\right\}  $, and $\mathfrak{B}_{h}^{e}=\mathfrak{B}\cap
M\left(  H\right)  _{h}^{e}$ to be the unit ball of $M_{n}\left(  H\right)
_{h}^{e}$ relative to the matrix norm $\left\Vert \cdot\right\Vert _{o}$. Thus
$\mathfrak{B}_{h}^{e}$ is a hermitian quantum set on $H$. Notice that
$\overline{\eta}\in M_{n}\left(  \overline{H}\right)  _{he}$ iff
$\overline{\eta}=\overline{\eta_{0}}+\overline{e}_{n}$ with $\eta_{0}\in
M_{n}\left(  H\right)  _{h}^{e}$. In this case, $\left\langle \left\langle
\mathfrak{B}_{h}^{e}+\mathfrak{e},\overline{\eta}\right\rangle \right\rangle
=\left\langle \left\langle \mathfrak{B}_{h}^{e},\overline{\eta_{0}%
}\right\rangle \right\rangle +I$ and $\sup\left\Vert \left\langle \left\langle
\mathfrak{B}_{h}^{e},\overline{\eta_{0}}\right\rangle \right\rangle
\right\Vert \leq r_{\eta}$, where $r_{\eta}=\left\Vert \overline{\eta_{0}%
}\right\Vert $. Therefore $-r_{\eta}I\leq\left\langle \left\langle
\mathfrak{B}_{h}^{e},\overline{\eta}\right\rangle \right\rangle \leq r_{\eta
}I$ holds in $M$. Thus $\mathfrak{B}_{h}^{e}$ is an $\mathfrak{os}\left(
H,\overline{H}\right)  $-bounded hermitian set on $H$. Based on Theorem
\ref{thNM}, we conclude that $\mathfrak{B}_{h}^{e}$ is $\min\mathfrak{f}%
$-bounded for every local order $\mathfrak{f}$ in $H$ compatible with the
duality $\left(  H,\overline{H}\right)  $. That fact for $\min\mathfrak{c}$
can also be driven from the operator Hilbert system $\left(  H,\mathfrak{C}%
_{o}\right)  $ corresponding to $H_{o}$ \cite{Dohs}. Namely, taking into
account that $\mathfrak{C}_{o}=\left(  \overline{\mathfrak{B}_{h}^{e}%
}+\overline{\mathfrak{e}}\right)  ^{\boxdot}$, we derive that
\[
-\mathfrak{e}\leq\mathfrak{B}_{h}^{e}\leq\mathfrak{e}%
\]
holds in $\left(  H,\mathfrak{C}_{o}\right)  $. But $\mathfrak{C}_{o}$ is a
quantization of $\mathfrak{c}$, therefore $\mathfrak{C}_{o}\subseteq
\min\mathfrak{c}$. In particular, the same inequality holds for $\min
\mathfrak{c}$ too.

\bigskip

\textbf{The Conflict of Interest Statement. } The authors declare that there
is no conflict of interest in the presented results.

\textbf{The Funding Statement. }Not Applicable.

\end{document}